\documentclass[12pt,a4paper,reqno]{amsart}
\usepackage{relsize, enumerate}
\usepackage{hyperref}\hypersetup{linktocpage}

\usepackage{amsmath,amsfonts,amssymb,amsthm,amscd}
\usepackage{MnSymbol}
\usepackage{pst-node,pstricks,pst-tree}
\usepackage[subrefformat=parens]{subcaption}
\usepackage{xcolor}
\usepackage{comment}
\usepackage{graphicx}
\usepackage[all]{xy}
\usepackage{tikz}
\usepackage{tocvsec2}

\usepackage{geometry}
\makeatletter
\newcommand*{\rom}[1]{\expandafter\@slowromancap\romannumeral #1@}
\makeatother

\newcommand\numberthis{\addtocounter{equation}{1}\tag{\theequation}}

\numberwithin{equation}{section}

\renewcommand{\d}{\delta}

\renewcommand{\th}{\theta}

\newcommand{\Ac}{{\mathcal A}}

\newcommand{\Lc}{{\mathcal L}}

\newcommand{\Pc}{{\mathcal P}}

\newcommand{\C}{{\mathbb C}}
\newcommand{\E}{{\mathbb E}}
\newcommand{\N}{{\mathbb N}}
\newcommand{\R}{{\mathbb R}}

\newcommand{\T}{{\mathbb T}}
\newcommand{\Z}{{\mathbb Z}}
\newcommand{\Q}{{\mathbb Q}}
\renewcommand{\P}{{\mathbb P}}

\def\({\left(}
\def\){\right)}

\def\SL{{\rm SL}}

\newtheorem{theorem}{Theorem}[section]
\newtheorem{proposition}[theorem]{Proposition}
\newtheorem{lemma}[theorem]{Lemma}
\newtheorem{corollary}[theorem]{Corollary}
\newtheorem{conjecture}[theorem]{Conjecture}

\theoremstyle{definition}

\theoremstyle{remark}
\newtheorem{remark}[theorem]{Remark}

\theoremstyle{plain}
\newtheorem{thmL}{Theorem}

\newtheorem{corL}[thmL]{Corollary}

\begin{document}

\title{Fixed denominator Central Limit Theorems}

\author{Taehyeong Kim}
\address{Brandeis University, Department of Mathematics,
415 South Street, Waltham, MA 02453, USA}
\email{taehyeongkim@brandeis.edu}

\author{Jungwon Lee}
\address{Caltech, Division of PMA, 
1200 E California Blvd, Pasadena, CA 91125, USA}
\email{jungwon@caltech.edu}

\date{\today}

\begin{abstract}
We resolve two conjectures on the Gaussian distribution of arithmetic statistics with fixed denominators: the folklore conjecture on continued fraction lengths and the conjecture of Mazur--Rubin on modular symbols. More generally, we develop a framework for establishing fixed denominator central limit theorems by combining arithmetic decorrelation for modular inverses and dynamical limit laws through a simultaneous coupling at two cutoff scales. This enables us to dispense entirely with the denominator averaging required in previous approaches.
\end{abstract}

\maketitle
\setcounter{tocdepth}{1}
\tableofcontents

\section{Introduction}\label{sec:intro}

For $x\in(0,1)$, write
\[x=[0;a_1,a_2,\ldots]
=\frac{1}{a_1+\frac{1}{a_2+\cdots}}\]
for its continued fraction expansion, and let
$T:x\mapsto\{1/x\}$ denote the Gauss map.
For rational $x$, we always take the unique continued fraction expansion with last digit $a_\ell\geq2$ and denote its length by $\ell(x)$.

For an integer $Q\geq2$, set
\[\Sigma_Q=\{a/Q:1\leq a<Q,\ (a,Q)=1\}.\]
We equip $\Sigma_Q$ with the uniform probability measure. 
\smallskip

A long-standing problem concerning the Euclidean algorithm is the following.

\begin{conjecture}[Folklore]\label{conj:F}
There exists $\sigma^2>0$ such that
\[
\frac{\ell(A/Q)-(12\log 2/\pi^2)\log Q}
{\sqrt{\log Q}}
\longrightarrow N(0,\sigma^2)
\]
as $Q\to\infty$, where $A/Q$ is uniformly distributed on $\Sigma_Q$.
\end{conjecture}

The Gaussian limit laws for continued fraction
length and more general costs are well understood when an additional average over denominators is taken; see, for instance, Baladi--Vallée \cite{bal:val}. In the fixed denominator setting, see \cite{dav:sha} for a law of
large numbers and \cite{dav:kim:mor:sha} for large deviation estimates.

A closely related problem arises in the distribution of modular symbols. Let $N\geq1$ and let $f\in S_2(\Gamma_0(N))$ be a normalized newform.
Consider the normalized modular symbol
\[\mathfrak m_f^\pm(x)
=\frac{1}{\Omega_f^\pm}
\left(\int_x^{i\infty}f(z)\,dz
\pm\int_{-x}^{i\infty}f(z)\,dz
\right),\]
where the period $\Omega_f^\pm$ is chosen so that $\mathfrak m_f^\pm$ is real-valued.

The conjecture of Mazur--Rubin \cite{maz:rub, maz:rub2} was motivated by questions in Diophantine stability, particularly
the growth of ranks of elliptic curves in abelian extensions of $\mathbb Q$. Via the Birch--Stevens special value formula and the Birch and Swinnerton-Dyer conjecture, the statistics of modular symbols on the fixed denominator space play a central role in their heuristic predictions for rank growth.

\begin{conjecture}[Mazur--Rubin]
\label{conj:MR}
There exists $\sigma_{f,\pm}^2>0$ such that
\[
\frac{\mathfrak m_f^\pm(A/Q)}{\sqrt{\log Q}}
\longrightarrow N(0,\sigma_{f,\pm}^2)
\]
as $Q\to\infty$, where $A/Q$ is uniformly distributed on $\Sigma_Q$.
\end{conjecture}

An averaged version of this conjecture was proved by Petridis--Risager \cite{pet:ris} and extended to higher weights by Nordentoft \cite{nordentoft} using the spectral theory of Eisenstein series. A different dynamical approach to averaged Gaussian limit laws for modular symbols was developed by Bettin--Drappeau \cite{bet:dra} and Lee--Sun \cite{lee:sun}, building on the transfer operator analysis of continued fractions in \cite{bal:val}. This was subsequently extended by Bettin--Drappeau--Lee \cite{bet:dra:lee1,bet:dra:lee2} to establish general averaged arithmetic limit laws in the setting of Fuchsian groups.

These two conjectures motivate the study of limit laws in the fixed denominator setting. While averaging over denominators facilitates the use of automorphic and dynamical methods, it may obscure the arithmetic structure associated with individual denominators. The issue is that fixing the denominator imposes arithmetic constraints on the entire continued fraction expansion, which is not readily accessible through the usual methods. Despite substantial progress in the averaged setting, no general approach for overcoming this difficulty has been available.

\subsection{Main results}

In this paper, we develop a framework for proving central limit theorems with fixed denominators, which allows us to resolve both Conjectures~\ref{conj:F} and~\ref{conj:MR}.

Throughout, for a bounded Lipschitz function
$g:[0,1]\to\mathbb R$, write
\[
S_ng(x):=\sum_{i=1}^n g(T^{i-1}x).
\]
For rational $x$, we consider the full sum
$S_{\ell(x)}g(x)$.

Our first result establishes a fixed denominator CLT for this class of continued fraction costs. Taking $g\equiv1$ resolves Conjecture~\ref{conj:F}.

\begin{thmL}[Theorem \ref{thm:cfclt}]
\label{thm:intro:cfclt}
Let $g:[0,1]\to\mathbb R$ be bounded and Lipschitz.
There exists $\sigma_g^2\geq0$ such that
\[
\frac{S_{\ell(A/Q)}g(A/Q)-m_g\log Q}
{\sqrt{\log Q}}
\longrightarrow N(0,\sigma_g^2),
\]
where $A/Q$ is uniformly distributed on $\Sigma_Q$
and
\[
m_g=\frac{12\log 2}{\pi^2}\int g\,d\nu,
\qquad
d\nu(x)=\frac{dx}{(1+x)\log 2}.
\]
Moreover, $\sigma_g^2>0$ whenever $g\not\equiv0$.
\end{thmL}

Our second result resolves Conjecture \ref{conj:MR} on the distribution of modular symbols.

\begin{thmL}[Theorem \ref{thm:msclt}]
\label{thm:intro:mr}
Let $N\geq1$ and let $f\in S_2(\Gamma_0(N))$
be a normalized newform. Then we have
\[
\frac{\mathfrak m_f^\pm(A/Q)}{\sqrt{\log Q}}
\longrightarrow N(0,\sigma_{f,\pm}^2),
\]
where $A/Q$ is uniformly distributed on $\Sigma_Q$
and
\[
\sigma_{f,\pm}^2
=
\frac{16\|f\|_{\mathrm{Pet}}^2}
{|\Omega_f^\pm|^2
\operatorname{vol}(\Gamma_0(N)\backslash\mathbb H)}.
\]
\end{thmL}

In particular, no restriction on the arithmetic structure of $Q$, including its common factors with the level $N$, is required. Moreover, the variance satisfies
\[
\mathbb{V}_Q(\mathfrak m_f^\pm(A/Q))
=
\sigma_{f,\pm}^2\log Q+o(\log Q).
\]
However, we do not address the variance shift conjecture of Mazur--Rubin; see Remark~\ref{rmk:ms:2ndmoment}.

\begin{remark}
In the continued fraction setting, the variance coefficient $\sigma_g^2$ is given by a correlation series in Section~\ref{sec:probthm:cont}. In forthcoming work with M. Lee, we explore the arithmetic nature of this coefficient, with the aim of presenting explicit formulas for suitable choices of $g$ in terms of special values of $L$-functions, in analogy with the variance formulas for modular symbols in \cite{pet:ris,blomer:etal}.
\end{remark}

Finally, our approach allows us to go beyond scalar limit laws and establish joint Gaussian limits in both settings.

\begin{corL}[Corollaries \ref{cor:joint-cf} and \ref{cor:joint-ms}]
\label{intro:joint-clt}
The joint Gaussian limit laws hold.

\begin{enumerate}
\item 
For linearly independent bounded Lipschitz functions
$g_1,\ldots,g_d:[0,1]\to\mathbb R$, 
\[
\left(
\frac{S_{\ell(A/Q)}g_j(A/Q)-m_{g_j}\log Q}
{\sqrt{\log Q}}
\right)_{j=1}^d
\longrightarrow N_d(0,\Sigma),
\]
where $\Sigma$ is positive definite and given explicitly in Corollary \ref{cor:joint-cf}.

\item 
For modular symbols associated with $f$ as in
Theorem~\ref{thm:intro:mr}, we have
\[
\frac{1}{\sqrt{\log Q}}
\begin{pmatrix}
\mathfrak m_f^+(A/Q)\\
\mathfrak m_f^-(A/Q)
\end{pmatrix}
\longrightarrow
N_2\left(0,
\begin{pmatrix}
\sigma_{f,+}^2 & 0\\
0 & \sigma_{f,-}^2
\end{pmatrix}
\right).
\]
In particular, the two modular symbols are asymptotically independent.
\end{enumerate} 
\end{corL}

\subsection{Cutoff decompositions}

For $R\geq1$, let
\[
n_R(x)=\max\{i\geq0:q_i(x)\leq R\},
\]
where $q_i(x)$ denotes the denominator of the
$i$-th convergent of $x$. For rational $x$, the maximum is restricted to $0 \leq i \leq \ell$.

Our starting point is to decompose the full
continued fraction sum into its initial and
terminal parts:
\[
\underbrace{
g(x)+\cdots+g(T^{k-1}x)
}_{\text{forward cutoff sum}}
+\cdots+
\underbrace{
g(T^{\ell-m}x)+\cdots+g(T^{\ell-1}x)
}_{\text{reversed cutoff sum}}.
\]

For $x=A/Q\in\Sigma_Q$, let $B/Q\in\Sigma_Q$ be determined by $AB\equiv-1\pmod Q$. The reversal of continued fraction digits allows us to express the terminal part of the sum at $A/Q$ in terms of the initial digits of $B/Q$. More precisely, we define
\begin{align*} 
C_R^+(A/Q)&=\sum_{i=1}^{n_R(A/Q)} g(T^{i-1} (A/Q)), \\ 
C_R^-(B/Q)&=\sum_{i=1}^{n_R(B/Q)}
g\left(\frac{q_{i-1}(B/Q)}{q_i(B/Q)}\right).
\end{align*}
At the critical cutoff $R=\sqrt Q$, we have
\begin{equation}
\label{eq:intro-cutoff-identity}
S_{\ell(A/Q)}g(A/Q)
=
C_{\sqrt Q}^+(A/Q)
+
C_{\sqrt Q}^-(B/Q)
+
O_g(1).
\end{equation}
The precise decomposition, including the parity correction, is settled in Section~\ref{subsec:cutoff:cf}.

For modular symbols, a similar decomposition
holds:
\begin{equation}
\label{eq:intro-modular-cutoff-identity}
\mathfrak m_f(A/Q)
=
I_{\sqrt Q}^+(A/Q;\Gamma_0(N) I)
+
I_{\sqrt Q}^-(B/Q;s_Q(B))
+
O_f(1).
\end{equation}
The main difference is that the cutoff sums now depend on a state in the finite space  $\Gamma_0(N)\backslash \SL_2(\Z)$, and the initial state of the reversed sum is determined by the terminal state of the forward orbit.
We refer to Sections~\ref{subsec:finite-state-limit-laws} and~\ref{subsec:modular-cutoff} for the precise definitions and the proof.

Hence the identities \eqref{eq:intro-cutoff-identity}--\eqref{eq:intro-modular-cutoff-identity} reduce our
problems to establishing joint Gaussian limit laws
for the forward and reversed cutoff sums. Our approach consists of three main ingredients, which we describe in the following subsections: arithmetic decorrelation for modular inverses, simultaneous coupling at two cutoffs, and random time continuous limit laws.

\subsection{Arithmetic decorrelation}
\label{subsec:intro-decorrelation}

Let $A/Q$ be uniformly distributed on $\Sigma_Q$. Then so is $B/Q$,
since $A\mapsto B$ permutes the reduced numerators. The difficulty in
passing from the two marginal limit laws to a joint limit law is that
$B/Q$ is determined by $A/Q$ through the congruence $AB\equiv-1\pmod Q$.

We first work at the shorter cutoff $R_\theta=Q^{\theta/2}$ with
$0<\theta<1$ fixed. The decorrelation estimate below allows us to
factor the joint characteristic function of the normalized sums
asymptotically.
Here $\E$ denotes expectation with respect to the uniform measure on
$\Sigma_Q$. For a function $F$ on $\T=\R/\Z$, we write $\mathrm V(F)$
for its pointwise total variation on $[0,1]$, with $F(1)=F(0)$.

\begin{thmL}[Theorem~\ref{thm:decorrelation-bv}]
\label{thm:intro:decorrelation}
Fix an integer $N\geq1$ and $0<\theta<1$. For each $Q$, let $F_Q$
and $G_{Q,r}$, $r\in\Z/N\Z$, be functions from $\T$ to $\C$ satisfying
\[
 \|F_Q\|_\infty+\max_r\|G_{Q,r}\|_\infty\ll1,
 \qquad
 \mathrm V(F_Q)+\max_r\mathrm V(G_{Q,r})\ll Q^\theta.
\]
Put $F=F_Q(A/Q)$ and $G=G_{Q,B\bmod N}(B/Q)$.
Then
\[
 \bigl|\E(FG)-\E F\,\E G\bigr|\ll Q^{-\delta}
\]
for some $\delta>0$ depending only on $N$ and $\theta$.
\end{thmL}

As we shall see in Sections~\ref{sec:clt:contfrac} and~\ref{sec:clt:ms},
each cutoff sum has total variation $O(R^2)$, uniformly in the initial
state. Since $R_\theta^2=Q^\theta$, Theorem~\ref{thm:intro:decorrelation}
applies to the two exponentials in the joint characteristic function
of the normalized sums.

For continued fractions we take $N=1$. For modular symbols of level $N$,
the dependence of $G_{Q,r}$ on $r$ comes from the initial state $s_Q(B)$
in \eqref{eq:intro-modular-cutoff-identity}, which is fixed once $Q$ and
the residue class of $B$ modulo $N$ are given.

The proof of Theorem~\ref{thm:intro:decorrelation} relies on a bilinear
estimate for Kloosterman sums of arbitrary modulus
(Proposition~\ref{prop:bilinear}). We obtain this estimate by combining
the representation theoretic approach of Pascadi \cite{pascadi} with
the flattening theorem from Zhang's proof of Zaremba's conjecture
\cite{zhang}. See Remark~\ref{rmk:bilinear} for a comparison with
earlier results.

\subsection{Simultaneous coupling}

To establish the limit laws for the rational cutoff sums, we construct a coupling between a uniformly distributed rational point of denominator $Q$ and a Lebesgue uniform point in $(0,1)$.
Importantly, the same coupling allows us to compare the cutoff sums simultaneously at
\[R_\theta=Q^{\theta/2}, \qquad R_1=Q^{1/2}.\]

For an integer $N\geq1$ and a residue class
$r$ modulo $N$, set
\[
\Sigma_{Q,r}
=
\{a/Q\in\Sigma_Q:a\equiv r\pmod N\}.
\]
We call $r$ admissible if $\gcd(r,\gcd(Q,N))=1$.

\begin{thmL}[Theorem \ref{thm:coupling}]
\label{thm:intro:coupling}
Fix $N \geq 1$ and $0<\th<1$. For sufficiently large $Q$ and each admissible residue class $r$ modulo $N$, there exists a coupling $(x_{Q,r},U)$ with $x_{Q,r}\sim\operatorname{Unif}(\Sigma_{Q,r})$ and $U\sim\operatorname{Unif}(0,1)$
such that
\[
\max_{t\in\{\theta,1\}}
\frac{
|C_{R_t}^\varepsilon(x_{Q,r})
-C_{R_t}^\varepsilon(U)|
}{\sqrt{\log Q}}
\xrightarrow{\mathbb P_\Pi}0, \qquad \varepsilon\in\{+,-\},
\]
where $\mathbb P_\Pi$ denotes the coupling probability.

The convergence is uniform over $r$. The analogous statement holds for bounded finite state costs $I_R^\varepsilon(x;s)$, uniformly over their initial states.
\end{thmL}

The main feature of this theorem is that the same coupled pair is used at both cutoffs. In fact, the construction is valid simultaneously at all cutoffs $0 \leq t \leq 1$; see Remark \ref{rmk:coupling}. This allows us to transfer not only the marginal limit laws but also the increments between the two cutoffs from the continuous  to the rational setting.

\subsection{Random time continuous limit laws}

We establish the continuous limit laws for the cutoff sums with a Lebesgue uniform initial point. For $R_t=Q^{t/2}$ with $0<t \leq 1$, we introduce the normalized cutoff sums
\[
\widehat C_{R_t}^\varepsilon(x)
=
\frac{C_{R_t}^\varepsilon(x)-m_g\log R_t}
{\sqrt{\log Q}},
\qquad
\widehat I_{R_t}^\varepsilon(x;s)
=
\frac{I_{R_t}^\varepsilon(x;s)}
{\sqrt{\log Q}}.
\]
Here no deterministic centering is needed for modular
symbols, since the associated finite state
observable has zero mean; see Section \ref{sec:clt:ms} for details.

\begin{thmL}[Theorems \ref{thm:continuous-limit-laws}
and \ref{thm:finite-state-continuous-clt}]
\label{thm:intro:cont-transfer}
Let $U\sim\operatorname{Unif}(0,1)$ and write
$\widehat W_{R_t}^\varepsilon$ for either $\widehat C_{R_t}^\varepsilon(U)$ or $\widehat I_{R_t}^\varepsilon(U;s)$.
There exists $\sigma^2\geq0$, independent of the orientation $\varepsilon\in\{+,-\}$ and of the initial state $s$ in the finite state case, such that the following holds.
\begin{itemize}
\item[(1)] For every fixed $0<\theta<1$,
\[
\widehat W_{R_\theta}^\varepsilon
\longrightarrow N(0,\theta\sigma^2/2).
\]
\item[(2)] For every $\kappa>0$,
\[
\lim_{\theta\uparrow1}\limsup_{Q\to\infty}
\mathbb P\left(
\left|\widehat W_{R_1}^\varepsilon
-\widehat W_{R_\theta}^\varepsilon\right|>\kappa
\right)=0.
\]
\end{itemize}
Here the same initial point $U$ is used at both
cutoffs. In the finite state case, both conclusions
hold uniformly over the initial states.
\end{thmL}

The first assertion gives the marginal Gaussian
limits, while the second allows us to pass from
the short cutoff $R_\theta$ to the critical
cutoff $R_1$. The main issue here is that the cutoff sums are evaluated at random stopping times determined by the growth of continued fraction denominators. To handle this, we establish central limit theorems and maximal inequalities for the corresponding Birkhoff sums by means of martingale approximation.

\subsection{Outline of the proofs}

The technical difficulty is that the arithmetic
decorrelation is available at the short cutoff
$R_\theta=Q^{\theta/2}$, whereas the decomposition of the full rational statistic requires the critical cutoff
$R_1=Q^{1/2}$. To bridge these two scales, we use a single coupling between rational and continuous initial points that is valid simultaneously at both cutoffs. This allows us to control the centered increments in the
rational setting through the continuous dynamics.

We illustrate the argument in the continued
fraction case.
Write $x_+=A/Q$ and $x_-=B/Q$, where
$AB\equiv-1\pmod Q$, and put
\[
\widehat S_Q
:=
\frac{S_{\ell(A/Q)}g(A/Q)-m_g\log Q}
{\sqrt{\log Q}}.
\]
For each $\varepsilon\in\{+,-\}$, let
$(x_\varepsilon,U_\varepsilon)$ be the coupled
pair provided by Theorem~\ref{thm:intro:coupling}.
For $t\in\{\theta,1\}$, define the coupling error
by
\[
E_{R_t}^{\varepsilon}
:=
\widehat C_{R_t}^{\varepsilon}(x_\varepsilon)
-
\widehat C_{R_t}^{\varepsilon}(U_\varepsilon).
\]

By the cutoff identity
\eqref{eq:intro-cutoff-identity}, we have
\begin{equation}\label{eq:proof-strategy}
\begin{aligned}
\widehat S_Q
={}& \underbrace{\widehat C_{R_\th}^{+}(A/Q)+\widehat C_{R_\th}^{-}(B/Q)}_{(1)}\\[6pt]
&+\underbrace{\sum_{\varepsilon=\pm} \left(\widehat C_{R_1}^{\varepsilon}(U_\varepsilon)-
\widehat C_{R_\th}^{\varepsilon}(U_\varepsilon)\right)}_{(2)}+\underbrace{
\sum_{\varepsilon=\pm} \left( E_{R_1}^{\varepsilon}-E_{R_\th}^{\varepsilon} \right)}_{(3)}+O_g((\log Q)^{-1/2}).
\end{aligned}
\end{equation}
We now explain how the three main ingredients
control the respective terms in
\eqref{eq:proof-strategy}.

For the first term, Theorem~\ref{thm:intro:cont-transfer}.(1), together with Theorem~\ref{thm:intro:coupling},
gives the Gaussian limits for the two rational cutoff sums.
Theorem~\ref{thm:intro:decorrelation} then yields
their asymptotic independence. Consequently, for each fixed $0<\theta<1$, $(1)\to N(0,\theta\sigma_g^2)$ as $Q\to\infty$.

The second term consists of continuous increments
between the two cutoffs.
By Theorem~\ref{thm:intro:cont-transfer}.(2),
we have, for every $\kappa>0$, $\lim_{\theta\uparrow1}\limsup_{Q\to\infty} \mathbb P (|(2)|>\kappa)=0$. Finally, the simultaneous coupling at both cutoffs in Theorem~\ref{thm:intro:coupling} ensures that $(3)=o_{\mathbb{P}_\Pi}(1)$ for each fixed $\theta<1$.

Combining these estimates, first letting $Q\to\infty$ at fixed $\theta$ and then $\theta\uparrow1$, we conclude that
\[
\widehat S_Q\longrightarrow N(0,\sigma_g^2),
\]
which proves Theorem~\ref{thm:intro:cfclt}.

The proof of Theorem~\ref{thm:intro:mr} for modular symbols follows the same strategy, with the continued fraction cutoff sums replaced by the corresponding finite state cutoff sums. The additional feature is that the initial state of the reversed sum depends on the rational point $B/Q$. This dependence is handled by the congruence dependent arithmetic decorrelation and the congruence conditioned coupling.

\subsubsection*{Acknowledgement}

The main ideas behind this work originated during the KIAS-LFANT Winter School in Number Theory, held in Seoul, January 2025. We thank the organizers for providing an excellent environment for collaboration.
We are also grateful to Michael Bersudsky and Min Lee for helpful discussions.

\subsubsection*{AI disclosure}

We reduced arithmetic decorrelation to a bilinear estimate for Kloosterman sums. To prove this estimate for arbitrary moduli, we adapted Shkredov's approach for prime moduli \cite{shk}, as discussed by Pascadi
\cite[Sections~1.1 and~2.5]{pascadi}. We used ChatGPT (versions 6 and 6.2)
to help work out the details of applying Zhang's flattening theorem
\cite{zhang} in the proof of the estimate. In the coupling argument, it
helped us check the Bonferroni estimates for counting primitive numerators in short
intervals and the error bound for restoring the original cutoffs.
At its suggestion, we applied the Cramér--Wold theorem \cite{cra:wol} to simplify the proof of Corollary~\ref{intro:joint-clt}. Apart from these, our use of the model was limited to refining the exposition and checking parts of the proofs. We wrote and organized the manuscript, and take full responsibility for the mathematical content of the paper.

\section{Arithmetic preliminaries}

We collect the tools for the proof of Theorem~\ref{thm:intro:decorrelation}
in Section~\ref{sec:arithmetic}. We first recall convolution on finite
groups and Zhang's flattening theorem. We then relate sums over modular
inverses to Kloosterman sums and give a Fej\'er approximation bound.
Finally, we describe the projective action and obtain the dimension
bound used in the bilinear estimate.

\subsection{Convolution and flattening}
\label{subsec:arithmetic-convolution}

Let $G$ be a finite group. For complex measures $\sigma,\lambda$ on $G$,
write $\sigma(g)=\sigma(\{g\})$ and put
\[
 (\sigma*\lambda)(g)=\sum_{h\in G}\sigma(h)\lambda(h^{-1}g),
 \qquad
 \widetilde\sigma(g)=\overline{\sigma(g^{-1})}.
\]
We denote by $\delta_g$ the unit mass at $g$ and by $\sigma^{*k}$ the
$k$th convolution power of $\sigma$, with $\sigma^{*0}=\delta_{\rm id}$.
We use counting measure for $\ell^p$ norms. Young's inequality then gives
\begin{equation}\label{eq:young-convolution}
 \|\sigma*\lambda\|_{\ell^2(G)}
 \le\|\sigma\|_{\ell^2(G)}\|\lambda\|_{\ell^1(G)}.
\end{equation}

The averages in Subsection~\ref{subsec:bilinear-kloosterman} involve
the maps $a\mapsto-t-(a+s)^{-1}$ modulo $q$. These are defined for
$(a+s,q)=1$ and are represented by the matrices
\[
 g_{s,t}=\begin{pmatrix}-t&-1-st\\1&s\end{pmatrix}\in\SL_2(\Z),
 \qquad s,t\in\Z.
\]
For nonempty finite intervals $S,T\subset\Z$, we use the associated
probability measures on $\SL_2(\Z/q\Z)$ given by
\begin{equation}\label{eq:interval-measures}
 \begin{aligned}
 \mu_q&=\frac1{|S||T|}\sum_{s\in S}\sum_{t\in T}\delta_{g_{s,t}\bmod q},\\
 \nu_q&=\widetilde\mu_q*\mu_q
 =\frac1{|S|^2|T|^2}\sum_{s,s'\in S}\sum_{t,t'\in T}
       \delta_{g_{s,t}^{-1}g_{s',t'}\bmod q}.
 \end{aligned}
\end{equation}

We use Zhang's theorem in Subsection~\ref{subsec:arithmetic-intervals}
to bound the convolution powers of $\nu_q$. Its trace condition
involves reduction modulo divisors of $q$. For $d\mid q$, we write
$\pi_d$ for entrywise reduction
\[
 \begin{aligned}
 \pi_d: \operatorname{Mat}_2(\Z/q\Z)&\longrightarrow
                 \operatorname{Mat}_2(\Z/d\Z),\\
 (m_{ij}\bmod q)&\longmapsto(m_{ij}\bmod d).
 \end{aligned}
\]
We use the same notation for the restriction
$\pi_d:\SL_2(\Z/q\Z)\to\SL_2(\Z/d\Z)$.
We call $M=(m_{ij})$ \emph{primitive} modulo $q$ if
\[
 \gcd(q,m_{11},m_{12},m_{21},m_{22})=1.
\]

\begin{theorem}\label{thm:zhang-flattening}
\textup{\cite[Theorem~2.4]{zhang}}
Fix $\gamma,\kappa>0$. There exist $\omega,\eta>0$, depending only on
$\gamma,\kappa$, such that the following holds:
Let $q\in\Z_{>0}$.
Let $\rho$ be a probability measure on $\SL_2(\Z/q\Z)$ satisfying
\[
 \|\rho\|_{\ell^2(\SL_2(\Z/q\Z))}>q^{-\frac{3}{2}+\gamma}.
\]
Suppose that, for every primitive $M\in\operatorname{Mat}_2(\Z/q\Z)$,
every $a\in\Z/q\Z$, and every divisor $d\mid q$ with $d>q^\omega$,
\begin{equation}\label{eq:zhang-trace-hypothesis}
 \rho\bigl\{x\in\SL_2(\Z/q\Z):\operatorname{Tr}(Mx)\equiv a\pmod d\bigr\}
 <d^{-\kappa}.
\end{equation}
Then
\[
 \|\rho*\rho\|_{\ell^2(\SL_2(\Z/q\Z))}<q^{-\eta}\|\rho\|_{\ell^2(\SL_2(\Z/q\Z))}.
\]
\end{theorem}

\subsection{Fourier analysis and Fej\'er approximation}

Write $e(t)=\exp(2\pi it)$. We equip $\T=\R/\Z$ with Lebesgue measure
of total mass one and write $\|F\|_\infty$ for the pointwise supremum
norm. For $F\in L^1(\T)$, we write
$\widehat F(m)=\int_0^1 F(x)e(-mx)\,dx$. A trigonometric polynomial $F$
then has the expansion
\[
 F(x)=\sum_{m\in\Z}\widehat F(m)e(mx).
\]
To work with the values at $a/q$, we use Fourier analysis on
$\Z/q\Z$ \cite[Chapter~7]{stein:shakarchi}. For $f:\Z/q\Z\to\C$, we
define $\widehat f$ and recover $f$ by Fourier inversion,
\begin{equation}\label{eq:discrete-fourier-inversion}
 \widehat f(m)=\frac1q\sum_{a\bmod q}f(a)e(-ma/q),
 \qquad
 f(a)=\sum_{m\bmod q}\widehat f(m)e(ma/q).
\end{equation}
For $f(a)=F(a/q)$ with $F$ a trigonometric polynomial,
$\widehat f(m)=\sum_{n\equiv m\pmod q}\widehat F(n)$.
To describe Fourier supports modulo $q$, we write
$|x|_q=\min_{k\in\Z}|x-kq|$ for the distance from $x\in\R$ to $q\Z$.

On a finite set $S$, we use the uniform probability measure for
$L^2(S)$ and counting measure for $\ell^2(S)$. Parseval's identity on
$\Z/q\Z$ and the restriction to its units give
\begin{equation}\label{eq:arithmetic-discrete-norms}
 \begin{aligned}
 \|f\|_{L^2(\Z/q\Z)}^2
 &=\frac1q\sum_{a\bmod q}|f(a)|^2
   =\sum_{m\bmod q}|\widehat f(m)|^2,\\
 \|f\|_{L^2((\Z/q\Z)^\times)}
 &\le\left(\frac q{\varphi(q)}\right)^{1/2}\|f\|_{L^2(\Z/q\Z)}.
 \end{aligned}
\end{equation}

Here $\varphi$ is Euler's totient function and $\tau(n)$ counts the
positive divisors of $n$. The product formula for $\varphi$ and
\cite[\S18.1, Theorem~315]{hardy:wright} give, for every $\epsilon>0$,
\begin{equation}\label{eq:arithmetic-divisor-bounds}
 \frac{n}{\varphi(n)}\le\tau(n)\ll_\epsilon n^\epsilon.
\end{equation}

The relation $AB\equiv-1\pmod q$ leads to sums of $F(a)G(-a^{-1})$.
Their Fourier expansion involves the \emph{Kloosterman sums}
\[
 S(m,n;q)=\sideset{}{^*}\sum_{a\bmod q}e((ma+na^{-1})/q),
\]
where the star restricts $a$ to the units. For $F,G:\Z/q\Z\to\C$ we obtain
\begin{equation}\label{eq:kloosterman-expansion}
 \sideset{}{^*}\sum_{a\bmod q}F(a)G(-a^{-1})
 =\sum_{m,n\bmod q}\widehat F(m)\widehat G(n)S(m,-n;q).
\end{equation}

When the second factor depends on $B$ modulo $N$, we separate the
residue classes by character orthogonality. For $b,r\in\Z$ and
$N\geq1$, this gives
\begin{equation}\label{eq:residue-class-indicator}
 \mathbf1_{\{b\equiv r\,(\mathrm{mod}\,N)\}}
 =\frac1N\sum_{k\bmod N}e(k(b-r)/N).
\end{equation}

We extend Theorem~\ref{thm:arithmetic-decorrelation} by Fej\'er
approximation in $L^2(\Sigma_Q)$. For $h:\T\to\C$, its total variation is
\[
 \mathrm V(h)=\sup_{0=t_0<\cdots<t_m=1}
                 \sum_{i=1}^{m}|h(t_i)-h(t_{i-1})|,
\]
where $h(1)=h(0)$. In particular, the values of $h$ at its points of
discontinuity enter into $\mathrm V(h)$.

For an integer $L\geq1$, we define the Fej\'er kernel on $\T$ by
averaging the Dirichlet kernels \cite[Chapter~2, \S5.2]{stein:shakarchi},
\begin{equation}\label{eq:fejer-kernel}
 \mathcal K_L(t)=\frac1{L+1}\sum_{j=0}^{L}\sum_{|m|\le j} e(mt)
 =\frac1{L+1}\left(\frac{\sin(\pi(L+1)t)}{\sin(\pi t)}\right)^2,
\end{equation}
where the value at $t=0$ is given by continuity. For $h\in L^1(\T)$,
\[
 (\mathcal K_L*h)(x)=\sum_{|m|\le L}
             \left(1-\frac{|m|}{L+1}\right)\widehat h(m)e(mx).
\]

\begin{lemma}\label{lem:fejer-approximation}
Let $h:\T\to\C$ have bounded variation and let $L\ge1$ be an integer.
Then
\[
 \operatorname{supp}\widehat{\mathcal K_L*h}\subset[-L,L]\cap\Z,\qquad
 \|\mathcal K_L*h\|_\infty\le\|h\|_\infty.
\]
For $Q\ge2$,
\[
 \|h-\mathcal K_L*h\|_{L^2(\Sigma_Q)}^2
 \ll \|h\|_\infty\mathrm V(h)\frac{Q}{\varphi(Q)}
          \left(\frac{\log(L+2)}{L+1}+\frac1Q\right).
\]
\end{lemma}
\begin{proof}
The Fourier expansion gives the support bound. Positivity and unit
integral of $\mathcal K_L$ give the supremum bound.
The sum in \eqref{eq:fejer-kernel} has $(L+1)^2$ terms, so
$\mathcal K_L(t)\le L+1$. For $0<|t|\le 1/2$, the sine formula
and $|\sin(\pi t)|\ge 2|t|$ give
$\mathcal K_L(t)\le 1/(4(L+1)t^2)$.

For $|t|\leq1/2$, consider the arcs between $a/Q-t$ and $a/Q$.
An arc contains $x$ exactly when $a/Q$ lies between $x$ and $x+t$
modulo $1$. At most $Q|t|+1$ arcs contain $x$, since the sample
points are $1/Q$ apart. Bounding each difference by the variation
on its arc and splitting at the endpoints gives
\[
 \sum_{a=0}^{Q-1}|h(a/Q)-h(a/Q-t)|\le(Q|t|+1)\mathrm V(h).
\]

Splitting at $|t|=1/(L+1)$ and using the two bounds gives
\[
 \int_{-1/2}^{1/2}|t|\mathcal K_L(t)\,dt
 \ll (L+1)\int_0^{1/(L+1)}t\,dt
     +\frac1{L+1}\int_{1/(L+1)}^{1/2}\frac{dt}{t}
 \ll \frac{\log(L+2)}{L+1}.
\]
Using $|h-\mathcal K_L*h|\le 2\|h\|_\infty$ and
$\int_{-1/2}^{1/2}\mathcal K_L(t)\,dt=1$, we obtain
\[
 \begin{aligned}
 \|h-\mathcal K_L*h\|_{L^2(\Sigma_Q)}^2
 &\le \frac{2\|h\|_\infty}{\varphi(Q)}
      \sum_{a=0}^{Q-1}|h(a/Q)-(\mathcal K_L*h)(a/Q)|\\
 &\le \frac{2\|h\|_\infty\mathrm V(h)}{\varphi(Q)}
      \int_{-1/2}^{1/2}(Q|t|+1)\mathcal K_L(t)\,dt\\
 &\ll \|h\|_\infty\mathrm V(h)\frac{Q}{\varphi(Q)}
          \left(\frac{\log(L+2)}{L+1}+\frac1Q\right).
 \end{aligned}
\]
\end{proof}

\subsection{The projective action}
\label{subsec:arithmetic-projective}

The \emph{projective line} $\mathbb P^1(\Z/q\Z)$ consists of the classes
$[x:y]$ of pairs $(x,y)$ modulo $q$ with $\gcd(x,y,q)=1$, up to
multiplication by a unit \cite[Notation~3.13]{pascadi}.
If $y$ is a unit, then $[x:y]=[xy^{-1}:1]$. These points form the
\emph{affine chart}, which we identify with $\Z/q\Z$ by $a\mapsto[a:1]$.

For $g=\left(\begin{smallmatrix}a&b\\c&d\end{smallmatrix}\right)
\in\SL_2(\Z/q\Z)$, left multiplication on column representatives gives
$g[x:y]=[ax+by:cx+dy]$. Invertibility preserves the coprimality
condition, and the action commutes with scaling by units. For the matrices
$g_{s,t}$ of Subsection~\ref{subsec:arithmetic-convolution}, this gives
\[
 g_{s,t}[a:1]=[-t(a+s)-1:a+s].
\]
When $a+s$ is a unit, the affine coordinate of the image is
$-t-(a+s)^{-1}$. Otherwise the image lies outside the chart, where
we extend functions on $\Z/q\Z$ by zero.

Following \cite[Definition~4.1]{pascadi}, we denote the permutation
representation associated with this action by
\begin{equation}\label{eq:projective-representation}
 \rho_q:\SL_2(\Z/q\Z)\longrightarrow U(V_q),\qquad
 V_q=\ell^2(\mathbb P^1(\Z/q\Z)).
\end{equation}
Here $U(V_q)$ is the unitary group of $V_q$. The operator $\rho_q(g)$
acts by $(\rho_q(g)F)(x)=F(g^{-1}x)$ and is unitary since $g$ permutes
the projective points.
For $F$ extended by zero, summing over the affine chart gives
\begin{equation}\label{eq:affine-extension-norm}
 \|F\|_{\ell^2(\mathbb P^1(\Z/q\Z))}^2=q\|F\|_{L^2(\Z/q\Z)}^2.
\end{equation}

We use Fourier analysis on finite groups to estimate averages of these
operators. For background, see \cite[\S3.3]{pascadi} and the references
therein. For a complex measure
$\sigma$ on a finite group $G$ and a unitary representation
$\varrho$ of $G$, put
\[
 \widehat\sigma(\varrho)=\sum_{g\in G}\sigma(g)\varrho(g).
\]
Then
\[
 \widehat{\sigma*\lambda}(\varrho)
 =\widehat\sigma(\varrho)\widehat\lambda(\varrho),
 \qquad
 \widehat{\widetilde\sigma}(\varrho)=\widehat\sigma(\varrho)^*,
\]
where the star denotes the adjoint.

Let $\widehat G$ consist of one representative from each equivalence
class of irreducible unitary representations of $G$. Writing
$\|\cdot\|_{\rm HS}$ and $\|\cdot\|_{\rm op}$ for the Hilbert--Schmidt
and operator norms, respectively, we have by Plancherel's formula
\begin{equation}\label{eq:finite-group-plancherel}
 \sum_{\varrho\in\widehat G}(\dim\varrho)
       \|\widehat\sigma(\varrho)\|_{\rm HS}^2
       =|G|\|\sigma\|_{\ell^2(G)}^2.
\end{equation}
In particular, for each $\varrho\in\widehat G$,
\[
 \|\widehat\sigma(\varrho)\|_{\rm op}^2
 \leq \|\widehat\sigma(\varrho)\|_{\rm HS}^2
 \leq \frac{|G|}{\dim\varrho}\|\sigma\|_{\ell^2(G)}^2.
\]
If $W$ is a nonzero invariant subspace for a unitary representation
$\varrho$, write $W=\bigoplus_j W_j$ as an orthogonal sum of irreducible
subspaces. Then \cite[Lemma~3.12]{pascadi} gives
\begin{equation}\label{eq:finite-group-operator-norm}
 \bigl\|\widehat\sigma(\varrho)\vert_W\bigr\|_{\rm op}
 =\max_j\bigl\|\widehat\sigma(\varrho\vert_{W_j})\bigr\|_{\rm op}.
\end{equation}

On the space spanned by the translates of $F$, we use
\eqref{eq:finite-group-operator-norm} to apply Plancherel on each
irreducible summand. The next lemma supplies the dimension bound needed
in \eqref{eq:finite-group-plancherel}.

\begin{lemma}\label{lem:short-band-dimension}
Fix $0<c\le1$. For all sufficiently large $q$, let $1\le H\le q^{1-c}$
and let $F$ be a function on $\Z/q\Z$ with
\[
 \operatorname{supp}\widehat F\subset\{m\bmod q:0<|m|_q\le H\}.
\]
Extend $F$ by zero to $\mathbb P^1(\Z/q\Z)$ and write
\[
 W=\operatorname{span}\{\rho_q(g)F:g\in\SL_2(\Z/q\Z)\}
   =\bigoplus_j W_j
\]
as an orthogonal sum of irreducible invariant subspaces. Then, as
$q\to\infty$,
\[
 \dim W_j\geq q^{c-o(1)}\qquad\text{for every }j.
\]
\end{lemma}
\begin{proof}
For $d\mid q$, write $x\bmod d$ for the reduction of a projective point
$x$ modulo $d$ \cite[Notation~3.13]{pascadi}. Following
\cite[Definition~4.2 and Notation~4.7]{pascadi}, put
\[
 V_q(d)=\{x\mapsto f(x\bmod d):f\in V_d\}
\]
and let $P_q(d)$ be the orthogonal projection from $V_q$ onto $V_q(d)$.
In particular, $V_q(1)$ is the space of constant functions.
By \cite[Lemmas~3.15 and~4.8]{pascadi},
\begin{equation}\label{eq:projective-fiber-average}
 (P_q(d)F)(x)
 =\frac{|\mathbb P^1(\Z/d\Z)|}{|\mathbb P^1(\Z/q\Z)|}
   \sum_{\substack{y\in\mathbb P^1(\Z/q\Z)\\y\bmod d=x\bmod d}} F(y).
\end{equation}

We first show that $P_q(d)F=0$ for $d<q/H$. If $x\bmod d$ lies
outside the affine chart, the sum in \eqref{eq:projective-fiber-average}
vanishes since every affine point reduces to an affine point.
If $x\bmod d=[a:1]$, the affine points in the fiber are exactly
$[a+\ell d:1]$ for $0\leq\ell<q/d$. By Fourier inversion
\eqref{eq:discrete-fourier-inversion} and character orthogonality
\eqref{eq:residue-class-indicator} with $N=q/d$, $b=m$ and $r=0$, we obtain
\[
 \begin{aligned}
 \sum_{\ell=0}^{q/d-1}F(a+\ell d)
 &=\sum_{m\bmod q}\widehat F(m)e(ma/q)
                   \sum_{\ell=0}^{q/d-1}e(m\ell d/q)\\
 &=\frac{q}{d}\sum_{\substack{m\bmod q\\q/d\mid m}}\widehat F(m)e(ma/q).
 \end{aligned}
\]
When $d<q/H$, each nonzero frequency in the last sum has
$|m|_q\geq q/d>H$. The support condition on $\widehat F$ excludes
these frequencies and $m=0$, so \eqref{eq:projective-fiber-average}
gives $P_q(d)F=0$.

Write $p^j\parallel d$ if $p^j\mid d$ and $p^{j+1}\nmid d$. Following
\cite[Definition~4.5]{pascadi}, we set
\[
 V_{p^j}^\circ=V_{p^j}(p^{j-1})^\perp\subset V_{p^j},
 \qquad
 V_d^\circ=\bigotimes_{p^j\parallel d}V_{p^j}^\circ,
 \qquad
 \rho_d^\circ=\rho_d\vert_{V_d^\circ},
\]
where $j\geq1$ and $V_1^\circ=V_1$. We use the identification
$V_q(d)\cong V_d$ from \cite[(4.2)]{pascadi}. In particular,
$V_{p^k}(p^{k-1})\cong V_{p^{k-1}}$, so
\[
 V_{p^k}=V_{p^k}(p^{k-1})\oplus V_{p^k}^\circ
 \cong V_{p^{k-1}}\oplus V_{p^k}^\circ.
\]
Iterating this decomposition, we obtain from \cite[Notation~4.4]{pascadi}
\[
 V_q=\bigotimes_{p^k\parallel q} V_{p^k}
    =\bigotimes_{p^k\parallel q}\left(\bigoplus_{j=0}^{k}V_{p^j}^\circ\right)
    =\bigoplus_{d\mid q} V_d^\circ.
\]
Under the identification $V_q(d)\cong V_d$, each $V_d^\circ$ is an
invariant subspace of $V_q(d)$, with the corresponding representation
$\rho_d^\circ\circ\pi_d$ by \cite[Lemma~4.3]{pascadi}. For $d<q/H$, the
identity $P_q(d)F=0$ gives
$F\perp V_d^\circ$. By invariance of the summands,
\[
 W\subset\bigoplus_{\substack{d\mid q\\d\geq q/H}}V_d^\circ.
\]
For each $W_j$, choose $d\geq q/H$ for which the orthogonal projection
onto $V_d^\circ$ is nonzero on $W_j$. This projection commutes with the
action, so its kernel in the irreducible space $W_j$ is zero. Thus the
image is an irreducible subrepresentation of $\rho_d^\circ\circ\pi_d$
of dimension $\dim W_j$.
Since $\pi_d$ is surjective, \cite[Proposition~4.6]{pascadi} gives
\[
 \dim W_j\geq d^{1-o(1)}\geq q^{c-o(1)},
\]
since $q^c\leq q/H\leq d\leq q$.
\end{proof}

\section{Arithmetic decorrelation}
\label{sec:arithmetic}

We prove Theorem~\ref{thm:intro:decorrelation} by first bounding a
convolution power of $\nu_q$ from \eqref{eq:interval-measures}. We use
this bound to estimate the Kloosterman sum expression below and deduce
decorrelation for trigonometric polynomials. Fej\'er approximation
then gives the result for functions of bounded variation.

For $q\geq2$, let $A/q$ be uniformly distributed on $\Sigma_q$ and
let $B$ be the unique integer with $1\leq B<q$ and $AB\equiv-1\pmod q$.
With expectation taken over $A$, \eqref{eq:kloosterman-expansion} gives,
for $F,G:\Z/q\Z\to\C$,
\begin{equation}\label{eq:joint-expectation-kloosterman}
 \begin{aligned}
 \E[F(A)G(B)]
 &=\frac1{\varphi(q)}\enspace\sideset{}{^*}\sum_{a\bmod q}F(a)G(-a^{-1})\\
 &=\frac1{\varphi(q)}\sum_{m,n\bmod q}\widehat F(m)\widehat G(n)S(m,-n;q).
 \end{aligned}
\end{equation}
When estimating $\E[F(A)G(B)]-\E F(A)\E G(B)$, we may assume
$\widehat F(0)=0$, since subtracting a constant from $F$ leaves this
difference unchanged.

\subsection{Trace estimates and flattening}
\label{subsec:arithmetic-intervals}

We use Zhang's theorem to bound the $\ell^2$ norm of a convolution
power of $\nu_q$ from \eqref{eq:interval-measures}. This bound will be
used in Subsection~\ref{subsec:bilinear-kloosterman} to estimate the
averages over the matrices $g_{s,t}$.

\begin{proposition}
\label{prop:interval-flattening}
Fix $\epsilon>0$ and $0<\gamma<1/2$. There exist
\[
 k=k(\epsilon,\gamma)\in\N,\qquad q_0=q_0(\epsilon,\gamma)
\]
such that for every integer $q\ge q_0$ and all finite intervals
$S,T\subset\Z$,
\[
 \min(|S|,|T|)\ge q^\epsilon
 \quad\Longrightarrow\quad
 \|\nu_q^{*k}\|_{\ell^2(\SL_2(\Z/q\Z))}\le q^{-3/2+\gamma}.
\]
\end{proposition}

We first bound the mass that $\nu_q$ assigns to the sets in
the trace condition \eqref{eq:zhang-trace-hypothesis}.

\begin{lemma}
\label{lem:trace-nonconcentration}
Let $S,T$ be finite integer intervals with $\min(|S|,|T|)\ge H\ge1$.
For every primitive $M\in\operatorname{Mat}_2(\Z/q\Z)$, every
$a\in\Z/q\Z$, and every divisor $d\mid q$ with $d\ge2$,
\[
 \nu_q\bigl\{x\in\SL_2(\Z/q\Z):\operatorname{Tr}(Mx)\equiv a\pmod d\bigr\}
 \le3H^{-1}+\tau(d)^2d^{-1/2}.
\]
\end{lemma}
\begin{proof}
By \eqref{eq:interval-measures},
\[
 \begin{aligned}
 &\nu_q\bigl\{x\in\SL_2(\Z/q\Z):\operatorname{Tr}(Mx)\equiv a\pmod d\bigr\}\\
 &\quad=\frac1{|S|^2|T|^2}\,
 \#\bigl\{(s,s',t,t')\in S^2\times T^2:
     \operatorname{Tr}(Mg_{s,t}^{-1}g_{s',t'})\equiv a\pmod d\bigr\}.
 \end{aligned}
\]
For $M=\begin{pmatrix}\alpha&\beta\\\gamma&\delta\end{pmatrix}$,
\begin{align*}
 \operatorname{Tr}(Mg_{s,t}^{-1}g_{s',t'})
 &=\alpha+\delta+\gamma(s'-s)+(t'-t)P(s,s'),\\
 P(s,s')&=\beta-\alpha s+\delta s'-\gamma ss'.
\end{align*}
For fixed $s,s',t'$, the congruence is linear in $t$ with coefficient
$-P(s,s')$. Recall that the solutions of $ut\equiv v\pmod m$, if any,
form a single residue class modulo $m/\gcd(u,m)$
\cite[\S5.4, Theorem~57]{hardy:wright}. Hence for any integer interval
$I$ of length at least $H$,
\begin{equation}\label{eq:linear-congruence-interval}
 \frac{\#\{t\in I:ut\equiv v\pmod m\}}{|I|}
 \le \frac1H+\frac{\gcd(u,m)}m.
\end{equation}
Applying \eqref{eq:linear-congruence-interval} to $t\in T$ and averaging
over $s,s',t'$, we obtain
\begin{equation}\label{eq:trace-congruence-reduction}
 \begin{aligned}
 &\nu_q\bigl\{x\in\SL_2(\Z/q\Z):\operatorname{Tr}(Mx)\equiv a\pmod d\bigr\}\\
 &\quad\le \frac1H+\frac1{d|S|^2}
       \sum_{s,s'\in S}\gcd(P(s,s'),d)\\
 &\quad= \frac1H+\frac1{d|S|^2}
       \sum_{s,s'\in S}\sum_{\substack{e\mid d\\e\mid P(s,s')}}\varphi(e)\\
 &\quad= \frac1H+\frac1d\sum_{e\mid d}\varphi(e)
    \frac{\#\{(s,s')\in S^2:P(s,s')\equiv0\pmod e\}}{|S|^2}.
 \end{aligned}
\end{equation}
Here we used $\sum_{e\mid n}\varphi(e)=n$.
It remains to count the pairs in the last sum. Write
$P(x,y)=c_0+c_1x+c_2y+c_{12}xy$ with
$(c_0,c_1,c_2,c_{12})=(\beta,-\alpha,\delta,-\gamma)$.
The primitivity of $M$ gives $\gcd(e,c_0,c_1,c_2,c_{12})=1$ for
every $e\mid d$.

\smallskip
\noindent\textbf{Claim.}
For every divisor $e\mid d$,
\[
 \frac{\#\{(x,y)\in S^2:P(x,y)\equiv0\pmod e\}}{|S|^2}
 \le \frac2H+\tau(e)e^{-1/2}.
\]

\begin{proof}[Proof of the claim]
If a prime $p\mid e$ divides $c_1,c_2,c_{12}$, then
$P(x,y)\equiv c_0\not\equiv0\pmod p$ by primitivity, so there are no
solutions modulo $e$.

Suppose now that no prime divisor of $e$ divides all three coefficients.
We can count solutions in either variable, using
\[
 P(x,y)=c_0+c_2y+x(c_1+c_{12}y)
       =c_0+c_1x+y(c_2+c_{12}x).
\]
Let $e_x$ be the product of the prime powers $p^j\parallel e$ for which
$p\nmid c_1$ or $p\nmid c_{12}$, and let $e_y=e/e_x$. Each prime $p$
dividing $e_y$ divides both $c_1$ and $c_{12}$, so $p\nmid c_2$. Thus
\[
 \gcd(c_1,c_{12},e_x)=\gcd(c_2,c_{12},e_y)=1.
\]
Interchanging $x$ and $y$ if necessary, we may assume that
$e_x\geq e_y$, so that $e_x\geq\sqrt e$. Reducing the congruence modulo
$e_x$ and counting first in $x$ as in \eqref{eq:trace-congruence-reduction},
we obtain
\[
 \begin{aligned}
 &\frac{\#\{(x,y)\in S^2:P(x,y)\equiv0\pmod e\}}{|S|^2}\\
 &\qquad\le \frac1H+\frac1{e_x|S|}
                   \sum_{y\in S}\gcd(c_1+c_{12}y,e_x)\\
 &\qquad= \frac1H+\frac1{e_x}\sum_{f\mid e_x}\varphi(f)
    \frac{\#\{y\in S:c_1+c_{12}y\equiv0\pmod f\}}{|S|}.
 \end{aligned}
\]
If $c_1+c_{12}y\equiv0\pmod f$ has a solution for $f\mid e_x$, then
$\gcd(c_{12},f)\mid c_1$. Since $\gcd(c_1,c_{12},e_x)=1$, we have
$\gcd(c_{12},f)=1$ in this case. Thus \eqref{eq:linear-congruence-interval}
gives
\[
 \frac{\#\{y\in S:c_1+c_{12}y\equiv0\pmod f\}}{|S|}
 \le \frac1H+\frac1f.
\]
Consequently the proportion of pairs is at most
\[
 \begin{aligned}
 \frac1H+\frac1{e_x}\sum_{f\mid e_x}\varphi(f)
                    \left(\frac1H+\frac1f\right)
 &=\frac2H+\frac1{e_x}\sum_{f\mid e_x}\frac{\varphi(f)}f\\
 &\le\frac2H+\frac{\tau(e_x)}{e_x}
 \le\frac2H+\tau(e)e^{-1/2}.
 \end{aligned}
\]
\end{proof}

By the claim, the right side of \eqref{eq:trace-congruence-reduction}
is at most
\[
 \frac1H+\frac1d\sum_{e\mid d}\varphi(e)
            \left(\frac2H+\tau(e)e^{-1/2}\right)
 \le 3H^{-1}+\tau(d)^2d^{-1/2}.
\]
\end{proof}

The trace bound extends to every convolution power of $\nu_q$.
This allows us to apply Theorem~\ref{thm:zhang-flattening} repeatedly.

\begin{proof}[Proof of Proposition~\ref{prop:interval-flattening}]
Fix $\epsilon>0$ and $0<\gamma<1/2$. Put $H=\min(|S|,|T|)$ and assume
that $H\geq q^\epsilon$. Let $M,a,d$ be as in
Lemma~\ref{lem:trace-nonconcentration}. For $y\in\SL_2(\Z/q\Z)$,
the matrix $yM$ is again primitive modulo $q$. Hence, by cyclicity
of the trace and Lemma~\ref{lem:trace-nonconcentration}, for every
$l\geq1$ we have
\begin{equation}\label{eq:trace-convolution-bound}
 \begin{aligned}
 &\nu_q^{*l}\bigl\{z\in\SL_2(\Z/q\Z):\operatorname{Tr}(Mz)\equiv a\pmod d\bigr\}\\
 &\quad=\sum_{y\in\SL_2(\Z/q\Z)}\nu_q^{*(l-1)}(y)\,
       \nu_q\bigl\{x\in\SL_2(\Z/q\Z):\operatorname{Tr}(yMx)\equiv a\pmod d\bigr\}\\
 &\quad\le3H^{-1}+\tau(d)^2d^{-1/2}.
 \end{aligned}
\end{equation}
Put $\kappa=\tfrac14\min(\epsilon,\tfrac12)$ and let $\omega,\eta$
be given by Theorem~\ref{thm:zhang-flattening} for these $\gamma$ and
$\kappa$. Since $H^{-1}\leq q^{-\epsilon}\leq d^{-\epsilon}$ and
$\tau(d)\ll_\kappa d^\kappa$ by \eqref{eq:arithmetic-divisor-bounds},
we may choose $q_0=q_0(\epsilon,\gamma)$ so that for all $q\geq q_0$
and $d\mid q$ with $d>q^\omega$,
\begin{equation}\label{eq:flattening-trace-condition}
 3H^{-1}+\tau(d)^2d^{-1/2}
 \le4\tau(d)^2d^{-4\kappa}<d^{-\kappa}.
\end{equation}

Now fix $q\geq q_0$ and put $\rho_j=\nu_q^{*2^j}$ for $j\ge0$. By
\eqref{eq:trace-convolution-bound} and \eqref{eq:flattening-trace-condition},
each $\rho_j$ satisfies \eqref{eq:zhang-trace-hypothesis}.
Since $\rho_{j+1}=\rho_j*\rho_j$ and $\rho_j$ is a probability measure,
Young's inequality \eqref{eq:young-convolution} gives
\[
 \|\rho_{j+1}\|_{\ell^2(\SL_2(\Z/q\Z))}
 \le\|\rho_j\|_{\ell^2(\SL_2(\Z/q\Z))}.
\]
If $\|\rho_j\|_{\ell^2(\SL_2(\Z/q\Z))}>q^{-3/2+\gamma}$,
Theorem~\ref{thm:zhang-flattening} improves this to
\[
 \|\rho_{j+1}\|_{\ell^2(\SL_2(\Z/q\Z))}
 <q^{-\eta}\|\rho_j\|_{\ell^2(\SL_2(\Z/q\Z))}.
\]

Choose an integer $J$ with $J\eta>3/2-\gamma$. If
$\|\rho_J\|_{\ell^2(\SL_2(\Z/q\Z))}>q^{-3/2+\gamma}$, the same holds
for every $j<J$ by monotonicity. Iterating the last inequality, we get
\[
 \|\rho_J\|_{\ell^2(\SL_2(\Z/q\Z))}
 \le q^{-J\eta}\|\rho_0\|_{\ell^2(\SL_2(\Z/q\Z))}
 \le q^{-J\eta}<q^{-3/2+\gamma},
\]
since $\rho_0$ is a probability measure. This contradiction proves the
proposition with $k=2^J$.
\end{proof}

\subsection{Bilinear Kloosterman sums}
\label{subsec:bilinear-kloosterman}

We use Proposition~\ref{prop:interval-flattening} to estimate the
Kloosterman sum expression in \eqref{eq:joint-expectation-kloosterman}.
In the next subsection, imposing $B\equiv r\pmod N$ by
\eqref{eq:residue-class-indicator} introduces factors
$e(kB/N)=e((kq/N)B/q)$. As $kq/N$ can be nonintegral, the proposition
allows a real center for the interval containing the Fourier support of $G$.

\begin{proposition}
\label{prop:bilinear}
Fix $0<c\le1$. There exist $\delta_c>0$ and $q_0=q_0(c)$ such that
the following holds:
Let $q\ge q_0$ be an integer, and let $\xi\in\R$ and $0\le H\le q^{1-c}$.
Suppose that $F,G:\Z/q\Z\to\C$ satisfy
\[
 \operatorname{supp}\widehat F\subset\{m\bmod q:0<|m|_q\le H\},
 \qquad
 \operatorname{supp}\widehat G\subset\{n\bmod q:|n-\xi|_q\le H\}.
\]
Then
\begin{equation}\label{eq:bilinear-kloosterman}
 \left|\sum_{m,n\bmod q}\widehat F(m)\widehat G(n)S(m,-n;q)\right|
 \ll_c q^{1-\delta_c}\|F\|_{L^2(\Z/q\Z)}\|G\|_{L^2(\Z/q\Z)}.
\end{equation}
Moreover, for $A$ and $B$ as in \eqref{eq:joint-expectation-kloosterman},
\begin{equation}\label{eq:shifted-band-decorrelation}
 \left|\mathbb E[F(A)G(B)]-\mathbb EF(A)\mathbb EG(B)\right|
 \ll_c q^{-\delta_c}\|F\|_{L^2(\Z/q\Z)}\|G\|_{L^2(\Z/q\Z)}.
\end{equation}
\end{proposition}

\begin{proof}
\emph{Step 1. Rewrite the sum on the projective line.}
To prove \eqref{eq:bilinear-kloosterman}, we may assume $F\ne0$,
so the support condition gives $H\geq1$. Since $H\leq q^{1-c}$, we
have $4H<q$ for sufficiently large $q$. By \eqref{eq:kloosterman-expansion},
we need to estimate $\sideset{}{^*}\sum_{b\bmod q}F(b)G(-b^{-1})$. Following
\cite[proof of Corollary~4.11]{pascadi}, we write each factor as a
weighted average of its translates.

Let $\chi$ be a smooth function supported in $[-2,2]$ and equal to one
on $[-1,1]$. For $\zeta\in\R$ and $t\in\Z/q\Z$, put
\[
 h_\zeta(t)=\sum_{n\in\Z}\chi\!\left(\frac{n-\zeta}{H}\right)e(nt/q).
\]
By character orthogonality \eqref{eq:residue-class-indicator} with
$N=q$, $b=n$ and $r=m$,
\[
 \widehat h_\zeta(m)=\sum_{n\equiv m\,(\mathrm{mod}\,q)}
                  \chi\!\left(\frac{n-\zeta}{H}\right).
\]
Since $4H<q$, $\widehat h_\zeta(m)=1$ for $|m-\zeta|_q\leq H$.
By Fourier inversion \eqref{eq:discrete-fourier-inversion} and the
support conditions, for every unit $b$,
\[
 F(b)=\frac1q\sum_{s\bmod q}h_0(s)F(b-s),\qquad
 G(-b^{-1})=\frac1q\sum_{t\bmod q}h_\xi(t)G(-b^{-1}-t).
\]
Set $a=b-s$. When $a+s$ is a unit, $g_{s,t}[a:1]$ has affine
coordinate $-b^{-1}-t$. Otherwise $g_{s,t}[a:1]$ lies outside the
affine chart. With $F$ and $G$ extended by zero as in
Subsection~\ref{subsec:arithmetic-projective}, we can sum over the
whole projective line to obtain
\begin{equation}\label{eq:composite-projective-completion}
 \sideset{}{^*}\sum_{b\bmod q}F(b)G(-b^{-1})
 =\frac1{q^2}\sum_{s,t\bmod q}h_0(s)h_\xi(t)
       \sum_{a\in\mathbb P^1(\Z/q\Z)}F(a)G(g_{s,t}a).
\end{equation}

\smallskip
\noindent\emph{Step 2. Split the sums into intervals.}
We use the decay of $h_\zeta$ to split the sums over $s$ and $t$ in
\eqref{eq:composite-projective-completion}. Write
$\widehat\chi(u)=\int_{\R}\chi(x)e(-xu)\,dx$. Poisson summation gives
\[
 \begin{aligned}
 h_\zeta(t)&=H e(\zeta t/q)\sum_{j\in\Z}e(-\zeta j)
               \widehat\chi\bigl(H(j-t/q)\bigr),\\
 |h_\zeta(t)|&\ll H(1+H|t|_q/q)^{-3},
 \end{aligned}
\]
where the bound follows from the rapid decay of $\widehat\chi$ and
is uniform in $\zeta$.

Put $L=\lceil q/H\rceil$ and choose representatives $-q/2\leq t<q/2$.
We split this range into the central interval $|t|<L$ and the positive
and negative intervals where $2^jL\leq |t|<2^{j+1}L$ for $j\geq0$.
Extend each nonempty interval with fewer than $L$ points to length $L$,
and denote the resulting family by $\mathcal I$.

For each $I\in\mathcal I$, choose $b_I>0$ so that $|h_\zeta(t)|\leq b_I$
on the original interval for every $\zeta$. By the decay bound, we may
take $b_I\ll H$ for the central interval and $b_I\ll H2^{-3j}$ for each
interval at index $j$. Set $u_{\zeta,I}=h_\zeta/b_I$ on the original
interval and set it to zero on any points added to $I$.
The central interval has length at most $2L$, and each interval at
index $j$ has length at most $2^jL$. Thus, on the chosen representatives,
\begin{equation}\label{eq:completion-interval-majorants}
 \begin{gathered}
 h_\zeta=\sum_{I\in\mathcal I}b_Iu_{\zeta,I}\mathbf1_I,\qquad
 b_I\ge0,\quad |u_{\zeta,I}|\le1,\quad |I|\ge L,\\
 \sum_{I\in\mathcal I}b_I|I|
 \ll HL\left(1+2\sum_{j\ge0}2^{-2j}\right)\ll q.
 \end{gathered}
\end{equation}

\smallskip
\noindent\emph{Step 3. Estimate the average for each pair of intervals.}
Inserting \eqref{eq:completion-interval-majorants} into
\eqref{eq:composite-projective-completion} gives a sum of weighted
averages over pairs of intervals. We show that for some $\delta_0>0$
depending only on $c$,
\begin{equation}\label{eq:weighted-projective-average}
 \left|\frac1{|S||T|}\sum_{s\in S}\sum_{t\in T}u_sv_t
       \sum_{a\in\mathbb P^1(\Z/q\Z)} F(a)G(g_{s,t}a)\right|
 \leq q^{-\delta_0}\|F\|_{\ell^2}\|G\|_{\ell^2}
\end{equation}
whenever $S,T\in\mathcal I$ and $|u_s|,|v_t|\leq1$. Here the
$\ell^2$ norms are taken on $\mathbb P^1(\Z/q\Z)$.

Fix $S,T$ and the weights as above, and put
\[
 \sigma=\frac1{|S||T|}\sum_{s\in S}\sum_{t\in T}
          u_sv_t\delta_{g_{s,t}\bmod q}.
\]
Recall from \eqref{eq:projective-representation} that
$(\rho_q(g)F)(x)=F(g^{-1}x)$. For each $s,t$, the substitution
$x=g_{s,t}a$ gives $F(a)=(\rho_q(g_{s,t})F)(x)$. Exchanging the order
of summation, we write the left hand side of
\eqref{eq:weighted-projective-average} as
\[
 \begin{aligned}
 &\left|\sum_{x\in\mathbb P^1(\Z/q\Z)}
   \left(\frac1{|S||T|}\sum_{s\in S}\sum_{t\in T}
        u_sv_t\,\rho_q(g_{s,t})F\right)(x)G(x)\right|\\
 &\qquad=\left|\sum_{x\in\mathbb P^1(\Z/q\Z)}
             (\widehat\sigma(\rho_q)F)(x)G(x)\right|
 \leq \|\widehat\sigma(\rho_q)F\|_{\ell^2}\|G\|_{\ell^2},
 \end{aligned}
\]
where the inequality is Cauchy--Schwarz. It remains to bound the operator
norm of $\widehat\sigma(\rho_q)$ on the space $W$ of
Lemma~\ref{lem:short-band-dimension}.

For $\mu_q,\nu_q$ as in \eqref{eq:interval-measures}, the bound
$|u_sv_t|\leq1$ gives $|\sigma|\leq\mu_q$. With
$\lambda=\widetilde\sigma*\sigma$, we have
\[
 |\lambda|\leq|\widetilde\sigma|*|\sigma|
 \leq\widetilde\mu_q*\mu_q=\nu_q,
 \qquad |\lambda^{*k}|\leq\nu_q^{*k}\quad(k\geq1).
\]
Since $\min(|S|,|T|)\geq L\geq q^c$,
Proposition~\ref{prop:interval-flattening} with $\epsilon=c/2$ and
$\gamma=c/4$ gives
\[
 \|\lambda^{*k}\|_{\ell^2(\SL_2(\Z/q\Z))}
 \leq\|\nu_q^{*k}\|_{\ell^2(\SL_2(\Z/q\Z))}\leq q^{-3/2+c/4},
\]
where $k=k(c/2,c/4)$.
For each irreducible summand $W_j$ of $W$, write
$\varrho=\rho_q\vert_{W_j}$. The convolution and adjoint identities give
\[
 \widehat{\lambda^{*k}}(\varrho)
 =\bigl(\widehat\sigma(\varrho)^*\widehat\sigma(\varrho)\bigr)^k,
 \qquad
 \|\widehat{\lambda^{*k}}(\varrho)\|_{\rm op}
 =\|\widehat\sigma(\varrho)\|_{\rm op}^{2k}.
\]
The norm identity uses the nonnegative eigenvalues of
$\widehat\sigma(\varrho)^*\widehat\sigma(\varrho)$. By
\eqref{eq:finite-group-plancherel} and $|\SL_2(\Z/q\Z)|\leq q^3$
\cite[(3.24)]{pascadi},
\[
 \begin{aligned}
 (\dim\varrho)\|\widehat\sigma(\varrho)\|_{\rm op}^{4k}
 &\le(\dim\varrho)\|\widehat{\lambda^{*k}}(\varrho)\|_{\rm HS}^2\\
 &\le q^3\|\lambda^{*k}\|_{\ell^2(\SL_2(\Z/q\Z))}^2
 \le q^{c/2}.
 \end{aligned}
\]
By Lemma~\ref{lem:short-band-dimension}, $\dim\varrho\geq q^{c-o(1)}$,
so
\[
 \|\widehat\sigma(\varrho)\|_{\rm op}^{4k}
 \le \frac{q^{c/2}}{\dim\varrho}
 \le q^{-c/2+o(1)}
 \le q^{-c/4}
\]
for all sufficiently large $q$. Taking the $4k$th root and applying
\eqref{eq:finite-group-operator-norm} on $W$ gives
\[
 \|\widehat\sigma(\rho_q)F\|_{\ell^2}
 \leq \max_j\|\widehat\sigma(\rho_q\vert_{W_j})\|_{\rm op}\,\|F\|_{\ell^2}
 \leq q^{-\delta_0}\|F\|_{\ell^2},
 \qquad \delta_0=\frac{c}{16k}.
\]
This proves \eqref{eq:weighted-projective-average}.

\smallskip
\noindent\emph{Step 4. Sum the bounds and deduce decorrelation.}
Substituting \eqref{eq:completion-interval-majorants} into
\eqref{eq:composite-projective-completion} gives a sum of averages
over pairs $S,T$, each with coefficient $q^{-2}b_S|S|b_T|T|$. Applying
\eqref{eq:weighted-projective-average} to these averages and using
\eqref{eq:affine-extension-norm} gives
\[
 \begin{aligned}
 \left|\sum_{m,n\bmod q}\widehat F(m)\widehat G(n)S(m,-n;q)\right|
 &\le q^{-2}\left(\sum_{I\in\mathcal I}b_I|I|\right)^2
      q^{-\delta_0}\|F\|_{\ell^2}\|G\|_{\ell^2}\\
 &\ll q^{1-\delta_0}\|F\|_{L^2(\Z/q\Z)}\|G\|_{L^2(\Z/q\Z)}.
 \end{aligned}
\]

By \eqref{eq:joint-expectation-kloosterman}, the preceding estimate
bounds $\E[F(A)G(B)]$, and setting $G=1$ and $\xi=0$ also bounds
$\E F(A)$. Thus
\[
 \begin{aligned}
 &\left|\E[F(A)G(B)]-\E F(A)\E G(B)\right|\\
 &\qquad\le |\E[F(A)G(B)]|+|\E F(A)|\,|\E G(B)|\\
 &\qquad\ll_c \frac{q^{1-\delta_0}}{\varphi(q)}
   \|F\|_{L^2(\Z/q\Z)}
   \bigl(\|G\|_{L^2(\Z/q\Z)}+|\E G(B)|\bigr).
 \end{aligned}
\]
Since $B$ is uniform on the units, Cauchy--Schwarz and
\eqref{eq:arithmetic-discrete-norms} give
\[
 |\E G(B)|\leq \left(\frac q{\varphi(q)}\right)^{1/2}
                    \|G\|_{L^2(\Z/q\Z)}.
\]
As $q/\varphi(q)=q^{o(1)}$ by \eqref{eq:arithmetic-divisor-bounds},
both estimates hold with $\delta_c=\delta_0/2$.
\end{proof}

\begin{remark}
\label{rmk:bilinear}
This is also of independent interest in the
study of bilinear forms with Kloosterman sums.
While much of the recent work in this direction has focused on obtaining
strong power savings near and below the P\'olya--Vinogradov range,
our estimate provides a power saving over the bound
$q\|F\|_{L^2(\mathbb Z/q\mathbb Z)} \|G\|_{L^2(\mathbb Z/q\mathbb Z)}$
throughout the range $H\leq q^{1-c}$ for any fixed $c>0$.

In the prime modulus case, power savings in this long sum regime were
obtained by Shkredov \cite{shk} using non-abelian Fourier analysis and
expansion; see \cite[Sections 1.1 and 2.5]{pascadi} for a discussion.
By exploiting Zhang's flattening theorem, we extend this expansion
based approach to arbitrary moduli.
\end{remark}

\subsection{Decorrelation for trigonometric polynomials}
\label{subsec:arithmetic-decorrelation-proof}

We prove decorrelation for the trigonometric polynomials used in the
Fej\'er approximation. To separate the choices of the second polynomial,
we use \eqref{eq:residue-class-indicator} and truncate the Fourier
expansion of each resulting exponential before applying
Proposition~\ref{prop:bilinear}.

\begin{theorem}\label{thm:arithmetic-decorrelation}
Fix an integer $N\geq1$, $0<c\leq1$ and $M\geq1$. For each integer $q\geq2$, let
$F_q$ and $G_{q,r}$, $r\in\Z/N\Z$, be trigonometric polynomials satisfying
\[
 \begin{gathered}
 \operatorname{supp}\widehat F_q,\ \operatorname{supp}\widehat G_{q,r}
     \subset[-q^{1-c},q^{1-c}]\cap\Z,\\
 \|F_q\|_\infty,\ \|G_{q,r}\|_\infty\le M.
 \end{gathered}
\]
For $A,B$ as in \eqref{eq:joint-expectation-kloosterman}, put
$F=F_q(A/q)$ and $G=G_{q,\,B\bmod N}(B/q)$.
There is $\eta>0$ depending only on $N$ and $c$ such that for all
sufficiently large $q$,
\begin{equation}\label{eq:congruence-factorization}
 \left|\mathbb E(FG)-\mathbb EF\,\mathbb EG\right|
 \ll_{N,c}M^2q^{-\eta}.
\end{equation}
\end{theorem}

\begin{proof}
Subtract $\widehat F_q(0)$ from $F_q$ and keep the notation $F_q$
and $F=F_q(A/q)$. The difference in \eqref{eq:congruence-factorization}
is unchanged, and $\|F_q\|_\infty\leq2M$. Since $q^{1-c}<q$, no nonzero
frequency of $F_q$ is congruent to zero modulo $q$. Thus
$F_q(\cdot/q)$ has mean zero by \eqref{eq:residue-class-indicator}
and has $L^2(\Z/q\Z)$ norm at most $2M$.

For $0\leq k<N$, put $z_k(b)=e(kb/N)$ on $\Z/q\Z$ using the
representative $0\leq b<q$. By \eqref{eq:residue-class-indicator},
\[
 G=\frac1N\sum_{r,k\bmod N}e(-kr/N)G_{q,r}(B/q)z_k(B).
\]
Put $\xi_k=kq/N$. By \eqref{eq:discrete-fourier-inversion},
$\widehat z_k(m)$ is a geometric sum. Character orthogonality
\eqref{eq:residue-class-indicator} gives its value when $\xi_k$ is an
integer, and summing the progression gives its value otherwise,
\[
 \widehat z_k(m)=\frac1q\sum_{b=0}^{q-1}e\bigl((\xi_k-m)b/q\bigr)
 =
 \begin{cases}
 \mathbf 1_{\{m\equiv \xi_k\,(\mathrm{mod}\,q)\}}, & \xi_k\in\Z,\\[3pt]
 \dfrac{1-e(\xi_k)}{q\bigl(1-e((\xi_k-m)/q)\bigr)}, & \xi_k\notin\Z.
 \end{cases}
\]
Put $T=\lceil q^{1-c/2}\rceil$. We retain the frequencies within $T$
of $\xi_k$ by setting
\[
 z_{k,T}(b)=\sum_{\substack{m\bmod q\\|m-\xi_k|_q\leq T}}
                 \widehat z_k(m)e(mb/q).
\]
For $|m-\xi_k|_q>T$, the formula for $\widehat z_k(m)$ gives
$|\widehat z_k(m)|\ll |m-\xi_k|_q^{-1}$, using
$|1-e((\xi_k-m)/q)|\gg |m-\xi_k|_q/q$ in the nonintegral case.
For every integer $j$, at most two residues $m\bmod q$ satisfy
$j<|m-\xi_k|_q\leq j+1$. Since $|z_k|=1$, Parseval's identity
\eqref{eq:arithmetic-discrete-norms} gives
\[
 \|z_{k,T}\|_{L^2(\Z/q\Z)}\le1,\qquad
 \|z_k-z_{k,T}\|_{L^2(\Z/q\Z)}^2
   =\sum_{\substack{m\bmod q\\|m-\xi_k|_q>T}}|\widehat z_k(m)|^2
   \ll \sum_{j\geq T}j^{-2}\ll T^{-1}.
\]

For each $r,k$, the function $b\mapsto G_{q,r}(b/q)z_{k,T}(b)$ has
$L^2(\Z/q\Z)$ norm at most $M$. Multiplication adds frequencies modulo
$q$, so every frequency $n$ of the product satisfies
$|n-\xi_k|_q\leq q^{1-c}+T$. Since $q^{1-c}+T\leq q^{1-c/3}$ for large
$q$, we apply \eqref{eq:shifted-band-decorrelation} with $c/3$ in place
of $c$, $H=q^{1-c}+T$ and $\xi=\xi_k$ to obtain
\[
 \bigl|\E[(F-\E F)G_{q,r}(B/q)z_{k,T}(B)]\bigr|
 \ll_c M^2q^{-\delta_{c/3}}.
\]
To replace $z_{k,T}$ by $z_k$, we use Cauchy--Schwarz and
\eqref{eq:arithmetic-discrete-norms}, since $B$ is uniform on the units.
The error is bounded by
\[
 \begin{aligned}
 &\bigl|\E[(F-\E F)G_{q,r}(B/q)(z_k(B)-z_{k,T}(B))]\bigr|\\
 &\qquad\leq 2M\|F_q\|_\infty
   \left(\frac q{\varphi(q)}\right)^{1/2}\|z_k-z_{k,T}\|_{L^2(\Z/q\Z)}
 \ll M^2\left(\frac q{\varphi(q)}\right)^{1/2}T^{-1/2}.
 \end{aligned}
\]
Substituting the expansion of $G$ into $\E[(F-\E F)G]$ and summing
the bounds over $r,k$ proves \eqref{eq:congruence-factorization},
since $T\ge q^{1-c/2}$ and $q/\varphi(q)=q^{o(1)}$ by
\eqref{eq:arithmetic-divisor-bounds}.
\end{proof}

\subsection{Decorrelation at the short cutoff}
\label{subsec:short-cutoff-decorrelation}

We finish the proof of Theorem~\ref{thm:intro:decorrelation} by Fej\'er
approximation. Lemma~\ref{lem:fejer-approximation} controls the
approximation error on $\Sigma_Q$, and
Theorem~\ref{thm:arithmetic-decorrelation} gives decorrelation for
the resulting polynomials.

\begin{theorem}\label{thm:decorrelation-bv}
Fix an integer $N\geq1$ and $0<\theta<1$.
For each integer $Q\geq2$, let $F_Q$ and $G_{Q,r}$, $r\in\Z/N\Z$,
be functions from $\T$ to $\C$ satisfying
\[
 \|F_Q\|_\infty+\max_r\|G_{Q,r}\|_\infty\ll1,
 \qquad
 \mathrm V(F_Q)+\max_r\mathrm V(G_{Q,r})\ll Q^\theta.
\]
For $A/Q$ and $B/Q$ as in Subsection~\ref{subsec:intro-decorrelation},
put $F=F_Q(A/Q)$ and $G=G_{Q,B\bmod N}(B/Q)$.
Then, for some $\delta>0$ depending only on $N$ and $\theta$,
\[
 \bigl|\E(FG)-\E F\,\E G\bigr|\ll Q^{-\delta}.
\]
\end{theorem}

\begin{proof}
Put $\beta=(1+\theta)/2$ and $L=\lfloor Q^\beta\rfloor$.
For $h=F_Q$ or $h=G_{Q,r}$, Lemma~\ref{lem:fejer-approximation} gives
$\operatorname{supp}\widehat{\mathcal K_L*h}\subset[-L,L]\cap\Z$
and $\|\mathcal K_L*h\|_\infty\leq\|h\|_\infty$. Define
\[
 \widetilde F=(\mathcal K_L*F_Q)(A/Q),\qquad
 \widetilde G=(\mathcal K_L*G_{Q,B\bmod N})(B/Q).
\]
Since $L\leq Q^\beta$, Theorem~\ref{thm:arithmetic-decorrelation}
with $c=1-\beta$ gives
\[
 \bigl|\E(\widetilde F\widetilde G)-\E\widetilde F\,\E\widetilde G\bigr|
 \ll Q^{-\eta}.
\]

For the approximation error, Lemma~\ref{lem:fejer-approximation} and
$Q/\varphi(Q)=Q^{o(1)}$ from \eqref{eq:arithmetic-divisor-bounds} give
\[
 \|h-\mathcal K_L*h\|_{L^2(\Sigma_Q)}^2\ll Q^{\theta-\beta+o(1)}
\]
uniformly for $h=F_Q$ or $h=G_{Q,r}$. Both $A/Q$ and $B/Q$ are uniform
on $\Sigma_Q$. For $G$, split the expectation according to $B\bmod N$
and bound the sum for each $r$ by the sum over all of $\Sigma_Q$. Thus
\[
 \begin{aligned}
 \E|F-\widetilde F|^2&=\|F_Q-\mathcal K_L*F_Q\|_{L^2(\Sigma_Q)}^2,\\
 \E|G-\widetilde G|^2&\leq\sum_{r\in\Z/N\Z}
        \|G_{Q,r}-\mathcal K_L*G_{Q,r}\|_{L^2(\Sigma_Q)}^2.
 \end{aligned}
\]
The uniform supremum bounds, the triangle inequality and
Cauchy--Schwarz now give
\[
 \begin{aligned}
 &\bigl|\E(FG)-\E F\,\E G\bigr|\\
 &\qquad\ll
 \bigl|\E(\widetilde F\widetilde G)-\E\widetilde F\,\E\widetilde G\bigr|
   +\bigl(\E|F-\widetilde F|^2\bigr)^{1/2}
   +\bigl(\E|G-\widetilde G|^2\bigr)^{1/2}\\
 &\qquad\ll Q^{-\eta}+Q^{-(\beta-\theta)/2+o(1)}
 \ll Q^{-\delta},
 \end{aligned}
\]
for some $\delta>0$ depending only on $N$ and $\theta$.
\end{proof}

\section{Simultaneous coupling at two cutoffs} \label{sec:coupling}

We construct a coupling between a uniformly distributed primitive rational point of denominator $Q$ and a Lebesgue uniform point of $(0,1)$. The same coupled pair
will be used simultaneously at the two cutoffs
\[ R_\theta=Q^{\theta/2}, \qquad R_1=Q^{1/2},
\qquad 0<\theta<1.
\]
Our construction also allows a fixed congruence condition modulo $N$ for the modular symbol application. 

Throughout this section, put
\[ \Ac_Q =\{1\le a<Q:(a,Q)=1\}, \qquad \Sigma_Q=\{a/Q:a\in\mathcal A_Q\}.\]
For $N\ge1$ and $r\pmod N$, define
\[ \mathcal A_{Q,r}=\{a\in\mathcal A_Q:a\equiv r\pmod N\}, \qquad \Sigma_{Q,r}=\{a/Q:a\in\mathcal A_{Q,r}\}.\]
A residue class $r$ will be called admissible if $\gcd(r,\gcd(Q,N))=1$. 

Recall that for a bounded Lipschitz function $g:[0,1]\to\mathbb R$, the normalized centered continued fraction costs are
\[ \widehat C_R^\pm(x)=\frac{C_R^\pm(x)-m_g\log R}{\sqrt{\log Q}}.\]
In particular, our normalization is always $\sqrt{\log Q}$, independently of the cutoff $R$.

\subsection{Primitive points in short intervals}

We first establish a counting estimate that is uniform in the location of an interval.

\begin{lemma} \label{lem:primitive-counting}
Fix $N\ge1$ and put
\[ H=N\left\lceil \exp((\log Q)^{1/3})\right\rceil, \qquad \rho_{Q,N} =\frac1N \prod_{\substack{p\mid Q\\p\nmid N}} \left(1-\frac1p\right). \]
For all sufficiently large $Q$, admissible $r\pmod N$, and interval $J \subset [0,Q)$ of length $h\ge H$,  \begin{equation}\label{eq:primitive-counting}
\#\{a\in J\cap\mathbb Z: (a,Q)=1,\ a\equiv r\pmod N\} =\rho_{Q,N}h\bigl(1+O_N((\log Q)^{-8})\bigr).
\end{equation}
\end{lemma}

\begin{proof}
Let $L=\log Q$ and $\Pc=\{d: d \text{ is prime}, d\mid Q,\ d\nmid N\}$. For an admissible $r$, primes dividing both $Q$ and $N$ are already excluded by the progression condition. Hence only the primes in $\mathcal P$ need to be removed.

For every squarefree integer $d$ whose prime factors belong to $\mathcal P$, the Chinese Remainder Theorem gives
\[\#\{a\in J\cap\mathbb Z:
a\equiv r\pmod N,\ d\mid a\}
=\frac{h}{Nd}+O(1).\]
We truncate inclusion-exclusion at consecutive
orders $k-1$ and $k$, with $k$ even. The Bonferroni inequalities then yield
\begin{align} \label{eq:bonferroni}
\bigl| \#(J\cap\mathcal A_{Q,r})-\rho_{Q,N}h \bigr| &\ll
\frac{h}{N}\frac{1}{k!} \left(\sum_{d \in \Pc}1/d \right)^k
+(k+1)(|\Pc|+1)^k.
\end{align}

Ordering the primes in $\mathcal P$ increasingly, we have
\[ |\Pc| \ll L,\qquad \sum_{d \in \Pc}1/d  \le\log(|\Pc|+1),\qquad \rho_{Q,N}^{-1}\le N(|\Pc|+1). \]
Choose $k=2\lceil10\log L\rceil$. Since $k!\ge(k/e)^k$, the first term in \eqref{eq:bonferroni}, divided by $\rho_{Q,N}h$, is $O(L^{-10})$. For $h\ge H$, the second term is at most
\[ \frac{N(k+1)(|\Pc|+1)^{k+1}}{H} \le \exp\bigl(O_N((\log L)^2)-L^{1/3}\bigr)=O_N(L^{-10}). \]
This proves \eqref{eq:primitive-counting}.
\end{proof}

\begin{remark}\label{eq:H-properties}
The choice of $H$ is convenient, not necessarily optimal, because
\[
H=Q^{o(1)}, \qquad H/Q \longrightarrow 0, \qquad H^{-1}\longrightarrow0,\qquad \frac{\log H}{\sqrt{\log Q}}\longrightarrow0.
\]
The last condition makes restoration of the lost digits negligible for a CLT.
\end{remark}

\subsection{Coupling blocks and cutoff geometry}

Partition $[0,Q)$ into consecutive intervals $J_j$ of length $H$, together with a final interval of
length less than $H$. For such $J$ of length $H$, by Lemma \ref{lem:primitive-counting}, $\P_Q[A \in J \cap \Ac_Q]=H/Q \cdot (1+O( (\log Q)^{-8} ))$. On the other hand, for $U \sim \mathrm{Unif}(0,1)$, $\P_{\rm Leb}[QU \in J]=H/Q$. Hence two probabilities are almost the same so that we couple $A$ and $QU$ in the same block.

We formalize the idea as follows. Write
\[ u_j=\frac{\#(J_j\cap \Ac_{Q,r})}{\#(\Ac_{Q,r})},\qquad v_j=\frac{|J_j|}{Q}.
\]
By Lemma \ref{lem:primitive-counting}, the total variation distance between these block distributions is
\[ \Delta_Q:=\frac12\sum_j|u_j-v_j| \ll_N (\log Q)^{-8}. \]
Indeed, the counting estimate applies to every full block and to $[0,Q)$. The discrepancy for the final short block is bounded by the sum of the discrepancies for the full blocks.

We maximally couple the two block labels, and then sample within each block according to the respective conditional distributions. This gives a coupling $(x_{Q,r},U)$ satisfying $x_{Q,r}\sim\operatorname{Unif}(\Sigma_{Q,r})$, $U\sim\operatorname{Unif}(0,1)$ and
\begin{equation}\label{eq:coupling-distance}
\P_\Pi\left( |x_{Q,r}-U|>\frac{H}{Q} \right) \leq \Delta_Q \ll_N (\log Q)^{-8}
\end{equation}
where $\Pi$ denotes the coupling probability whose marginal is exactly uniform on $\Sigma_{Q,r}$ and Lebesgue uniform on $(0,1)$. Importantly, this coupling is independent of the cutoff and depends only on $Q,N$ and $r$.

The purpose of the following lemma is to control the discrepancy between cutoff sums at two nearby points, when a continued fraction cylinder boundary lies between them. By temporarily lowering the cutoffs from $R_\th$ to $R_\th/H$, we ensure that any two points at distance at most $H/Q$ cross at most one boundary, and have a uniformly bounded discrepancy at $R_\th/H$.

Restoring the original cutoffs costs only $O(1+\log H)$, which is negligible after normalization by $\sqrt{\log Q}$. This provides the key deterministic ingredient for the simultaneous coupling at $R_\theta$ and $R_1$.

\begin{lemma} \label{lem:coupling-geometry}
For every $R\ge1$, there is a finite set $\mathcal B_R\subset [0,1]$
such that the stopped word $(a_1, \ldots, a_{n_R})$ at the cutoff $R$ is constant on each
complementary interval and
\[ \mathcal B_R \subset \left\{ p/q \pmod1:(p,q)=1,\ 1\le q\le2R \right\}. \]
In particular, $|\mathcal B_R|\ll R^2$ and $\operatorname{dist}(b,b') \ge\frac1{4R^2}$ with $b\ne b'$.
The following cost bounds hold uniformly:

\begin{enumerate}
\item[(i)]
$C_R^-$ and the forward and reverse finite-state sums are constant on a cell. Their jumps have size $O(\|g\|_\infty)$ or $O(\|w\|_\infty)$.

\item[(ii)]
$C_R^+$ has Lipschitz constant $O(\operatorname{Lip}(g)R^2)$ on a cell and jumps of size $O(\|g\|_\infty)$.

\item[(iii)]
A rational boundary value is one of its one-sided values. At the endpoint $0=1$
we set every cutoff sum equal to zero. The same jump estimates remain valid.
\end{enumerate}

Moreover, for all sufficiently large $Q$,  $x,y\in(0,1)$ satisfying $|x-y|\le H/Q$ obey
\begin{equation}\label{eq:lowered-cutoff-bound}
\max_{t \in \{\th,1\}} |C_{R_t/H}^\varepsilon(x)
-C_{R_t/H}^\varepsilon(y)|
\ll_g 1,
\qquad \varepsilon\in\{+,-\}.
\end{equation}
After restoring the original cutoffs, we have
\begin{equation}\label{eq:restored-cutoff-bound}
\max_{t\in\{\theta,1\}}
|C_{R_t}^\varepsilon(x)
-C_{R_t}^\varepsilon(y)|
\ll_g 1+\log H.
\end{equation}
The analogous bounds hold for bounded finite state costs, uniformly over their fixed finite set of initial states.
\end{lemma}

\begin{proof}
Let $L=\log Q$, $R_t=Q^{t/2}$ and $T_t=R_t/H$ for $t \in \{\th,1\}$.

We first establish the boundary geometry. A prefix with convergent denominator $q_i \le R$
defines a continued fraction cylinder set with endpoints
\[ \frac{p_i}{q_i}, \qquad \frac{p_i+p_{i-1}}{q_i+q_{i-1}}. \]
Their reduced denominators are at most $2R$. Removing these endpoints leaves intervals on
which the stopped word is constant. Thus $\mathcal B_R$ consists of $O(R^2)$ reduced
rationals with denominators at most $2R$. Distinct such rationals are separated by
at least $(4R^2)^{-1}$.

To prove the jump bounds, consider a rational boundary $b=[0;a_1,\ldots,a_\ell]$.  Its two finite continued fraction expansions are
\[ [0;a_1,\ldots,a_\ell]=[0;a_1,\ldots,a_{\ell-1},a_\ell-1,1]. \]
The two limiting words share their initial digits and differ only in their last one or
two qualifying terms. Since the summands are bounded, the reversed and finite-state costs
have uniformly bounded jumps. The same holds for the forward Gauss sum: the common-prefix terms have identical limits, and only the terminal qualifying contributions differ.

On a complementary interval, the reversed and finite-state costs depend only on the
fixed word and are therefore constant. For the forward sum $C_R^+$, the inverse branch
derivative bound gives $|(T^i)'(x)|\ll q_i(x)^2$. 
Since $q_{i+2}\ge 2q_i$, we have
\[
\sum_{i<n_R(x)}q_i(x)^2\ll R^2,
\]
which proves (ii). The canonical rational and the endpoint convention give (iii).

We now compare the costs at the reduced cutoffs $T_t$. Suppose that
$|x-y|\le H/Q$. The separation of distinct boundaries in $\mathcal B_{T_t}$ gives
\[
4T_t^2|x-y|
\le
4\frac{R_t^2}{H^2}\frac HQ
=
\frac{4Q^{t-1}}H
\le\frac4H<1.
\]
Consequently, the interval between $x$ and $y$ contains at most one boundary
of $\mathcal B_{T_t}$.

If there is no boundary, the two points belong to the same cell, and (i)--(ii) give
\[
|C_{T_t}^\varepsilon(x)
-C_{T_t}^\varepsilon(y)|
\ll_g T_t^2|x-y|.
\]

If there is one boundary $b$ between them, we compare the values on either side with
their corresponding one-sided limits at $b$. By (i)--(iii), the jump at $b$ is bounded,
and the variation within each cell gives
\[
\begin{aligned}
|C_{T_t}^\varepsilon(x)
-C_{T_t}^\varepsilon(y)| &\ll_g
1+T_t^2\bigl(|x-b|+|b-y|\bigr)\\
&=
O_g(1+T_t^2|x-y|).
\end{aligned}
\]
This argument also covers the case where $x$ or $y$ is itself a boundary, by (iii).

Since
\[
T_t^2|x-y|
\le \frac{Q^{t-1}}H
\le H^{-1}
\]
we obtain
\[
|C_{T_t}^\varepsilon(x)
-C_{T_t}^\varepsilon(y)|
\ll_g1,
\]
proving \eqref{eq:lowered-cutoff-bound}. The same argument applies to finite-state
costs, which are constant on each cell.

Finally, we restore the original cutoffs. The Fibonacci growth of the convergent
denominators implies that, for $1\le R\le R'$,
\[
0\le n_{R'}(x)-n_R(x)
\ll1+\log(R'/R)
\]
uniformly in $x$. In particular, $n_{R_t}(z)-n_{T_t}(z) \ll1+\log H$. Since all summands are bounded,
\[
|C_{R_t}^\varepsilon(z)
-C_{T_t}^\varepsilon(z)|
\ll_g1+\log H.
\]

Hence we decompose
\[
\begin{aligned}
C_{R_t}^\varepsilon(x)-C_{R_t}^\varepsilon(y)=
\underbrace{
C_{R_t}^\varepsilon(x)
-C_{T_t}^\varepsilon(x)
}_{\text{restoration at }x}+
\underbrace{
C_{T_t}^\varepsilon(x)
-C_{T_t}^\varepsilon(y)
}_{\text{at most one boundary}}+
\underbrace{
C_{T_t}^\varepsilon(y)
-C_{R_t}^\varepsilon(y)
}_{\text{restoration at }y}.
\end{aligned}
\]
The first and third terms are $O_g(1+\log H)$, while the middle term
is $O_g(1)$. This proves \eqref{eq:restored-cutoff-bound} simultaneously for $t\in\{\theta,1\}$.
The finite state assertion follows by exactly the same argument.
\end{proof}

\subsection{Simultaneous coupling}

We now establish the coupling estimate used throughout the rest of the paper.

\begin{theorem}
\label{thm:coupling}
Fix $N\ge1$ and $0<\theta<1$. For sufficiently large $Q$ and every admissible residue class $r\pmod N$,
the coupling $(x_{Q,r},U)$ constructed above satisfies, for each $\varepsilon\in\{+,-\}$,
\begin{equation}
\label{eq:simultaneous-coupling}
\max_{t\in\{\theta,1\}}
\left|
\widehat C_{R_t}^{\varepsilon}(x_{Q,r}) -\widehat C_{R_t}^{\varepsilon}(U)
\right|
\xrightarrow{\mathbb P_\Pi}0.
\end{equation}
The same coupled pair is used at both cutoffs.

For the bounded finite state costs defined
in Section~\ref{subsec:finite-state-limit-laws}, the same coupling satisfies
\[
\max_{s\in\mathcal S}
\max_{t\in\{\theta,1\}}
\left|
\widehat I_{R_t}^\varepsilon(x_{Q,r};s)
-
\widehat I_{R_t}^\varepsilon(U;s)
\right|
\xrightarrow{\mathbb P_\Pi}0,
\]
uniformly over admissible residue classes $r$.
\end{theorem}

\begin{proof}
Put $L=\log Q$, $R_t=Q^{t/2}$ and $T_t=R_t/H$ for $t\in\{\theta,1\}$. Since $\theta>0$ is fixed and $H=Q^{o(1)}$,
we have $T_t\geq1$ for sufficiently large $Q$.

By the coupling construction \eqref{eq:coupling-distance}, outside an event of probability $O_N(L^{-8})$, we have
\[|x_{Q,r}-U|\leq H/Q.\]
On this event, the separation of the boundary points at the temporary cutoffs ensures that the interval between $x_{Q,r}$ and $U$ contains at most one boundary point at each
cutoff $T_t$.

By \eqref{eq:lowered-cutoff-bound}, the discrepancy at the temporary cutoffs satisfies
\[\max_{t\in\{\theta,1\}}
|C_{T_t}^\varepsilon(x_{Q,r})
-C_{T_t}^\varepsilon(U)|
\ll_g 1.\]
Restoring the original cutoffs costs $O_g(1+\log H)$ by the Fibonacci growth of the convergent denominators. Consequently, on the same event,
\[\max_{t\in\{\theta,1\}}
|C_{R_t}^\varepsilon(x_{Q,r})
-C_{R_t}^\varepsilon(U)|
\ll_g 1+\log H.\]

Since the deterministic centering cancels, we have
\[\max_{t\in\{\theta,1\}}
|\widehat C_{R_t}^\varepsilon(x_{Q,r})
-\widehat C_{R_t}^\varepsilon(U)|
\ll_g \frac{1+\log H}{\sqrt L}.\]
The right hand side tends to zero by Remark \ref{eq:H-properties}, while the exceptional probability
$O_N(L^{-8})$ also tends to zero.
Importantly, the good event is independent
of the choice of cutoff and orientation $\varepsilon=\pm$.

For bounded finite state costs, the same argument applies by Lemma \ref{lem:coupling-geometry}, uniformly over the finite set of initial states.
\end{proof}

\begin{remark} \label{rmk:coupling}
In fact, the coupling constructed above is valid
simultaneously at all cutoffs $1\leq R\leq Q^{1/2}$ and the coupling itself is independent of the cutoff and the choice of observable.
More precisely, for either $\varepsilon\in\{+,-\}$,
we have
\[\sup_{1\leq R\leq Q^{1/2}}
\frac{|C_R^\varepsilon(x_{Q,r})
      -C_R^\varepsilon(U)|}{\sqrt{\log Q}}
\xrightarrow{\mathbb P_\Pi}0,\]
uniformly over admissible residue classes $r$.
Indeed, on the event $|x_{Q,r}-U|\leq H/Q$,
the boundary argument in Lemma~\ref{lem:coupling-geometry} applies
uniformly to the reduced cutoffs $R/H$ whenever
$R\geq H$, since
\[
4(R/H)^2|x_{Q,r}-U|\leq 4/H.
\]
Restoring the original cutoffs costs $O_g(1+\log H)$ uniformly over $R$. For $R<H$, the same bound follows directly from the Fibonacci growth of the convergent
denominators. The analogous statement holds for bounded
finite state costs, uniformly over the initial
states. 
\end{remark}

\subsection{Coupling errors}

We return to the rational inverse pair
\[
x_+=A/Q,\qquad x_-=B/Q,
\qquad AB\equiv-1\pmod Q.
\]
For each $\varepsilon\in\{+,-\}$, couple $x_\varepsilon\in\Sigma_Q$ with a Lebesgue uniform $U_\varepsilon\in(0,1)$, using the same pair at both cutoffs $R_\theta$ and $R_1$.
Define the coupling error
\[
E_{R_t}^{\varepsilon}
:=
\widehat C_{R_t}^{\varepsilon}(x_\varepsilon)
-
\widehat C_{R_t}^{\varepsilon}(U_\varepsilon),
\qquad 0<t\le1.
\]

Taking $N=1$ in Theorem \ref{thm:coupling} gives, for $\varepsilon\in\{+,-\}$,
\begin{equation}\label{eq:coupling-K}
\max_{t\in\{\theta,1\}}
|E_{R_t}^{\varepsilon}|
\xrightarrow{\mathbb P}0,
\end{equation}
The two endpoint couplings may be realized on a common probability space preserving
the joint law of $(A/Q,B/Q)$, by sampling the continuous partners conditionally on
their respective rational coordinates.

In particular, we have $E_{R_1}^{\varepsilon}-E_{R_\theta}^{\varepsilon}=o_{\mathbb P}(1)$. 
Thus the centered rational increment satisfies
\begin{align}
\label{eq:coupling-increments}
\widehat C_{R_1}^{\varepsilon}(x_\varepsilon)
-\widehat C_{R_\theta}^{\varepsilon}(x_\varepsilon)
\nonumber =
\widehat C_{R_1}^{\varepsilon}(U_\varepsilon)
-\widehat C_{R_\theta}^{\varepsilon}(U_\varepsilon)
+o_{\mathbb P}(1).
\end{align}
The continuous increment on the right hand side will be controlled by the estimate in the following section. 

For modular symbols, the reversed initial state is determined by $[B:Q]\pmod N$.
Conditioning on $B\equiv r\pmod N$ fixes this state, so the congruence uniform
version of Theorem \ref{thm:coupling} applies without assuming $(Q,N)=1$.

\section{Random time continuous limit laws} \label{sec:probthm:cont}

Rather than reading the first $n$ digits for a fixed $n$, our sums $C_R^\pm(x)$ read digits until the denominator of a convergent exceeds the cutoff. Hence it is not possible to directly apply usual CLT arguments even for the case of a continuous initial point.

\subsection{The deterministic centering} \label{sub:deterministic:clock}

Let $\nu$ be the invariant Gauss probability measure and put \[ \delta(x):=-\log x . \]
For $n \in \N$, we have 
\[ S_n \delta(x)=\sum_{i=1}^{n} -\log(T^{i-1} x)= \log(q_n(x)+q_{n-1}(x)T^n x). \]
Since $0<T^n x<1, q_{n-1} \leq q_n$, we have $q_n \leq q_n+q_{n-1} T^n x \leq 2 q_n$ and by taking logarithms, we get $\log q_n(x)=S_n \delta(x)+O(1)$. Thus the function $\delta$ measures the denominator growth of convergents of typical points, i.e. $q_n(x) \asymp e^{S_n \delta(x)}$.

\begin{lemma} \label{prop:tau}
Let $0<\th\leq 1$ and $R_\th=Q^{\th/2}$. Then
\begin{enumerate}
\item $\frac{n_{R_\th}(x)}{\log R_\th} \rightarrow \frac{12 \log 2}{\pi^2}$ almost surely as $Q \to \infty$. 
\item $|S_{n_{R_\th}} \delta - \log R_\th| \leq \max\{ \log 2 , \delta(T^{n_{R_\th}}x) \}$.
\end{enumerate}
\end{lemma}

\begin{proof}
By the Birkhoff ergodic theorem for the Gauss map and the fact that $S_n \delta - \log q_n$ is bounded, for almost every $x$, we have 
\[ \frac{\log q_n(x)}{n} \rightarrow \mu:=\int_0^1 \delta(x) d\nu= \frac{\pi^2}{12 \log 2} \]
as $n \to \infty$, equivalently, $n \sim \frac{\log q_n(x)}{\mu}$. Hence for $\epsilon>0$ and sufficiently large $n$, we have $(\mu-\epsilon)n \leq \log q_n(x) \leq (\mu+\epsilon)n$. Recall that $n_{R_\theta}$ is given by the nonnegative integer such that $q_{n_{R_\th}}(x) \leq Q^{\theta/2}<q_{n_{R_{\th +1}}}(x)$, which gives 
\[ \frac{\log R_\th}{\mu+\epsilon}-1 \leq n_{R_\th} \leq \frac{\log R_\th}{\mu-\epsilon} .\]
By taking $\epsilon \to 0$ together with monotone inversion, we have (1).

By definition, we have $S_{n_{R_\th}} \delta \leq \log q_{n_{R_\th}}+\log 2 \leq \log R_\th+\log 2$. On the other hand, we have $R_\th<q_{n_{R_\th}+1}$ and $\log q_{n_{R_{\th}+1}} \leq S_{n_{R_{\th}+1}} \delta=S_{n_{R_\th}} \delta+\delta(T^{n_{R_\th}} x)$. This yields 
\[
-\delta(T^{n_{R_\th}} x)< S_{n_{R_\th}} \delta - \log R_\th \leq \log 2 
\]
which in turn gives (2).
\end{proof}

Now let 
\[ h:=g-m_g\delta, \qquad m_g=\frac{\int g d\nu}{\int \delta d\nu}. \]
Then the centering becomes 
\begin{align*} 
C_R^+(x)-m_g \log R &=S_{n_R} g-m_g \log R \\
&=S_{n_R}h+m_g(S_{n_R} \delta-\log R) \numberthis \label{eq:det:centering}
\end{align*}

\begin{proposition} \label{id:centered:sum}
Let $0<\th\leq 1$ and $R_\th=Q^{\th/2}$. Then
\[ \frac{C_{R_\th}^+ -m_g \log R_\th}{\sqrt{\log Q}}=\frac{S_{n_{R_\th}}h}{\sqrt{\log Q}}+o_{L^2(\nu)}(1). \]
\end{proposition}

\begin{proof}
Lemma \ref{prop:tau} together with the Fibonacci growth $n_{R_\th} \leq C(\log R_\th+1)$ and the invariance of $\nu$ gives
\[
\nu\left(\max_{0\le i \le C(\log R_\th+1)}\delta(T^i x)>u\right)
\le C'(\log R_\th+1)e^{-u}
\]
for some $C,C'>0$. Integrating this tail bound yields
\[\|S_{n_{R_\th}}\delta- \log R_\th \|_{L^2(\nu)}=O(\log(\log R_\th+2)) \] 
which is $o(\sqrt{\log Q})$. Hence by normalizing \eqref{eq:det:centering} with $1/\sqrt{\log Q}$, the assertion follows.
\end{proof}

\subsection{Deterministic centering for reversed sums} \label{sub:deterministic:clock:rev}

To handle the reversed sums, consider the natural extension of the Gauss map
\[
\widehat T(x,y)
=
\left(Tx,\frac1{a_1(x)+y}\right).
\]
where $a_1(x)=\lfloor 1/x \rfloor$.
It preserves the probability measure
\[
d\widehat\nu(x,y)
=
\frac{dx\,dy}{(\log 2)(1+xy)^2},
\]
whose two coordinate marginals are both $\nu$. We refer to \cite[\S 2.2]{sinai:ulc}
for details.

Write
\[
(x_i,y_i)=\widehat T^i(x,y),
\qquad
A_n g(x,y)=\sum_{i=1}^n g(y_i).
\]
We show that the same deterministic centering \eqref{eq:det:centering} also holds for the reversed cutoff sum.

\begin{proposition}
\label{lem:reverse-centering}
For any $R\geq1$, uniformly in irrational
$(x,y) \in(0,1)^2$, we have
\[  C_R^-(x)-m_g\log R=A_{n_R(x)}h(x,y)+m_g(S_{n_R(x)}\delta(x)-\log R)+O_g(1).\]
Hence for $R_\th=Q^{\th/2}$, $0<\th\leq 1$,
\[ \frac{C_{R_\th}^-(x) -m_g \log R_\th}{\sqrt{\log Q}}=\frac{A_{n_{R_\th}}h(x,y)}{\sqrt{\log Q}}+o_{L^2(\widehat{\nu})}(1). \]
\end{proposition}

\begin{proof}
Put $b(x,y)=\log(1+xy)$. 
A direct calculation gives
\[ \delta(x)-\delta(y_1)=b\circ\widehat T(x,y)-b(x,y).\]
Since $0\leq b\leq\log 2$, summing along the orbit, we have
\begin{equation} \label{eq:reverse-clock} 
S_n\delta(x)-A_n\delta(x,y)=b\circ\widehat T^n(x,y)-b(x,y)=O(1).
\end{equation}

On the other hand, when the second coordinate evaluates at zero, we have
\[y_i(x,0)
=[0;a_i,\ldots,a_1]
=\frac{q_{i-1}(x)}{q_i(x)}.\]
Consequently, $C_R^-(x)=A_{n_R(x)}g(x,0)$.

Although the initial condition $y=0$ is singular with respect to $\widehat\nu$, its contribution can be controlled deterministically. Indeed, the continued fraction inverse branch formula satisfies
$|y_i(x,y)-y_i(x,0)| \leq q_i(x)^{-2}$. 
By the Lipschitz property of $g$ and
the Fibonacci growth of the denominators,
\[ |A_ng(x,y)-A_ng(x,0)| \leq \operatorname{Lip}(g) \sum_{i=1}^n q_i(x)^{-2} \ll_g1. \]
Thus $C_R^-(x)=A_{n_R(x)}g(x,y)+O_g(1)$.

Using $g=h+m_g\delta$ and
\eqref{eq:reverse-clock}, we conclude that
\begin{align*}
C_R^-(x)-m_g\log R&=A_{n_R(x)}h(x,y)+m_g(A_{n_R(x)}\delta(x,y)-\log R)+O_g(1)\\
&=A_{n_R(x)}h(x,y)+m_g(S_{n_R(x)}\delta(x)-\log R)+O_g(1).
\end{align*}
The last assertion then follows as in the proof of Proposition \ref{id:centered:sum}.
\end{proof}

\subsection{Deterministic time CLTs and maximal inequalities}
\label{subsec:clts-maxid}

Let $\delta, \mu, m_g$ and $h=g-m_g \delta$ with $\int h d\nu=0$ be as above. 

Let $\mathcal L$ denote the normalized weighted transfer operator of the Gauss map defined by
\[
\mathcal L\varphi(x)
=
\sum_{a\geq 1}w_a(x)\varphi(u_a(x)),
\]
where
\[
u_a(x)=\frac{1}{a+x},
\qquad
w_a(x)=\frac{1+x}{(a+x)(a+x+1)}.
\]
Note that $\mathcal L1=1$ and it satisfies for $\varphi\in L^1(\nu)$ and $\psi\in L^\infty(\nu)$
\[
\int(\mathcal L\varphi)\psi\,d\nu
=
\int\varphi(\psi\circ T)\,d\nu.
\]

\begin{lemma}
\label{lem:scalar-clt-maximal}
Let $g:[0,1]\to\mathbb R$ be bounded and Lipschitz. There exists $v_g\geq 0$ such that
\[ \frac{S_nh}{\sqrt n}
\longrightarrow N(0,v_g) \ \mbox{ and } \ 
\int\max_{0\leq i \leq n}|S_i h|^2\,d\nu \ll_g n+1. \]

Moreover, the variance is given by
\begin{equation}
\label{eq:continuous-variance}
v_g= \int h^2\,d\nu+2\sum_{i=1}^{\infty}
\int h\cdot(h\circ T^i)\,d\nu
\end{equation}
where the series converges absolutely.
\end{lemma}

\begin{proof}
Although $h$ is in general unbounded, we have $h\in L^2(\nu)$ since $\delta$ has an exponential tail under $\nu$; see the proof of Proposition \ref{id:centered:sum}. 

We first show that $\mathcal Lh$ is Lipschitz.
Indeed, we have 
\[ \|w_a\|_\infty+\operatorname{Lip}(w_a) \ll a^{-2}, \qquad 
\|h\circ u_a\|_\infty \ll_g 1+\log(a+1). \]
Since $\delta(u_a(x))=\log(a+x)$, we have
\[ \operatorname{Lip}(h\circ u_a) \leq a^{-2}\operatorname{Lip}(g)+a^{-1}|m_g|. \]
Together with the fact that $\sum_{a\geq1} a^{-2}(1+\log(a+1))<\infty$, this gives $\mathcal Lh\in\operatorname{Lip}([0,1])$.

By the standard spectral gap of the Gauss transfer operator on the Lipschitz space
(see, for instance, \cite{bal:val, bet:dra, lee:sun}), there exists $0<\kappa<1$ such that
\[\left\|
\mathcal L^i\varphi-\int\varphi\,d\nu
\right\|_{\operatorname{Lip}}
\ll \kappa^i\|\varphi\|_{\operatorname{Lip}} \qquad (i \geq 1).\]
Applying this estimate to $\mathcal Lh$, we obtain
\begin{equation} \label{eq:continuous-transfer-decay}
\|\mathcal L^i h\|_{\operatorname{Lip}} \ll_g\kappa^{i-1}.
\end{equation}

Consequently, the series $\chi:=\sum_{i=1}^{\infty}\mathcal L^i h$ converges in the Lipschitz norm. Define
\[ \widetilde{h}=h+\chi-\chi\circ T. \]
Since $\Lc \chi=\chi-\mathcal Lh$ and $\mathcal L(\chi\circ T)=\chi$, we have $\mathcal L \widetilde{h}=0$.
It follows that
\begin{equation}
\label{eq:gordin-decomposition}
S_n h=S_n \widetilde{h}+\chi\circ T^n-\chi.
\end{equation}

Let $\mathcal B$ denote the Borel $\sigma$-algebra and put $\mathcal F_i=T^{-i}\mathcal B$.
Then $(\mathcal F_i)_{i \geq0}$ is decreasing and $\mathbb E_\nu [\widetilde{h} \circ T^i \mid\mathcal F_{i+1}]=(\mathcal L \widetilde{h})\circ T^{i+1}=0$. Thus $(\widetilde{h} \circ T^i)_{i \geq0}$ is a stationary reverse martingale difference sequence.

Since the Gauss map is ergodic, we can apply classical martingale theory as follows; see \cite{gordin, hall-heyde} for details. The ergodic martingale CLT gives
\[ \frac{S_n \widetilde{h}}{\sqrt n} \longrightarrow N(0,\nu(\widetilde{h}^2)). \]
Indeed, the conditional variance condition
follows from the ergodic theorem applied to $\mathcal L (\widetilde{h}^2)$:
\[ \frac1n\sum_{i=0}^{n-1}
\mathbb E_\nu [(\widetilde{h} \circ T^i)^2\mid\mathcal F_{i+1}]
=\frac1n\sum_{i=0}^{n-1} \mathcal L(\widetilde{h}^2)\circ T^{i+1} \longrightarrow \nu(\widetilde{h}^2) \]
almost surely.

The conditional Lindeberg condition follows in $L^1(\nu)$, since the expectation of the conditional Lindeberg sum is $\int \widetilde{h}^2 \mathbf 1_{\{|\widetilde{h}|>\epsilon\sqrt n\}}\,d\nu \to 0$. 
The boundedness of $\chi$ and \eqref{eq:gordin-decomposition} prove the first part with $v_g=\nu(\widetilde{h}^2)$.

Next fix $n$ and consider the martingale formed by the terminal sums
\[ M_k^{(n)}=\sum_{i=n-k}^{n-1} \widetilde{h} \circ T^i, \qquad 0\leq k\leq n, \]
with respect to the increasing filtration
$(\mathcal F_{n-k})_{0\leq k\leq n}$.
Doob's maximal inequality and orthogonality
of martingale differences give
\[ \int\max_{0\leq k\leq n}|M_k^{(n)}|^2\,d\nu
\leq 4\int|S_n \widetilde{h}|^2\,d\nu=4n\int \widetilde{h}^2\,d\nu. \]
Since $S_i \widetilde{h}=M_n^{(n)}-M_{n-i}^{(n)}$, we obtain $\int\max_{0\leq i \leq n}|S_i \widetilde{h}|^2\,d\nu \ll_g n$. 
Together with \eqref{eq:gordin-decomposition} and the boundedness of $\chi$, this proves the second part.

Finally, \eqref{eq:continuous-transfer-decay} implies
\[ \sum_{i \geq1}
\left| \int h\cdot(h\circ T^i)\,d\nu \right| \leq \|h\|_{L^2(\nu)} \sum_{i \geq1}\|\mathcal L^i h\|_{L^2(\nu)}<\infty.\]
Hence
\[ \lim_{n\to\infty} \frac1n\int(S_n h)^2\,d\nu
= \int h^2\,d\nu+2\sum_{i \geq1} \int h\cdot(h\circ T^i)\,d\nu.\]
On the other hand, by \eqref{eq:gordin-decomposition} and martingale orthogonality, this limit
equals $\nu(\widetilde{h}^2)=v_g$.
\end{proof}

\begin{remark} \label{rmk:var-positivity}
In fact, we can further conclude the positivity of the variance. Suppose that $v_g=0$. Since
$v_g=\nu(\widetilde h^2)$, we have $g-m_g\delta=\chi\circ T-\chi$ almost everywhere. Since $g$ and $\chi$ are bounded
whereas $\delta$ is essentially unbounded,
we must have $m_g=0$.

By continuity on each inverse branch of the Gauss map, for every $x\in(0,1)$ and $a\geq1$, we have
\[g\left(\frac{1}{a+x}\right)
=\chi(x)-\chi\left(\frac{1}{a+x}\right).\]
Letting $a\to\infty$ and using the continuity
of $g$ and $\chi$ at zero, we have $g(0)=\chi(x)-\chi(0)$. 
Thus $\chi$ is constant, which implies $g\equiv0$. Conversely, if $g\equiv0$, then clearly $v_g=0$. In particular, $v_g>0$ whenever $g\not\equiv0$.
\end{remark}

\begin{lemma}
\label{lem:reverse-clt-maximal}
Under $\widehat\nu$, we have
\[ \frac{A_nh}{\sqrt n} \longrightarrow N(0,v_g) \ \mbox{ and } \  \int\max_{0\leq i \leq n}|A_i h|^2\,d\widehat\nu \ll_g n+1. \]
In particular, the variance coefficient is the same as in the forward CLT.
\end{lemma}

\begin{proof}
The coordinate interchange $J(x,y)=(y,x)$ preserves $\widehat\nu$ and satisfies
\[
J\widehat TJ=\widehat T^{-1}.
\]
By invariance and time reversal, for every $n\geq1$, we have the identity in distribution
\begin{equation}
\label{eq:finite-time-reversal}
(A_i h)_{0\leq i \leq n}=
(S_n h-S_{n-i}h)_{0\leq i \leq n},
\end{equation}
where the initial point on the right has distribution $\nu$. Under the measure-preserving
transformation $J\widehat T^n$, the forward coordinates read the sequence
$y_n,y_{n-1},\ldots,y_1$ in reverse order.

Taking $i=n$ in \eqref{eq:finite-time-reversal} gives $A_nh\stackrel{d}{=}S_nh$.
Thus the first part follows from Lemma~\ref{lem:scalar-clt-maximal}.
Similarly,
\[
\begin{aligned}
\int\max_{0\leq i \leq n}|A_i h|^2\,d\widehat\nu
&= \int\max_{0\leq i\leq n} |S_nh-S_{n-i}h|^2\,d\nu\\
&\leq 4\int\max_{0\leq i \leq n}|S_i h|^2\,d\nu\\
&\ll_g n+1.
\end{aligned}
\]
This proves the second part.
\end{proof}

The preceding CLTs are established under the invariant measures $\nu$ and
$\widehat\nu$. For our application, however, the first coordinate must be Lebesgue uniform. We treat the change of initial distribution using the argument of Zweimüller \cite{zwe}. 

\begin{lemma}
\label{lem:continuous-initial-density}
The CLTs in Lemmas~\ref{lem:scalar-clt-maximal} and \ref{lem:reverse-clt-maximal}
remain valid under any fixed initial probability measure absolutely continuous
with respect to the corresponding invariant measure. If the initial density is bounded, the maximal inequalities also remain valid.
\end{lemma}

\begin{proof}
For the forward sums, we have
\[ \frac{S_nh\circ T-S_nh}{\sqrt n}=\frac{h\circ T^n-h}{\sqrt n}
\longrightarrow0 \]
in $\nu$-probability, by invariance and $h\in L^2(\nu)$. Likewise, for the reversed sums,
\[ \frac{A_nh\circ\widehat T-A_nh}{\sqrt n}=\frac{h(y_{n+1})-h(y_1)}{\sqrt n}
\longrightarrow0\]
in $\widehat\nu$-probability.

Since both systems are ergodic, the asymptotic invariance theorem \cite[Theorem~1]{zwe}
implies that the scalar distributional limits are unchanged under every fixed absolutely continuous initial probability.

The maximal inequalities transfer directly
under a bounded density. Indeed, if
$d\rho'=p\,d\rho$ with $0\leq p\leq M$, then
\[ \int\max_{i \leq n}|D_i|^2\,d\rho' \leq M\int\max_{i \leq n}|D_i|^2\,d\rho, \]
where $D_i=S_i h$ or $A_i h$ and $\rho=\nu$ or $\widehat\nu$, respectively.
\end{proof}

In particular, put
\[ p(x)=\frac{d\operatorname{Leb}}{d\nu}(x)
=(\log 2)(1+x).\]
For the forward sums we use the initial measure
$p\,d\nu=d\operatorname{Leb}$, while for the reversed sums we use
\begin{equation} 
\label{eq:reverse-initial-measure}
d\widehat\lambda(x,y)
=p(x)\,d\widehat\nu(x,y).
\end{equation}
The first marginal of $\widehat\lambda$ is Lebesgue measure.

\subsection{Continuous cutoff CLT and increment negligibility}
\label{sub:continuous:clt}

Finally, we establish the continuous cutoff CLT and the centered increment negligibility condition.
The key idea is to use a maximal inequality to replace the random denominator stopping time by the deterministic time.

Throughout this subsection, put $L=\log Q$ and $R_t=Q^{t/2}$. For each fixed $t \in \{\th,1\}$, define $M_t=\left\lfloor tL/2\mu\right\rfloor$. By Lemma \ref{prop:tau}, we have
\begin{equation}
\label{eq:stopping-time-asymptotic}
\frac{n_{R_t}(x)}{L}\longrightarrow\frac{t}{2\mu}
\end{equation}
almost surely. The following allows us to replace $n_{R_t}(x)$ by $M_t$ at the CLT scale.

\begin{lemma}
\label{lem:deterministic-time-replacement}
Let $D_n=S_nh$ or $D_n=A_nh$, and let $\rho=\nu$ or $\widehat\nu$, respectively.
Then 
\[
\frac{D_{n_{R_t}}-D_{M_t}}{\sqrt L}
\longrightarrow0
\]
in probability under $\rho$, and under
every fixed initial probability measure
with bounded density relative to $\rho$.
\end{lemma}

\begin{proof}
Write $\rho'=p\rho$ for the initial
probability measure, where $p$ is bounded. For $\eta>0$, set
\[ \mathcal E_{Q,\eta} =\{|n_{R_t}-M_t|\leq\eta L\}.\]
By \eqref{eq:stopping-time-asymptotic}, we get $\rho'(\mathcal E_{Q,\eta}^c)\to 0$ as $Q\to\infty$.

Set $a=\max\{0,M_t-\lceil\eta L\rceil\}$ and  $b=M_t+\lceil\eta L\rceil$. Since $M_t\in[a,b]$, we have
\[ \max_{a\leq i \leq b}|D_i-D_{M_t}| \leq 2\max_{a\leq i \leq b}|D_i-D_a|.\]
The increments of $D_n$ are stationary under the invariant measure $\rho$. Hence, by the maximal inequalities in Lemmas~\ref{lem:scalar-clt-maximal} and \ref{lem:reverse-clt-maximal},
\[ \begin{aligned}
\int\max_{a\leq i \leq b}
|D_i-D_{M_t}|^2\,d\rho' &\leq 4\|p\|_\infty \int\max_{0\leq i\leq b-a}|D_i|^2\,d\rho\\
&\ll_{g,p}1+\eta L.
\end{aligned} \]

Therefore, for every $\kappa>0$,
\begin{align*}
\rho'\left(|D_{n_{R_t}}-D_{M_t}|>\kappa\sqrt L\right)
&\leq \rho'(\mathcal E_{Q,\eta}^c)+ \frac{1}{\kappa^2L} \int\max_{a\leq i \leq b}
|D_i-D_{M_t}|^2\,d\rho'\\
&\leq \rho'(\mathcal E_{Q,\eta}^c) + O_{g,p}\left(\frac{1+\eta L}{\kappa^2L}\right).
\end{align*}
Taking the limsup as $Q\to\infty$ gives
\[ \limsup_{Q\to\infty} \rho'\left(|D_{n_{R_t}}-D_{M_t}|>\kappa \sqrt L\right)
\ll_{g,p}\frac{\eta}{\kappa^2}.\]
Letting $\eta\to0$ proves the lemma.
\end{proof}

We are now ready to establish the main continuous inputs used in the transfer principle. Recall that for a variable $U\sim \mathrm{Unif}(0,1)$ and each $\varepsilon\in\{+,-\}$, we write
\[ \widehat C_{R_t}^{\varepsilon}(U)
= \frac{C_{R_t}^{\varepsilon}(U)-m_g\log R_t}{\sqrt L}. \]

\begin{theorem}
\label{thm:continuous-limit-laws}
Let $g:[0,1]\to\mathbb R$ be bounded and
Lipschitz, and let $\sigma_g^2=v_g/\mu$, where $v_g$ is given by \eqref{eq:continuous-variance}. Then the following holds.

\begin{itemize}
\item[(1)]
For every fixed $0<\theta<1$,
\[\widehat C_{R_\theta}^{\varepsilon}(U)
\longrightarrow N\left(0,\frac{\theta\sigma_g^2}{2}\right). \]

\item[(2)] 
For every $\kappa>0$,
\[ \lim_{\theta\uparrow1} \limsup_{Q\to\infty} \mathbb P\left(\left|\widehat C_{R_1}^{\varepsilon}(U)-\widehat C_{R_\theta}^{\varepsilon}(U)\right|>\kappa \right)=0.\]
\end{itemize}

Here the same continuous initial point $U$ is used at both cutoffs, and the two orientations
share the centering $m_g$ and the variance coefficient $\sigma_g^2$.
\end{theorem}

\begin{proof}
By the deterministic centering estimates from Subsections \ref{sub:deterministic:clock}--\ref{sub:deterministic:clock:rev}, we have
\[
S_{n_{R_t}}\delta-\log R_t
=o_{L^2(\nu)}(\sqrt L).
\]
Since the Lebesgue density relative to
$\nu$ is bounded, the same estimate holds
under Lebesgue measure.

For the forward sum, recall that $C_{R_t}^+-m_g\log R_t
=S_{n_{R_t}}h+m_g(S_{n_{R_t}}\delta-\log R_t)$. Together with
Lemma~\ref{lem:deterministic-time-replacement},
this gives
\begin{equation}
\label{eq:forward-deterministic-reduction}
\widehat C_{R_t}^+
=\frac{S_{M_t}h}{\sqrt L}+o_{\mathbb P}(1)
\end{equation}
under Lebesgue measure.

For the reversed sum, we work under
the measure $\widehat\lambda$ defined in
\eqref{eq:reverse-initial-measure}.
By Proposition~\ref{lem:reverse-centering}, $C_{R_t}^--m_g\log R_t
=A_{n_{R_t}}h+m_g(S_{n_{R_t}}\delta-\log R_t)+O_g(1)$. Hence
Lemma~\ref{lem:deterministic-time-replacement}
gives
\begin{equation}
\label{eq:reverse-deterministic-reduction}
\widehat C_{R_t}^-
=
\frac{A_{M_t}h}{\sqrt L}
+o_{\mathbb P}(1)
\end{equation}
under $\widehat\lambda$.
Notice that the left hand side depends
only on the first coordinate, whose
distribution is Lebesgue measure.

\medskip

\noindent
\textit{Proof of {\rm(1)}.}
By Lemmas~\ref{lem:scalar-clt-maximal} and \ref{lem:reverse-clt-maximal},
together with Lemma~\ref{lem:continuous-initial-density},
we have, under the initial laws,
\[ \frac{S_{M_\theta}h}{\sqrt{M_\theta}},
\quad \frac{A_{M_\theta}h}{\sqrt{M_\theta}}
\longrightarrow N(0,v_g) \]
separately. Since $M_\theta/L\to\theta/(2\mu)$, Slutsky's theorem gives
\[ \frac{S_{M_\theta}h}{\sqrt L},
\quad \frac{A_{M_\theta}h}{\sqrt L} \longrightarrow N\left(0,\frac{\theta v_g}{2\mu}\right) \]
separately. Applying \eqref{eq:forward-deterministic-reduction} and \eqref{eq:reverse-deterministic-reduction}, we conclude that for $\varepsilon \in \{+,-\}$, 
\[ \widehat C_{R_\theta}^{\varepsilon}
\longrightarrow N\left(0,\frac{\theta\sigma_g^2}{2}\right). \]

\noindent
\textit{Proof of {\rm(2)}.}
For either orientation $\varepsilon$, write $D_n=S_nh$ or $D_n=A_nh$, as appropriate.
Fix $0<\theta<1$.

Since the same initial point is used at
both cutoffs,
\eqref{eq:forward-deterministic-reduction}
and \eqref{eq:reverse-deterministic-reduction}
give
\begin{equation}
\label{eq:deterministic-increment-reduction}
\widehat C_{R_1}^{\varepsilon}
-\widehat C_{R_\theta}^{\varepsilon}
=\frac{D_{M_1}-D_{M_\theta}}{\sqrt L}+o_{\mathbb P}(1).
\end{equation}
Let $\rho$ denote the corresponding invariant measure, and let $\rho'=p\rho$ denote the initial probability measure. Since $p$ is bounded, stationarity under $\rho$ and the second moment bound give
\[
\begin{aligned}
\int|D_{M_1}-D_{M_\theta}|^2\,d\rho'
&\leq
\|p\|_\infty
\int|D_{M_1}-D_{M_\theta}|^2\,d\rho\\
&=
\|p\|_\infty
\int|D_{M_1-M_\theta}|^2\,d\rho\\
&\ll_g M_1-M_\theta+1.
\end{aligned}
\]

Since $M_1-M_\theta=(1-\theta)L/(2\mu)+O(1)$, we have
\begin{equation}
\label{eq:continuous-increment-second-moment}
\frac1L
\int|D_{M_1}-D_{M_\theta}|^2\,d\rho'
\ll_g 1-\theta+L^{-1}.
\end{equation}

By \eqref{eq:deterministic-increment-reduction}
and Chebyshev's inequality, for every
$\kappa>0$,
\begin{align*}
\mathbb P\left(\left|\widehat C_{R_1}^{\varepsilon}-
\widehat C_{R_\theta}^{\varepsilon}\right|>\kappa\right)
&\leq \rho'\left(|D_{M_1}-D_{M_\theta}|>\frac{\kappa\sqrt L}{2}\right)+o(1)\\
&\leq \frac{4}{\kappa^2L} \int|D_{M_1}-D_{M_\theta}|^2\,d\rho'+o(1)\\
&\ll_g \frac{1-\theta+L^{-1}}{\kappa^2}+o(1).
\end{align*}
Consequently,
\[ \limsup_{Q\to\infty} \mathbb P\left(\left|\widehat C_{R_1}^{\varepsilon}-\widehat C_{R_\theta}^{\varepsilon}\right|>\kappa\right)
\ll_g\frac{1-\theta}{\kappa^2}.\]
Letting $\theta\uparrow1$ proves {\rm(2)}.
\end{proof}

\begin{remark}
By applying Demers--Melbourne--Nicol \cite[Corollary~2.3 and Proposition~2.6]{demers:etal}, one can further establish a functional CLT with a Brownian limiting process, as well as higher moment maximal inequalities. However, for convergence in distribution, neither a functional
CLT nor higher moment estimates are needed. We therefore use the classical martingale approximation directly.
\end{remark}

\subsection{Continuous limit laws for finite state costs}
\label{subsec:finite-state-limit-laws}

We now establish the analogues of the continuous limit laws in Theorem~\ref{thm:continuous-limit-laws} for bounded finite state observables. These will be used in Section \ref{sec:clt:ms} for the modular symbols.

Fix an integer $N\geq1$, $\Gamma=\Gamma_0(N)$ and put $\mathcal S=\Gamma \backslash\mathrm{SL}_2(\mathbb Z)$. Let $w:\mathcal S\to\mathbb R$ be an observable satisfying
\begin{equation}
\label{eq:finite-state-zero-mean}
\frac{1}{|\mathcal S|}
\sum_{s\in\mathcal S}w(s)=0.
\end{equation}
We denote by $\nu_{\mathcal S}$ the uniform probability measure on $\mathcal S$ and put $\rho=\nu\otimes\nu_{\mathcal S}$. 

For $a\geq1$, set
\[M_a=
\begin{pmatrix}
0&1\\
1&a
\end{pmatrix},
\qquad
D_a=M_a^{-1}=
\begin{pmatrix}
-a&1\\
1&0
\end{pmatrix},
\qquad
\jmath=
\begin{pmatrix}
1&0\\
0&-1
\end{pmatrix}.\]
For $g\in\mathrm{GL}_2(\mathbb Z)$, define the determinant correction
\[\widetilde g=
\begin{cases}
g,&\det g=1,\\
g\jmath,&\det g=-1.
\end{cases}\]

For a continued fraction expansion
$x=[0;a_1,a_2,\ldots]$ and $s\in\mathcal S$,
we define the forward and reversed sums by
\begin{align*}
S_n^+w(x;s)
&=
\sum_{i=1}^n
w\left(s\widetilde{M_{a_1}\cdots M_{a_i}}\right), \\
S_n^-w(x;s)
&=
\sum_{i=0}^{n-1}
w\left(s\widetilde{D_{a_1}\cdots D_{a_i}}\right).
\end{align*}
Here the empty product is the identity and
both sums vanish when $n=0$.

As before, we use the denominator stopping
index $n_R(x)$ and define
\begin{equation}
\label{eq:finite-state-cutoff}
I_R^\varepsilon(x;s)
=
S_{n_R(x)}^\varepsilon w(x;s),
\qquad \varepsilon\in\{+,-\}.
\end{equation}
For rational $x$, we use its canonical continued
fraction expansion, and at the endpoints we set
$I_R^\varepsilon(0;s)=I_R^\varepsilon(1;s)=0$. Since $w$ has zero stationary mean, no deterministic centering is needed.
For $R_t=Q^{t/2}$, $0<t\leq1$, we write
\[
\widehat I_{R_t}^\varepsilon(x;s)
=
\frac{I_{R_t}^\varepsilon(x;s)}
{\sqrt{\log Q}}.
\]

To handle the determinant correction, we now group the continued fraction digits into pairs. Consider the skew Gauss maps
\[
\begin{aligned}
T_+(x,s)&=(T^2x,sM_{a_1}M_{a_2}),\\
T_-(x,s)&=(T^2x,sD_{a_1}D_{a_2}),
\end{aligned}
\]
where $a_1=a_1(x)$ and $a_2=a_2(x)$. Both maps preserve $\rho$, since $T^2$ preserves $\nu$ and right multiplication by the matrix associated with each inverse branch permutes $\mathcal S$.

Define the paired observables
\[
\begin{aligned}
h^+(x,s)
&=
w(sM_{a_1}\jmath)
+
w(sM_{a_1}M_{a_2}),\\
h^-(x,s)
&=
w(s)
+
w(sD_{a_1}\jmath).
\end{aligned}
\]
By \eqref{eq:finite-state-zero-mean}, we have $\int h^\varepsilon\,d\rho=0$. Moreover, by the definitions of the forward and
reversed sums,
\begin{equation}
\label{eq:finite-state-paired-sums}
S_{2n}^\varepsilon w(x;s)
=
\sum_{i=0}^{n-1}
h^\varepsilon\circ T_\varepsilon^i(x,s).
\end{equation}
The passage between an even and an odd number
of digits costs at most $\|w\|_\infty$.

\begin{lemma}
\label{lem:finite-state-generic-clt}
There exists $v_w\geq0$ such that, under $\rho$,
\[\frac{S_n^\varepsilon w}{\sqrt n}
\longrightarrow N(0,v_w) \ \mbox{ and }
\int\max_{0\leq i\leq n}
|S_i^\varepsilon w|^2\,d\rho
\ll_{N,w} n+1,\]
for each $\varepsilon\in\{+,-\}$.
In particular, the variance coefficient is the same for both orientations.

The CLTs remain valid under any fixed initial probability measure absolutely continuous with respect to $\rho$.
The maximal inequalities also remain valid if the initial density is bounded. In particular, both conclusions hold under
$\mathrm{Leb}\otimes\delta_s$, uniformly over
$s\in\mathcal S$.
\end{lemma}

\begin{proof}
Let $\mathcal L_\varepsilon$ denote the normalized
transfer operator associated with $T_\varepsilon$
and $\rho$. Putting $P_{a,b}^+=M_aM_b$ and $P_{a,b}^-=D_aD_b$, we have
\[\mathcal L_\varepsilon\varphi(x,s)
=\sum_{a,b\geq1}
w_b(x)w_a(u_b(x)) \varphi\left(u_a\circ u_b(x), s(P_{a,b}^\varepsilon)^{-1} \right),\]
where $u_a$ and $w_a$ are the inverse branches and normalized weights of the Gauss map defined in Subsection \ref{subsec:clts-maxid}.

We first establish the spectral gap of
$\mathcal L_\varepsilon$ on the Lipschitz space $\mathrm{Lip}([0,1]\times\mathcal S)$ equipped with the norm
\[\|\varphi\|_{\mathrm{Lip}}
=\|\varphi\|_\infty
+\max_{s\in\mathcal S}\mathrm{Lip}(\varphi(\cdot,s)).\]

The uniform contraction and bounded distortion of the inverse branches of $T^{2n}$ give the Lasota--Yorke inequality
\begin{equation} \label{eq:ly:finite}
\|\mathcal L_\varepsilon^n\varphi\|_\infty
\leq \|\varphi\|_\infty, \qquad
\mathrm{Lip}(\mathcal L_\varepsilon^n\varphi)
\ll \|\varphi\|_\infty
+\kappa_0^n\mathrm{Lip}(\varphi)
\end{equation}
for some $0<\kappa_0<1$. Note that here the finite state permutations do not affect the contraction or distortion estimates. 

Indeed, for an inverse branch $u_{\mathbf a}$
of $T^{2n}$, its normalized weight is
\[
W_{\mathbf a}(x)
=
\frac{1+x}{1+u_{\mathbf a}(x)}
|u_{\mathbf a}'(x)|.
\]
The continued fraction inverse branch formula gives
\[
\|u_{\mathbf a}'\|_\infty\ll\kappa_0^n,
\qquad
|W_{\mathbf a}'(x)|\ll W_{\mathbf a}(x)
\]
uniformly over all words $\mathbf a$ of length $2n$.
Since $\sum_{\mathbf a}W_{\mathbf a}(x)=1$,
we obtain \eqref{eq:ly:finite}. The compact embedding of the Lipschitz space into the space of continuous functions, together with \eqref{eq:ly:finite}, gives quasi-compactness.

We next verify the mixing property of the finite state extensions. Modulo $N$, we have
\[
M_NM_1\equiv
\begin{pmatrix}
1&1\\
0&1
\end{pmatrix},
\qquad
M_1M_N\equiv
\begin{pmatrix}
1&0\\
1&1
\end{pmatrix}.
\]
These matrices generate $\mathrm{SL}_2(\mathbb Z/N\mathbb Z)$.
Moreover, $M_NM_N\equiv I\pmod N$. Thus the semigroup generated by the paired transitions acts transitively on $\mathcal S$, and the identity transition allows one to
prescribe all sufficiently large lengths.

The same argument applies to the reversed
transitions, since
\[
D_aD_b=(M_bM_a)^{-1}.
\]
Consequently, for either orientation, any
prescribed finite continued fraction word
of even length can be extended by a word
of pairs connecting any given initial state
to any prescribed terminal state.
In particular, the inverse images of every
point are dense in $[0,1]\times\mathcal S$.

We now show that $1$ is the only peripheral
eigenvalue of $\mathcal L_\varepsilon$.
Suppose that $\mathcal L_\varepsilon\varphi=\lambda\varphi$ and $|\lambda|=1$ for a nonzero Lipschitz function $\varphi$. By the maximum modulus argument for positive transfer operators, all inverse images of a point at which $|\varphi|$ attains its maximum have the same maximal modulus. The density of inverse images therefore implies that $|\varphi|$ is constant. The equality in the triangle inequality then gives
\[
\varphi\left(
u_a\circ u_b(x),
s(P_{a,b}^\varepsilon)^{-1}
\right)
=
\lambda\varphi(x,s)
\]
for every inverse branch. Taking the branch $(N,N)$ at its fixed point, and using the fact that its state transition
is the identity, we obtain $\lambda=1$.

The same density argument shows that every eigenfunction corresponding to the eigenvalue $1$ is constant. Moreover, algebraic simplicity follows from the power boundedness of $\mathcal L_\varepsilon$ in the supremum norm. Hence, for some $0<\kappa<1$, we have
\begin{equation}
\label{eq:finite-state-spectral-gap}
\left\|
\mathcal L_\varepsilon^n\varphi
-
\int\varphi\,d\rho
\right\|_{\mathrm{Lip}}
\ll_N
\kappa^n\|\varphi\|_{\mathrm{Lip}}.
\end{equation}
In particular, both skew-product systems are mixing and
hence ergodic.

\medskip

Although $h^\varepsilon$ is piecewise constant in the first coordinate, it is constant on every branch of $T_\varepsilon$
with a fixed state. Thus the summability of the normalized branch weights and their derivatives gives $\mathcal L_\varepsilon h^\varepsilon \in\mathrm{Lip}([0,1]\times\mathcal S)$. Together with its zero mean and
\eqref{eq:finite-state-spectral-gap}, this gives
\[
\|\mathcal L_\varepsilon^n
h^\varepsilon\|_{\mathrm{Lip}}
\ll_{N,w}\kappa^{n-1},
\qquad n\geq1.
\]

We may therefore proceed as in the proof of
Lemma~\ref{lem:scalar-clt-maximal}. Put
\[
\chi^\varepsilon
=
\sum_{n\geq1}
\mathcal L_\varepsilon^n h^\varepsilon
\]
and define $\widetilde h^\varepsilon
=h^\varepsilon+\chi^\varepsilon
-\chi^\varepsilon\circ T_\varepsilon$. Then $\chi^\varepsilon$ is bounded and $\mathcal L_\varepsilon
\widetilde h^\varepsilon=0$.  Consequently,
\[ \sum_{i=0}^{n-1}
h^\varepsilon\circ T_\varepsilon^i
=\sum_{i=0}^{n-1} \widetilde h^\varepsilon\circ T_\varepsilon^i+\chi^\varepsilon\circ T_\varepsilon^n
-\chi^\varepsilon.\]
The first sum on the right hand side is a sum
of stationary reverse martingale differences.

By the ergodic martingale CLT and Doob's maximal inequality, exactly as in the proof of Lemma~\ref{lem:scalar-clt-maximal}, we obtain
\[
\frac{1}{\sqrt n} \sum_{i=0}^{n-1}
h^\varepsilon\circ T_\varepsilon^i \longrightarrow N(0,2v_w^\varepsilon), \qquad
v_w^\varepsilon
=\frac12\int(\widetilde h^\varepsilon)^2\,d\rho,\]
and
\[\int \max_{0\leq k\leq n}
\left|\sum_{i=0}^{k-1} h^\varepsilon\circ T_\varepsilon^i
\right|^2d\rho \ll_{N,w}n+1. \]

Using \eqref{eq:finite-state-paired-sums}
and the bounded error in passing between
even and odd indices, we have
\[\frac{S_n^\varepsilon w}{\sqrt n}
\longrightarrow N(0,v_w^\varepsilon) , \qquad
\int\max_{0\leq i\leq n}
|S_i^\varepsilon w|^2\,d\rho \ll_{N,w}n+1.\]
Moreover, martingale orthogonality gives
\begin{equation}
\label{eq:finite-state-asymptotic-variance}
v_w^\varepsilon
=\lim_{n\to\infty} \frac1n\int |S_n^\varepsilon w|^2\,d\rho.
\end{equation}

\medskip

We next show that the two variance coefficients coincide. Consider the natural extension $\widehat T$ of the Gauss map with invariant measure $\widehat\nu$, as in Subsection \ref{sub:deterministic:clock:rev}. Take $(x,y)$ with law $\widehat\nu$ and $s$ independently with law $\nu_{\mathcal S}$. For an even integer $2n$, write
\[
a_i=a_1(T^{i-1}x),
\qquad
g_i=M_{a_1}\cdots M_{a_i},
\qquad g_0=I,
\]
and put $s'=sg_{2n}$. Since $g_{2n}\in\mathrm{SL}_2(\mathbb Z)$, conditionally on $(x,y)$ the state $s'$ is uniform on $\mathcal S$. By the time reversal symmetry
$J\widehat TJ=\widehat T^{-1}$, the first coordinate $x'$ of
$J\widehat T^{2n}(x,y)$ has distribution $\nu$,
and its first $2n$ continued fraction digits are $a_{2n},a_{2n-1},\ldots,a_1$. Thus $(x',s')$ has law $\rho$.

Successive inverse transitions undo the
terminal digits of the original word:
\[
g_{2n}D_{a_{2n}}\cdots D_{a_{2n-i+1}}
=g_{2n-i}.
\]
Since $2n$ is even, the determinant corrections
on both sides agree, and hence
\[
g_{2n} \widetilde{D_{a_{2n}}\cdots D_{a_{2n-i+1}}}
=\widetilde g_{2n-i}.
\]
Consequently,
\[S_{2n}^-w(x';s')
=\sum_{i=0}^{2n-1} w(s\widetilde g_{2n-i})
=\sum_{i=1}^{2n} w(s\widetilde g_i)
=S_{2n}^+w(x;s).\]
In particular, under $\rho$, $S_{2n}^-w\stackrel{d}{=}S_{2n}^+w$. Combining this identity with
\eqref{eq:finite-state-asymptotic-variance},
we obtain $v_w^+=v_w^-=:v_w$. 

Finally, we treat the change of initial measure. Writing $D_n^\varepsilon=\sum_{i=0}^{n-1}
h^\varepsilon\circ T_\varepsilon^i$, we have
\[
\frac{
D_n^\varepsilon\circ T_\varepsilon
-
D_n^\varepsilon
}{\sqrt n}
=
\frac{
h^\varepsilon\circ T_\varepsilon^n
-
h^\varepsilon
}{\sqrt n}
\longrightarrow0
\]
uniformly, since $h^\varepsilon$ is bounded.

Since both systems are ergodic, the asymptotic invariance theorem of \cite[Theorem~1]{zwe}, as in Lemma~\ref{lem:continuous-initial-density}, implies that the distributional limits remain valid under any fixed absolutely continuous initial probability measure. The same therefore holds for $S_n^\varepsilon w/\sqrt n$.

The maximal inequalities transfer directly under a bounded density. In particular, for each $s\in\mathcal S$,
put $\rho_s=\mathrm{Leb}\otimes\delta_s$.  Its density relative to $\rho$ is
\[\frac{d\rho_s}{d\rho}(x,s')
=|\mathcal S|\,p(x)
\mathbf 1_{\{s'=s\}},
\qquad p(x)=(\log 2)(1+x).\]
These densities are bounded uniformly over $s\in\mathcal S$. Since $\mathcal S$ is finite, both the CLTs and the maximal inequalities hold uniformly over $s\in\mathcal S$.
\end{proof}

\begin{remark}
\label{rem:finite-state-zero-variance}
Suppose that $v_w=0$. Then the martingale decomposition in the preceding proof gives $h^\varepsilon=\chi^\varepsilon\circ T_\varepsilon
-\chi^\varepsilon$ almost everywhere, with $\chi^\varepsilon$
bounded. Hence
\[
|S_{2n}^\varepsilon w(x;s)|
\leq 2\|\chi^\varepsilon\|_\infty
\]
almost everywhere, uniformly in $n$.

Since these sums are constant on every continued fraction cylinder of depth $2n$ with a fixed initial state, and every such cylinder has positive $\rho$-measure, the same bound holds for every finite word of even length. Thus vanishing variance implies uniform boundedness of the sums associated with all finite words. %
\end{remark}

We are now ready to establish the finite state analogues of
the continuous inputs in Theorem~\ref{thm:continuous-limit-laws}.

\begin{theorem}
\label{thm:finite-state-continuous-clt}
Let $w:\mathcal S\to\mathbb R$ satisfy \eqref{eq:finite-state-zero-mean}, and let $\sigma_w^2=v_w/\mu$, where $v_w$ is given by Lemma~\ref{lem:finite-state-generic-clt} and
$\mu=\pi^2/(12\log2)$.
Let $U\sim\mathrm{Unif}(0,1)$.
Then the following holds for each
$\varepsilon\in\{+,-\}$.

\begin{itemize}
\item[(1)] For every fixed $0<\theta<1$,
\[
\widehat I_{R_\theta}^\varepsilon(U;s)
\longrightarrow N(0,\theta\sigma_w^2/2).
\]

\item[(2)] For every $\kappa>0$,
\[
\lim_{\theta\uparrow1}\limsup_{Q\to\infty}
\mathbb P\left(
\left|
\widehat I_{R_1}^\varepsilon(U;s)
-
\widehat I_{R_\theta}^\varepsilon(U;s)
\right|>\kappa
\right)=0.
\]
\end{itemize}

Here the same continuous initial point $U$
and the same initial state $s$ are used
at both cutoffs, and the two orientations
share the variance coefficient $\sigma_w^2$. Both conclusions hold uniformly over $s\in\mathcal S$.
\end{theorem}

\begin{proof}
Put $L=\log Q$.
For each fixed $t\in\{\theta,1\}$, define
\[
K_t(x)
=
\left\lfloor\frac{n_{R_t}(x)}2\right\rfloor,
\qquad
M_t
=
\left\lfloor\frac{tL}{4\mu}\right\rfloor.
\]
By Lemma~\ref{prop:tau}, we have $K_t(x)/L \to t/(4\mu)$ almost surely under $\nu$, and hence also
under Lebesgue measure.

For either orientation $\varepsilon$, put $D_n^\varepsilon
=\sum_{i=0}^{n-1} h^\varepsilon\circ T_\varepsilon^i$. By \eqref{eq:finite-state-paired-sums}, we have
\[I_{R_t}^\varepsilon(x;s)
=D_{K_t(x)}^\varepsilon(x,s)
+O_w(1).\]
By Lemma~\ref{lem:finite-state-generic-clt},
we have
\[
\int
\max_{0\leq i\leq n}
|D_i^\varepsilon|^2\,d\rho
\ll_{N,w}n+1.
\]
Since the increments of $D_n^\varepsilon$ are stationary under $\rho$, the proof of Lemma~\ref{lem:deterministic-time-replacement} applies to the present setting. More precisely, using the bounded density of $\rho_s$ relative to $\rho$, we have
\[
\int
\max_{\substack{i\geq0\\|i-M_t|\leq\eta L}}
|D_i^\varepsilon-D_{M_t}^\varepsilon|^2
\,d\rho_s
\ll_{N,w}1+\eta L
\]
for every fixed $\eta>0$.

Together with the almost sure convergence
of $K_t/L$, this gives $\frac{D_{K_t}^\varepsilon-D_{M_t}^\varepsilon}{\sqrt L} \to 0$ in $\rho_s$-probability.
Consequently,
\begin{equation}
\label{eq:finite-state-deterministic-time}
\widehat I_{R_t}^\varepsilon(U;s)
=\frac{D_{M_t}^\varepsilon(U,s)}{\sqrt L}
+o_{\mathbb P}(1).
\end{equation}

\medskip

\noindent
\textit{Proof of {\rm(1)}.}
By Lemma~\ref{lem:finite-state-generic-clt} and \eqref{eq:finite-state-paired-sums}, we have
under $\rho_s$,
\[
\frac{D_{M_\theta}^\varepsilon}{\sqrt{M_\theta}}
\longrightarrow N(0,2v_w).
\]
Since $M_\theta/L \to \th/(4\mu)$, Slutsky's theorem, together with \eqref{eq:finite-state-deterministic-time}, gives
\[\widehat I_{R_\theta}^\varepsilon(U;s)
\longrightarrow N\left(0,\frac{\theta v_w}{2\mu}\right)
=N(0,\theta\sigma_w^2/2).\]

\medskip

\noindent
\textit{Proof of {\rm(2)}.}
Fix $0<\theta<1$. Since the same initial point and initial state are used at both cutoffs, \eqref{eq:finite-state-deterministic-time} gives
\begin{equation}
\label{eq:finite-state-deterministic-increment}
\widehat I_{R_1}^\varepsilon(U;s)
-\widehat I_{R_\theta}^\varepsilon(U;s)
=\frac{D_{M_1}^\varepsilon-D_{M_\theta}^\varepsilon}{\sqrt L}
+o_{\mathbb P}(1).
\end{equation}

By stationarity under $\rho$ and the bounded
density of $\rho_s$ relative to $\rho$, we have
\[\int
|D_{M_1}^\varepsilon-D_{M_\theta}^\varepsilon|^2
\,d\rho_s \ll_N \int |D_{M_1}^\varepsilon-D_{M_\theta}^\varepsilon|^2
\,d\rho=\int |D_{M_1-M_\theta}^\varepsilon|^2\,d\rho \]
which is $\ll_{N,w}M_1-M_\theta+1$. Since $M_1-M_\theta
=\frac{(1-\theta)L}{4\mu}+O(1)$, we obtain
\begin{equation}
\label{eq:finite-state-increment-bound}
\frac1L
\int
|D_{M_1}^\varepsilon-D_{M_\theta}^\varepsilon|^2
\,d\rho_s
\ll_{N,w}
1-\theta+L^{-1}.
\end{equation}

By \eqref{eq:finite-state-deterministic-increment} and Chebyshev's inequality, for every $\kappa>0$, we have
\[\begin{aligned}
\mathbb P\left(
\left|\widehat I_{R_1}^\varepsilon(U;s)
-\widehat I_{R_\theta}^\varepsilon(U;s)
\right|>\kappa \right) 
&\leq \rho_s\left(|D_{M_1}^\varepsilon-D_{M_\theta}^\varepsilon|>\frac{\kappa \sqrt L}{2}\right)
+o(1)\\
&\leq\frac{4}{\kappa^2L} \int|D_{M_1}^\varepsilon-D_{M_\theta}^\varepsilon|^2\,d\rho_s
+o(1)\\
&\ll_{N,w}\frac{1-\theta+L^{-1}}{\kappa^2}+o(1).
\end{aligned}\]
Consequently,
\[
\limsup_{Q\to\infty}
\mathbb P\left(\left|\widehat I_{R_1}^\varepsilon(U;s)-\widehat I_{R_\theta}^\varepsilon(U;s)\right|>\kappa\right)
\ll_{N,w}\frac{1-\theta}{\kappa^2}.
\]
Letting $\theta\uparrow1$ proves (2). The uniformity over $s$ follows from the finiteness of $\mathcal S$.
\end{proof}

\section{CLT \rom{1}. Continued fractions} \label{sec:clt:contfrac}

\subsection{Cutoff identity for continued fractions}
\label{subsec:cutoff:cf}

We first prove \eqref{eq:intro-cutoff-identity}. Recall the unique continued fraction expansion for 
\[ x=[0; a_1, \ldots, a_\ell] \in (0,1)\cap \Q \]
with $a_i \geq 1$ and $a_\ell \geq 2$. Write $p_i/q_i$ for its $i$-th convergent with $p_{-1}=1, p_0=0, q_{-1}=0$ and $q_0=1$. 

For $R \geq 1$, let 
\[ n_R(x)=\max\{ i \geq 0 : q_i(x) \leq R\}; \]
at a rational point restrict the maximum to $i \leq \ell(x)$. Note that this convention also handles $q_0=q_1=1$.

Let $g:[0,1] \to \R$ be bounded and Lipschitz. Define
\begin{align} 
C_R^+(x)&=\sum_{i=1}^{n_R(x)} g(T^{i-1}x), \label{def:forward-cutoff}\\ 
C_R^-(x)&=\sum_{i=1}^{n_R(x)} g \left(\frac{q_{i-1}(x)}{q_i(x)} \right). \label{def:rev-cutoff}
\end{align}
Since \[ \frac{q_{i-1}}{q_i}=[0;a_i,a_{i-1},\ldots,a_1], \]
the second sum \eqref{def:rev-cutoff} reads the finite prefixes in reverse order, is not another notation for \eqref{def:forward-cutoff}.

Now for a finite positive word $(a_1, \ldots, a_\ell)$ of denominator $Q>1$, let 
\[ q_i=K(a_1,\ldots, a_i) \ \mbox{as above,} \qquad s_i=K(a_\ell, \ldots, a_{\ell-i+1}) \]
where $K$ denotes the continuant, $q_0=s_0=1$ and $q_{-1}=s_{-1}=0$. Note that $q_\ell=s_\ell=Q$.

\begin{lemma} \label{lem:parity}
Let $k=\max\{i:q_i \leq \sqrt{Q}\}$ and $m=\max\{i:s_i \leq \sqrt{Q}\}$. 
Then
\[ \ell-k-m \in \{0,1\}.\]
This is valid when the digit $a_1=1$ in the given word.
\end{lemma}

\begin{proof}
The continuant product, divided after $a_i$, gives \begin{equation} \label{id:continuants-1}
Q=q_i s_{\ell-i}+q_{i-1}s_{\ell-i-1} 
\end{equation}
for all $0 \leq i\leq \ell$. For $1 \leq i<\ell$, we also have $s_{\ell-i+1}=a_i s_{\ell-i}+s_{\ell-i-1}$ and
$q_i-a_iq_{i-1}=q_{i-2}$, which would imply
\begin{align*}
q_i s_{\ell-i+1}
 &=a_iq_i s_{\ell-i}+q_i s_{\ell-i-1}\\
 &=a_iQ+(q_i-a_iq_{i-1})s_{\ell-i-1}\\
 &=a_iQ+q_{i-2}s_{\ell-i-1}. \numberthis \label{id:continuants-2}
\end{align*} 

Both $k$ and $m$ are at most $\ell-1$. If $k+m \leq \ell-2$, then $q_{k+1}>\sqrt{Q}$ and $s_{\ell-k-1} \geq s_{m+1}>\sqrt{Q}$. The identity \eqref{id:continuants-1} at $i=k+1$ then gives $Q\geq q_{k+1}s_{\ell-k-1}>Q$, which is a contradiction. If $k+m\geq\ell+1$, then $m\geq\ell-k+1$ and necessarily $k\geq2$.
The identity \eqref{id:continuants-2} would give
\[
Q\geq q_k s_{\ell-k+1}=a_kQ+q_{k-2}s_{\ell-k-1}>Q,
\]
which again is a contradiction. Hence we get $\ell-k-m\in\{0,1\}$. 
\end{proof}

\begin{proposition}\label{cutoffid:dual}
For $Q \geq 5$ and $A/Q \in \Sigma_Q$, 
\[ S_{\ell(A/Q)} g(A/Q)=C_{\sqrt Q}^+(A/Q)+C_{\sqrt Q}^-(B/Q)+E_Q(A/Q), \qquad |E_Q| \leq 2 \|g\|_\infty, \]
where $B$ is a positive integer such that $B/Q \in \Sigma_Q$ and $AB\equiv -1 \pmod{Q}$. 
\end{proposition}

\begin{proof}

Recall that for $A/Q=[0;a_1, \ldots, a_\ell]$ the continuant symmetry gives
\[ B/Q=
\begin{cases}
[0;a_\ell, \ldots, a_1],& \text{if $\ell$ even} \\
1-[0;a_\ell, \ldots, a_1],&\text{if $\ell$ odd.}
\end{cases}
\]
In fact, we can always choose an even length expansion of $A/Q$ by replacing its final digit $a_\ell \geq 2$ by $(a_\ell-1,1)$ when the canonical length $\ell$ is odd. The formal sum over the suffixes of this changed word has exactly one extra summand, $g(1)$.  

Write $d=q_{\ell-1}$ for the penultimate denominator of the canonical expansion. Since $a_\ell\geq 2$, we have $Q=a_\ell d+q_{\ell-2}\geq 2d$. Thus replacing $a_\ell$ by $(a_\ell-1,1)$
inserts a new convergent with denominator
\[
(a_\ell-1)d+q_{\ell-2}
=Q-d\geq Q/2>\sqrt Q,
\]
where we assume $Q\geq 5$.
In particular, this replacement does not change
the stopped prefix at any cutoff $R\leq\sqrt Q$.

Let $A/Q=[0;b_1,\ldots,b_j]$ denote the resulting expansion, so that $j$ is even and $B/Q=[0;b_j,\ldots,b_1]$. Let $q_i$ and $s_i$ denote the convergent denominators of the resulting even length word $(b_1,\ldots,b_j)$ and its reversed word $(b_j,\ldots,b_1)$, respectively. If $b_1=1$, the reversed expansion is not canonical. In this case, we replace its last
two digits $(b_2,1)$ by $b_2+1$.
Then we have
\[
Q=s_j=s_{j-1}+s_{j-2}\leq 2s_{j-1}.
\]
Hence $s_{j-1}\geq Q/2>\sqrt Q$ so that canonicalizing the reversed word does not change its stopped prefix at any cutoff $R\leq\sqrt Q$ either.

Now put
\[ k=\max\{i\geq0:q_i\leq\sqrt Q\}, \qquad
m=\max\{i\geq0:s_i \leq\sqrt Q\}.\]
By Lemma \ref{lem:parity}, we have $j-k-m\in\{0,1\}$. By the above observations on the stopped
prefixes, the forward cutoff sum is given by
\[
C_{\sqrt Q}^{+}(A/Q)
=
\sum_{i=1}^{k}
g([0;b_i,\ldots,b_j]).
\]
On the other hand, by the definition of the
reversed cutoff sum, we have
\[ C_{\sqrt Q}^{-}(B/Q)
=\sum_{i=1}^{m}
g([0;b_{j-i+1},\ldots,b_j])=
\sum_{i=j-m+1}^{j}
g([0;b_i,\ldots,b_j]).\]
Thus the forward and reversed cutoff sums account
for the first $k$ and the last $m$ summands,
respectively, of the formal sum $\sum_{i=1}^{j}g([0;b_i,\ldots,b_j])$.

Since $j-k-m\in\{0,1\}$, at most one summand
is left between the two cutoff sums. Hence
\[
\sum_{i=1}^{j}g([0;b_i,\ldots,b_j])
=C_{\sqrt Q}^{+}(A/Q)
+C_{\sqrt Q}^{-}(B/Q)
+O(\|g\|_\infty).
\]

Finally, recalling that the even length expansion introduces exactly one additional summand $g(1)$ when the canonical length $\ell$ is odd, we obtain
\[ S_{\ell(A/Q)} g(A/Q)
=C_{\sqrt Q}^{+}(A/Q)
+C_{\sqrt Q}^{-}(B/Q)
+O_g(1). \]
More precisely, the absolute value of the error
is at most $2\|g\|_\infty$.
\end{proof}

\subsection{Proof of the folklore conjecture}

We now complete the proof of Theorem \ref{thm:intro:cfclt}. For each $\varepsilon \in \{+,-\}$, $t \in \{\th, 1\}$ and $R_t=Q^{t/2}$, write the normalized sums
\[ \widehat C_{R_t}^{\varepsilon}
:=\frac{C_{R_t}^{\varepsilon}-m_g t \log Q/2}{\sqrt{\log Q}}.
\]
We keep the same notation for both a rational $x \sim \mathrm{Unif}(\Sigma_Q)$ and a  continuous $U \sim \mathrm{Unif}(0,1)$ initial point.

\begin{theorem} \label{thm:cfclt}
Let $g:[0,1]\to\mathbb R$ be bounded and Lipschitz.
Then, for $A/Q$ uniformly distributed on $\Sigma_Q$,
\[ \frac{S_{\ell(A/Q)} g(A/Q)-m_g \log Q}{\sqrt{\log Q}} \longrightarrow N(0,\sigma_g^2). \]
Moreover, $\sigma_g^2>0$ whenever $g\not\equiv0$.
\end{theorem}

\begin{proof}
By Proposition \ref{cutoffid:dual}, we have a split $S_\ell=C_{R_1}^+ +C_{R_1}^-+E_Q$ with $E_Q/\sqrt{\log Q} \to 0$ in probability. Recall that $x_+=A/Q$ and $x_-=B/Q$,
where $AB\equiv-1\pmod Q$. Throughout the proof, when the argument is omitted, we write
\[\widehat C_{R_t}^\varepsilon
=\widehat C_{R_t}^\varepsilon(x_\varepsilon).\]

Fix $0<\th<1$. Theorem \ref{thm:continuous-limit-laws}.(1) and Theorem \ref{thm:coupling}, followed by Slutsky's theorem, give 
\[ \widehat C_{R_\th}^{+}, \widehat C_{R_\th}^{-} \longrightarrow N(0,\th \sigma_g^2/2) \] separately. 

By Lemma \ref{lem:coupling-geometry}, the number of boundary points is
$O(R^2)$, each jump of $C_R^\varepsilon$ is
$O_g(1)$, and the Lipschitz constant on each complementary interval is $O_g(R^2)$. Since the lengths of these intervals sum to one, we have $V(C_R^\varepsilon)\ll_g R^2$, where $V$ denotes the total variation.
Thus, for each fixed $u\in\mathbb R$,
\[V(e^{iu\widehat C_{R_\theta}^\varepsilon})
\leq \frac{|u|}{\sqrt{\log Q}}V(C_{R_\theta}^\varepsilon)
\ll_{g,u} Q^\theta.\]
Hence, by Theorem \ref{thm:intro:decorrelation} with $N=1$, their joint characteristic function factors asymptotically. Combining with the marginal CLTs, we obtain
\begin{equation} \label{eq:joint:arithdecorr}
\widehat C_{R_\th}^{+}+ \widehat C_{R_\th}^{-} \longrightarrow N(0,\th \sigma_g^2).
\end{equation}

To remove the cutoff, we use the
coupled pair $(x_\varepsilon,U_\varepsilon)$
provided by Theorem~\ref{thm:coupling} simultaneously at the
two cutoffs $R_\theta$ and $R_1$. Put
\[ E_{R_t}^{\varepsilon} := \widehat C_{R_t}^{\varepsilon}(x_\varepsilon)-\widehat C_{R_t}^{\varepsilon}(U_\varepsilon) .\]
On this single coupling, $|E_{R_1}^\varepsilon-E_{R_\th}^\varepsilon|$ is at most twice its maximum cutoff error. Thus for any $a>0$
\begin{align*} 
\P_Q(|\widehat C_{R_1}^{\varepsilon}(x_\varepsilon)-\widehat C_{R_\th}^{\varepsilon}(x_\varepsilon)|>a) 
&\leq \P(|\widehat C_{R_1}^{\varepsilon}(U_\varepsilon)-\widehat C_{R_\th}^{\varepsilon}(U_\varepsilon)|>a/2) \\
&+\P_\Pi \left( \max_{t \in \{\th,1\}}|E_{R_t}^\varepsilon|>a/4 \right).
\end{align*}
At fixed $\th$ the last term tends to zero, then Theorem \ref{thm:continuous-limit-laws}.(2) gives 
\begin{equation} \label{eq:neglig:cutoff-1}
\lim_{\th \uparrow 1} \limsup_{Q \to \infty} \P_Q(|\widehat C_{R_1}^{\varepsilon}(x_\varepsilon)-\widehat C_{R_\th}^{\varepsilon}(x_\varepsilon)|>a) =0.
\end{equation}

Now with $\widehat{S}_Q=(S_{\ell(A/Q)} g(A/Q)-m_g \log Q)/\sqrt{\log Q}$, the split identity becomes 
\[\widehat{S}_Q-(\widehat C_{R_\th}^{+}+ \widehat C_{R_\th}^{-})=(\widehat C_{R_1}^{+}- \widehat C_{R_\th}^{+})+(\widehat C_{R_1}^{-}- \widehat C_{R_\th}^{-})+E_Q/\sqrt{\log Q} \]
with a rational initial point $x_\varepsilon \in \Sigma_Q$. The bound \eqref{eq:neglig:cutoff-1} implies 
\[ \lim_{\th \uparrow 1} \limsup_{Q \to \infty} \P_Q(|\widehat{S}_Q-(\widehat C_{R_\th}^{+}+ \widehat C_{R_\th}^{-})|>a)=0. \]

For fixed $u \in \R$, we have 
\[ |\E_Q e^{iu \widehat{S}_Q}-\E_Q e^{iu (\widehat C_{R_\th}^{+}+ \widehat C_{R_\th}^{-})}| \leq |u|a+2 \P_Q(|\widehat{S}_Q-(\widehat C_{R_\th}^{+}+ \widehat C_{R_\th}^{-})|>a). \]
First let $Q \to \infty$ at fixed $\th$ using 
\eqref{eq:joint:arithdecorr}, then $\th \uparrow 1$, and finally $a \downarrow 0$. Therefore the characteristic function of $\widehat{S}_Q$ converges to $e^{-\sigma_g^2 u^2/2}$, which proves the assertion.
\end{proof}

\begin{corollary} \label{cor:joint-cf}
Let $g_1,\ldots,g_d:[0,1]\to\mathbb R$ be
bounded Lipschitz functions. Then
\[
\left(
\frac{S_{\ell(A/Q)}g_j(A/Q)-m_{g_j}\log Q}
     {\sqrt{\log Q}}
\right)_{j=1}^d
\xrightarrow{d} N_d(0,\Sigma),
\]
as $Q\to\infty$, where the covariance matrix $\Sigma$ is given by $\Sigma_{ij}=(\sigma_{g_i+g_j}^2-\sigma_{g_i}^2-\sigma_{g_j}^2)/2$. 
Moreover, $\Sigma$ is positive definite if and only
if $g_1,\ldots,g_d$ are linearly independent.
\end{corollary}

\begin{proof}
For $\mathbf t=(t_1,\ldots,t_d)\in\mathbb R^d$, we apply Theorem~\ref{thm:cfclt} to the observable $g_{\mathbf t}=\sum_{j=1}^d t_jg_j$.
By linearity of the centering and the correlation
formula for the variance, we have
\[
m_{g_{\mathbf t}}=\sum_{j=1}^d t_jm_{g_j},
\qquad \sigma_{g_{\mathbf t}}^2=\mathbf t^{T}\Sigma\mathbf t.
\]
The joint convergence follows from the
Cramér--Wold theorem \cite{cra:wol}. The last assertion simply follows from the positivity of $\sigma_g^2$ whenever $g\not\equiv0$.
\end{proof}

\section{CLT \rom{2}. Modular symbols} \label{sec:clt:ms}

Let $N\geq1$, $\Gamma=\Gamma_0(N)$ and let $f\in S_2(\Gamma)$ be a normalized newform. Consider the normalized modular symbol
\[\mathfrak m_f^\pm(x)=\frac{1}{\Omega_f^\pm} \left(\int_x^{i\infty}f(z)\,dz\pm \int_{-x}^{i\infty}f(z)\,dz\right),\]
where the periods $\Omega_f^\pm$ are chosen so that
$\mathfrak m_f^\pm(x)\in\mathbb R$ for every
$x\in\mathbb Q$. Set $\mathfrak m_f^\pm(\infty)=0$.

Throughout this section, we fix either sign and
write $\mathfrak m_f$ for the corresponding modular symbol unless otherwise stated. We begin by recalling the reduction step of \cite{lee:sun}. 

Let $\mathcal S$, $M_a, D_a$ where $a \geq 1$, and $\jmath$ be as in Subsection \ref{subsec:finite-state-limit-laws}. Define the real-valued finite state observable
$w_f:\mathcal S\to\mathbb R$ by
\[w_f(\Gamma\gamma)
=\mathfrak m_f(\gamma \cdot 0)
-\mathfrak m_f(\gamma \cdot \infty).\]
Since the differential $f(z)\,dz$ is invariant under $\Gamma$, and $\Gamma$ is normalized by $\jmath$, the observable $w_f$ is well-defined. In particular, since $\mathcal S$ is finite, we have $\|w_f\|_\infty<\infty$. Moreover, we have $w_f(s\left(\begin{smallmatrix} 0 & -1 \\ 1 & 0 \end{smallmatrix}\right))=-w_f(s)$ for every
$s\in\mathcal S$.
Since right multiplication by $\left(\begin{smallmatrix} 0 & -1 \\ 1 & 0 \end{smallmatrix}\right)$ permutes
$\mathcal S$, $w_f$ satisfies \eqref{eq:finite-state-zero-mean}.

For a rational point $x=[0;a_1,\ldots,a_\ell]\in(0,1) \cap \Q$ and for $1 \leq i \leq \ell$, set
\[g_i(x):=M_{a_1}\cdots M_{a_i}
=\begin{pmatrix}
p_{i-1}&p_i\\
q_{i-1}&q_i
\end{pmatrix},
\qquad
g_0(x)=I.\]
Since $\det g_i=(-1)^i$, we have $\widetilde g_i=g_i\jmath^i$. The determinant correction on the right does not change the images of $0$ and $\infty$.
Hence
\[\widetilde g_i \cdot 0=\frac{p_i}{q_i},
\qquad
\widetilde g_i \cdot \infty=\frac{p_{i-1}}{q_{i-1}},\]
and accordingly
\[w_f(\Gamma\widetilde g_i)
=\mathfrak m_f\left(\frac{p_i}{q_i}\right)
-\mathfrak m_f\left(\frac{p_{i-1}}{q_{i-1}}\right).\]
Summing over $i$, we obtain the identity
\begin{equation}
\label{eq:modular-telescoping}
\mathfrak m_f(x)
=\mathfrak m_f(0)
+\sum_{i=1}^{\ell}w_f(\Gamma\widetilde g_i).
\end{equation}

\subsection{Cutoff identity for modular symbols}
\label{subsec:modular-cutoff}

We now establish the analogue of Proposition~\ref{cutoffid:dual} for modular symbols. The main difference from the continued fraction case is that the summands depend on a finite state, and the initial state of the reversed sum is determined by the terminal state
of the forward orbit.

Let $s\in\mathcal S$. As in the continued fraction case, we use the denominator stopping index $n_R(x)$ and define the cutoff sums
\begin{equation}
\label{eq:modular-cutoff-sums}
I_R^\varepsilon(x;s)
=S_{n_R(x)}^\varepsilon w_f(x;s),
\qquad \varepsilon\in\{+,-\}.
\end{equation}
For rational $x$, we always use its canonical continued fraction expansion in these definitions.
At the endpoints, we set $I_R^\varepsilon(0;s)=I_R^\varepsilon(1;s)=0$.

Both cutoff sums depend on the stopped word $(a_1,\ldots,a_{n_R(x)})$ and the initial state $s$.
Thus they are cutoff sums associated with bounded finite state observables, as considered in Lemma~\ref{lem:coupling-geometry} and Theorem~\ref{thm:coupling}. In particular, by Lemma~\ref{lem:coupling-geometry}, the cutoff sums
are constant on each complementary interval
of the boundary set $\mathcal B_R$, and their
jumps are $O(\|w_f\|_\infty)$.
Since $|\mathcal B_R|\ll R^2$, we have the total variation
\begin{equation}
\label{eq:modular-variation}
V(I_R^\varepsilon(\cdot;s)) \ll_f R^2
\end{equation}
uniformly over $s\in\mathcal S$.

Now recall that for $A/Q\in\Sigma_Q$ we denote by
$B/Q\in\Sigma_Q$ the unique fraction satisfying $AB\equiv-1\pmod Q$. As in the proof of Proposition~\ref{cutoffid:dual}, choose an even length continued fraction expansion
\[ A/Q=[0;b_1,\ldots,b_j], \qquad B/Q=[0;b_j,\ldots,b_1], \qquad j\equiv0\pmod2.\]
Here $j=\ell$ if the canonical length $\ell$ is even and $j=\ell+1$ otherwise. In the latter case, the even length expansion is obtained by replacing the last digit
$a_\ell$ by $(a_\ell-1,1)$.

Unlike the general continued fraction cost, the modular symbol sum is unchanged by this replacement, since the telescoping identity \eqref{eq:modular-telescoping} holds for either finite continued fraction expansion. Moreover, this replacement does not change the stopped prefix at any cutoff $R\leq\sqrt Q$, provided that $Q\geq5$.

For the resulting even length word, write $g_i=M_{b_1}\cdots M_{b_i}$ for $0\leq i\leq j$, and let $p_i/q_i$ denote its convergents. Since $j$ is even, we have
\[g_j=
\begin{pmatrix}
p_{j-1}&A\\
q_{j-1}&Q
\end{pmatrix}
\in\mathrm{SL}_2(\mathbb Z).\]
The determinant identity gives $p_{j-1}Q-Aq_{j-1}=1$. 
Since $1\leq q_{j-1}<Q$, it follows that $q_{j-1}=B$. Thus
\begin{equation}
\label{eq:modular-terminal-matrix}
g_j=
\begin{pmatrix}
(AB+1)/Q&A\\
B&Q
\end{pmatrix}.
\end{equation}

We denote the terminal state by $s_Q(B):=\Gamma g_j\in\mathcal S$. Under the standard identification
\[\Gamma_0(N)\backslash\mathrm{SL}_2(\mathbb Z)
\simeq\mathbb P^1(\mathbb Z/N\mathbb Z),
\qquad
\Gamma
\begin{pmatrix}
a&b\\
c&d
\end{pmatrix}
\longmapsto[c:d],\]
this state is given by
\begin{equation}
\label{eq:modular-terminal-state}
s_Q(B)=[B:Q].
\end{equation}
Since $(B,Q)=1$, the pair $(B,Q)$ is primitive
modulo $N$, even when $(Q,N)>1$.

In particular, for fixed $Q$, conditioning on
$B\equiv r\pmod N$ fixes the reversed initial
state to be
\begin{equation}
\label{eq:modular-conditioned-state}
s_{Q,r}=[r:Q].
\end{equation}

We are now ready to establish the cutoff identity
for modular symbols.

\begin{proposition}
\label{prop:modular-cutoff-identity}
Let $Q\geq5$ and $A/Q\in\Sigma_Q$.
Then
\begin{equation}
\label{eq:modular-cutoff-identity}
\mathfrak m_f(A/Q)
=I_{\sqrt Q}^+(A/Q;\Gamma I)
+I_{\sqrt Q}^-(B/Q;s_Q(B))
+E_{f,Q}(A/Q)
\end{equation}
where $|E_{f,Q}(A/Q)|\leq |\mathfrak m_f(0)|+\|w_f\|_\infty$. 
In particular, the error is uniform and $O_f(1)$.
\end{proposition}

\begin{proof}
Let $(b_1,\ldots,b_j)$ be the even length word chosen above, and put
\[k=n_{\sqrt Q}(A/Q),
\qquad m=n_{\sqrt Q}(B/Q).\]
Both stopping indices can be computed using the even length word and its reversal, respectively. By Lemma~\ref{lem:parity}, we have $j-k-m\in\{0,1\}$. As shown in the proof of Proposition~\ref{cutoffid:dual}, neither the parity correction nor the canonicalization of the reversed word changes the stopped prefixes at the cutoff
$\sqrt Q$.

By the definition of the forward cutoff sum,
\[I_{\sqrt Q}^+(A/Q;\Gamma I)
=\sum_{i=1}^k w_f(\Gamma\widetilde g_i).\]

For the reversed sum, write $d_i=b_{j-i+1}$ for $1\leq i\leq j$. Then successive inverse transitions undo the terminal
digits of the original word:
\[g_jD_{d_1}\cdots D_{d_i}=g_{j-i}.\]
Since $j$ is even, the determinant corrections on both sides agree, and hence
\begin{equation}
\label{eq:modular-inverse-transition}
g_j\widetilde{D_{d_1} \cdots D_{d_i}}
=g_{j-i}\jmath^i
=\widetilde g_{j-i}.
\end{equation}

Consequently, starting from the terminal state $s_Q(B)=\Gamma g_j$, we have
\[\begin{aligned}
I_{\sqrt Q}^-(B/Q;s_Q(B))
&=\sum_{i=0}^{m-1}
w_f\left(s_Q(B)\widetilde{D_{d_1}\cdots D_{d_i}}
\right)\\
&=\sum_{i=0}^{m-1}
w_f(\Gamma\widetilde g_{j-i})\\
&=\sum_{i=j-m+1}^j
w_f(\Gamma\widetilde g_i).
\end{aligned}\]
Thus the forward and reversed cutoff sums
account for the first $k$ and the last $m$
summands, respectively, of the full sum $\sum_{i=1}^j w_f(\Gamma\widetilde g_i)$. Since $j-k-m\in\{0,1\}$, at most one summand is left between the two cutoff sums.

More precisely, putting $\eta=j-k-m$, we have
\[\begin{aligned}
\sum_{i=1}^j w_f(\Gamma\widetilde g_i)
={}& I_{\sqrt Q}^+(A/Q;\Gamma I)
+I_{\sqrt Q}^-(B/Q;s_Q(B))\\
&+\eta w_f(\Gamma\widetilde g_{k+1}).
\end{aligned}\]
Combining this with the telescoping identity
\eqref{eq:modular-telescoping}, we conclude that
\eqref{eq:modular-cutoff-identity} holds with
\[E_{f,Q}(A/Q)
=\mathfrak m_f(0)
+\eta w_f(\Gamma\widetilde g_{k+1}).\]
The claimed bound follows immediately.
\end{proof}

\begin{remark}
In contrast to the continued fraction case, the reversed modular symbol sum has a nonconstant initial state $s_Q(B)$.
However, for fixed $Q$, this state is completely
determined by $B$ modulo $N$.

This explains why the congruence dependent arithmetic decorrelation in Theorem~\ref{thm:intro:decorrelation} and the congruence conditioned coupling in Theorem \ref{thm:coupling} are needed for modular symbols.
In particular, neither result requires $(Q,N)=1$. When passing from the cutoff $R_1=\sqrt Q$ to the shorter cutoff $R_\theta=Q^{\theta/2}$, the initial state $s_Q(B)$ remains unchanged.
\end{remark}

\subsection{Proof of Mazur--Rubin conjecture}

Recall that $x_+=A/Q$ and $x_-=B/Q$.
Put $s_+=\Gamma I$ and $s_-=s_Q(B)$.
For each $\varepsilon\in\{+,-\}$,
$t\in\{\theta,1\}$ and $R_t=Q^{t/2}$, define
\[
\widehat I_{R_t}^\varepsilon(x;s)
:=
\frac{I_{R_t}^\varepsilon(x;s)}{\sqrt{\log Q}}.
\]
Unlike the continued fraction case, no deterministic
centering is needed, since the observable $w_f$
has zero stationary mean by \eqref{eq:finite-state-zero-mean}.

We apply Theorem~\ref{thm:finite-state-continuous-clt} to the observable $w=w_f$ and put $\sigma_f^2=\sigma_{w_f}^2=v_{w_f}/\mu$. We begin with the following.

\begin{lemma}
\label{lem:modular-variance-positivity}
We have $\sigma_f^2>0$ for either choice of sign.
\end{lemma}

\begin{proof}
Suppose that $\sigma_f^2=0$, or equivalently,
$v_{w_f}=0$. By Remark~\ref{rem:finite-state-zero-variance},
the sums $S_{2n}^+w_f(x;s)$ are uniformly bounded
over all finite words of even length and all
initial states $s\in\mathcal S$.

By \eqref{eq:modular-telescoping}, we have  $\sup_{x\in(0,1)\cap\Q}|\mathfrak m_f(x)|<\infty$. Since $\mathfrak m_f$ is periodic with period one, it follows that $\mathfrak m_f$ is bounded on
$\Q\cup\{\infty\}$. Consider the harmonic
differential
\[\alpha_f
=\frac{f(z)dz\pm\mathcal R^*(f(z)dz)}
{\Omega_f^\pm},
\qquad \mathcal R(z)=-\overline z,\]
where the sign is the one fixed at the beginning
of this section. By the invariance of $f(z)dz$ under $\Gamma$ and the fact that $\Gamma$ is normalized by $\jmath$, the differential $\alpha_f$ is $\Gamma$-invariant. Moreover, it extends to the compact modular
curve $X_0(N)$ since $f$ is cuspidal.

For every $\gamma\in\Gamma$, we have $\mathfrak m_f(\gamma \cdot \infty)=\int_{\gamma \cdot \infty}^{\infty}\alpha_f$. 
By invariance and additivity of the integral, for $n \geq 1$, 
\[\mathfrak m_f(\gamma^n \cdot \infty)
=n\mathfrak m_f(\gamma \cdot \infty).\]
The boundedness of $\mathfrak m_f$ therefore
implies that $\mathfrak m_f(\gamma \cdot \infty)=0$
for every $\gamma\in\Gamma$.

By $\Gamma$-invariance, for any fixed $z_0\in\mathbb H$ and $\gamma\in\Gamma$,
we have
\[\int_{\gamma \cdot z_0}^{z_0}\alpha_f
=\int_{\gamma \cdot \infty}^{\infty}\alpha_f=0.\]
Thus the period homomorphism associated
with $\alpha_f$ is trivial so that
$\alpha_f$ is exact on $X_0(N)$. Since an exact harmonic differential on a compact Riemann surface is identically zero, we have $\alpha_f=0$.
This contradicts $f\not\equiv0$, since the
holomorphic component of $\alpha_f$ is
$f(z)dz/\Omega_f^\pm$.
\end{proof}

\begin{theorem}
\label{thm:msclt}
For either choice of sign, there exists
$\sigma_{f,\pm}^2>0$ such that
\[
\frac{\mathfrak m_f^\pm(A/Q)}{\sqrt{\log Q}}
\longrightarrow N(0,\sigma_{f,\pm}^2),
\]
where $A/Q$ is uniformly distributed on $\Sigma_Q$ and
\begin{equation} \label{var:coeff}
\sigma_{f,\pm}^2
=
\frac{16\|f\|_{\mathrm{Pet}}^2}
{|\Omega_f^\pm|^2
\operatorname{vol}(\Gamma_0(N)\backslash\mathbb H)}
\end{equation}
where $\|f\|_{\mathrm{Pet}}$ denotes the Petersson norm. Moreover, we have moment estimates:
\[
\frac{\mathbb E_Q (\mathfrak{m}_f^\pm(A/Q))}{\sqrt{\log Q}}\longrightarrow 0, \qquad
\mathbb V_Q(\mathfrak m_f^\pm(A/Q))
=\sigma_{f,\pm}^2\log Q+o(\log Q).
\]
\end{theorem}

\begin{proof}
We fix either sign and write $\mathfrak m_f$ and $\sigma_f^2$ for the corresponding modular symbol and variance coefficient. By Proposition~\ref{prop:modular-cutoff-identity}, we have a split
\[\mathfrak m_f(A/Q)
=I_{R_1}^+(x_+;s_+)
+I_{R_1}^-(x_-;s_-)
+E_{f,Q}(A/Q)\]
with $E_{f,Q}/\sqrt{\log Q}\to0$ uniformly.
Throughout the proof, when the arguments are omitted, we write $\widehat I_{R_t}^\varepsilon=\widehat I_{R_t}^\varepsilon(x_\varepsilon;s_\varepsilon)$. 

Fix $0<\theta<1$. For the forward sum, Theorem~
\ref{thm:finite-state-continuous-clt}.(1) and Theorem~\ref{thm:coupling} with $N=1$, followed by Slutsky's theorem, give
\[
\widehat I_{R_\theta}^+
\longrightarrow N(0,\theta\sigma_f^2/2).
\]

For the reversed sum, recall that $x_-=B/Q$ is uniformly distributed on $\Sigma_Q$. Conditionally on $B\equiv r\pmod N$, the rational point $x_-$ is uniformly distributed on $\Sigma_{Q,r}$, and the initial state $s_-$ is fixed to be $s_{Q,r}=[r:Q]$. Thus we can apply the congruence conditioned version of Theorem~\ref{thm:coupling} with
this fixed initial state.

Since Theorem~\ref{thm:finite-state-continuous-clt}.(1) holds uniformly over the finite set of initial states, we obtain the conditional CLT
\[
\widehat I_{R_\theta}^-
\longrightarrow N(0,\theta\sigma_f^2/2)
\]
uniformly over admissible residue classes $r$. Averaging over these residue classes gives the same CLT under $\P_Q$. Consequently, we have $\widehat I_{R_\theta}^+,\widehat I_{R_\theta}^-\to N(0,\theta\sigma_f^2/2)$ separately.

By \eqref{eq:modular-variation}, we have $V(I_R^\varepsilon(\cdot;s))\ll_f R^2$ uniformly over $s\in\mathcal S$. Thus, for each fixed $u\in\R$,
\[V(e^{iu\widehat I_{R_\theta}^\varepsilon(\cdot;s)})
\leq \frac{|u|}{\sqrt{\log Q}} V(I_{R_\theta}^\varepsilon(\cdot;s)) \ll_{f,u}Q^\theta.\]
Put
\[
F_Q(x)
=
e^{iu\widehat I_{R_\theta}^+(x;\Gamma I)},
\qquad
G_{Q,r}(x)
=
e^{iu\widehat I_{R_\theta}^-(x;s_{Q,r})}
\]
for admissible $r\pmod N$, and set $G_{Q,r}=1$ for nonadmissible residue classes.

These functions have supremum norm one
and satisfy the variation bounds in
Theorem~\ref{thm:intro:decorrelation}.
Applying Theorem~\ref{thm:intro:decorrelation},
we obtain
\[
\E_Q[e^{iu(\widehat I_{R_\theta}^+
+\widehat I_{R_\theta}^-)}]
=
\E_Q[e^{iu\widehat I_{R_\theta}^+}]
\E_Q[e^{iu\widehat I_{R_\theta}^-}]
+o(1).
\]
Combining this with the marginal CLTs, we obtain
\begin{equation}
\label{eq:joint:arithdecorr:ms}
\widehat I_{R_\theta}^+
+
\widehat I_{R_\theta}^-
\longrightarrow N(0,\theta\sigma_f^2).
\end{equation}

To remove the cutoff, we use the coupled pair $(x_\varepsilon,U_\varepsilon)$ provided by Theorem~\ref{thm:coupling} simultaneously at the two cutoffs $R_\theta$ and $R_1$. 

For the forward sum, we use the coupling with $N=1$. For the reversed sum, we first
construct the coupling conditionally on $B\equiv r\pmod N$, keeping the initial state $s_{Q,r}$ fixed, and then average over the residue classes. In particular, conditionally on each admissible residue class, the continuous partner $U_-$ is Lebesgue uniform. Thus $U_-$ is independent of the initial state $s_-=s_Q(B)$.

Put $E_{R_t}^\varepsilon:=
\widehat I_{R_t}^\varepsilon
(x_\varepsilon;s_\varepsilon)
-\widehat I_{R_t}^\varepsilon
(U_\varepsilon;s_\varepsilon)$. By the uniformity of Theorem~\ref{thm:coupling} over the residue classes and the finite set of initial states, we have
\[
\max_{t\in\{\theta,1\}}
|E_{R_t}^\varepsilon|
\xrightarrow{\P_\Pi}0.
\]

On this single coupling,
$|E_{R_1}^\varepsilon-E_{R_\theta}^\varepsilon|$
is at most twice its maximum cutoff error.
Thus, for any $a>0$, we have
\begin{align*}
\P_Q\left(
\left|
\widehat I_{R_1}^\varepsilon
-
\widehat I_{R_\theta}^\varepsilon
\right|>a
\right) \leq
\P_\Pi\left(
\left|
\widehat I_{R_1}^\varepsilon
(U_\varepsilon;s_\varepsilon)
-
\widehat I_{R_\theta}^\varepsilon
(U_\varepsilon;s_\varepsilon)
\right|>a/2
\right)+
\P_\Pi\left(
\max_{t\in\{\theta,1\}}
|E_{R_t}^\varepsilon|>a/4
\right).
\end{align*}
Since $U_\varepsilon$ is Lebesgue uniform and independent of $s_\varepsilon$, the first term on the right hand side is bounded by
\[
\max_{s\in\mathcal S}
\P\left(
\left|
\widehat I_{R_1}^\varepsilon(U;s)
-
\widehat I_{R_\theta}^\varepsilon(U;s)
\right|>a/2
\right),
\]
where $U\sim\mathrm{Unif}(0,1)$. At fixed $\theta$ the coupling error tends to zero. Then Theorem~\ref{thm:finite-state-continuous-clt}.(2) gives
\begin{equation}
\label{eq:neglig:cutoff:ms}
\lim_{\theta\uparrow1}\limsup_{Q\to\infty}
\P_Q\left(
\left|
\widehat I_{R_1}^\varepsilon
-
\widehat I_{R_\theta}^\varepsilon
\right|>a
\right)=0.
\end{equation}

Now with
$\widehat{\mathfrak m}_f
=\mathfrak m_f(A/Q)/\sqrt{\log Q}$,
the split identity becomes
\[\widehat{\mathfrak m}_f
-(\widehat I_{R_\theta}^+
+\widehat I_{R_\theta}^-)
=(\widehat I_{R_1}^+
-\widehat I_{R_\theta}^+)
+(\widehat I_{R_1}^-
-\widehat I_{R_\theta}^-)+E_{f,Q}/\sqrt{\log Q}.\]
The bound \eqref{eq:neglig:cutoff:ms} implies
\[
\lim_{\theta\uparrow1}\limsup_{Q\to\infty}
\P_Q\left(
\left|
\widehat{\mathfrak m}_f
-
(\widehat I_{R_\theta}^+
+\widehat I_{R_\theta}^-)
\right|>a
\right)=0.
\]
For fixed $u\in\R$, we have
\[ \left| \E_Q e^{iu\widehat{\mathfrak m}_f}
-\E_Q e^{iu(\widehat I_{R_\theta}^+
+\widehat I_{R_\theta}^-)}
\right| \leq |u|a+2\P_Q\left(\left|\widehat{\mathfrak m}_f
-(\widehat I_{R_\theta}^+ +\widehat I_{R_\theta}^-)\right|>a
\right). \]
First let $Q\to\infty$ at fixed $\theta$
using \eqref{eq:joint:arithdecorr:ms},
then $\theta\uparrow1$, and finally $a\downarrow0$.

Therefore the characteristic function of
$\widehat{\mathfrak m}_f$ converges to
$e^{-\sigma_f^2u^2/2}$, which proves the assertion.
The positivity of $\sigma_f^2$ follows from
Lemma~\ref{lem:modular-variance-positivity}.

The variance coefficient can be identified explicitly by comparison with \cite[Theorem 1.11]{pet:ris}.
Indeed, averaging our CLT over denominators $Q\le X$ with $N\mid Q$, with weights proportional to $\varphi(Q)$, gives the same Gaussian limit. Under this distribution on the denominators, we have $\frac{\log Q}{\log X}\to 1$ in probability, hence Slutsky's theorem allows us to replace
$\sqrt{\log Q}$ by $\sqrt{\log X}$ in the averaged limit. Taking into account our period normalization, the uniqueness of the limiting distribution gives \eqref{var:coeff}.

Finally, since the martingale differences in Subsection~\ref{subsec:finite-state-limit-laws}
are bounded, the fourth moment inequality for martingale
sums, together with Doob's maximal inequality, gives
\[
\int \max_{0\le i\le n}|S_i^\varepsilon w_f|^4
\,d\rho
\ll_f (n+1)^2.
\]
Combining this with the bounded density of
$\mathrm{Leb}\otimes\delta_s$ relative to $\rho$
and the Fibonacci growth of the convergent denominators,
we obtain
\[
\max_{s\in\mathcal S}
\mathbb E|I_{R_1}^\varepsilon(U;s)|^4
\ll_f (\log Q)^2.
\]

By the quantitative coupling estimate in the proof of
Theorem~\ref{thm:coupling}, the discrepancy between the rational and
continuous cutoff sums is $O_f(1+\log H)$ outside an
exceptional event of probability $O_N((\log Q)^{-8})$.
On the exceptional event, both sums are bounded by
$O_f(\log Q)$. Consequently,
\[\mathbb E_Q|I_{R_1}^\varepsilon(x^\varepsilon;
s^\varepsilon)|^4
\ll_f (\log Q)^2+(1+\log H)^4
       +(\log Q)^{-4}
\ll_f (\log Q)^2.\]
Here we have used $\log H\ll_N(\log Q)^{1/3}$.

By Proposition~\ref{prop:modular-cutoff-identity}, it follows that $\mathbb E_Q|\mathfrak m_f^\pm(A/Q)|^4
\ll_f(\log Q)^2$. Thus the squares of the normalized modular symbols are uniformly integrable, and the convergence in distribution established above implies the convergence of the first and second moments. 
\end{proof}

\begin{remark} \label{rmk:ms:2ndmoment}
For prime denominators, a much more precise
second moment asymptotic for the complex-valued modular symbols in terms of symmetric square $L$-values was obtained by Blomer--Fouvry--Kowalski--Michel--Mili\'cevi\'c--Sawin \cite{blomer:etal},
including the variance shift and a power-saving error term. Our argument obtains the coefficient $\sigma_{f,\pm}^2$ for arbitrary denominators, but does not address the variance shift conjecture of Mazur--Rubin.
\end{remark}

\begin{corollary} \label{cor:joint-ms}
The modular symbols $\mathfrak m_f^+(A/Q)$ and $\mathfrak m_f^-(A/Q)$ are jointly asymptotically Gaussian. More precisely, as $Q\to\infty$,
\[
\frac{1}{\sqrt{\log Q}}
\begin{pmatrix}
\mathfrak m_f^+(A/Q)\\
\mathfrak m_f^-(A/Q)
\end{pmatrix}
\xrightarrow{d}
N_2\left(0,
\begin{pmatrix}
\sigma_{f,+}^2 & 0\\
0 & \sigma_{f,-}^2
\end{pmatrix}
\right).
\]
In particular, the two components are asymptotically independent.
\end{corollary}

\begin{proof}
For any $u,v\in\mathbb R$, establishing
convergence in distribution in the proof of Theorem~\ref{thm:msclt} applies without change to the linear combination $u\mathfrak m_f^++v\mathfrak m_f^-$, using the corresponding finite state observable
$uw_f^++vw_f^-$, which has zero stationary mean. The Cramér--Wold theorem \cite{cra:wol} thus gives a joint centered Gaussian limit. On the other hand, the symmetry
\[
\mathfrak m_f^\pm(1-x)=\pm\mathfrak m_f^\pm(x),
\]
together with the invariance of the uniform
measure on $\Sigma_Q$ under $x\mapsto1-x$,
implies that the limiting distribution is
invariant under the reflection
$(x,y)\mapsto(x,-y)$.
Hence its covariance matrix is diagonal,
and the diagonal entries are identified by
Theorem~\ref{thm:msclt}.
\end{proof}

\bibliographystyle{alpha}
\bibliography{fixed-denom-clt}

@article{nordentoft,
  author = {Asbjorn Christian Nordentoft},
  title = {Central values of additive twists of cuspidal $L$-functions},
  journal = {J. Reine Angew. Math.},
  volume = {776},
  pages = {255--293},
  year = {2021}
}

@article{shk,
  author  = {Shkredov, I. D.},
  title   = {Modular hyperbolas and bilinear forms of {Kloosterman} sums},
  journal = {J. Number Theory},
  volume  = {220},
  year    = {2021},
  pages   = {182--211}
}

@article{cra:wol,
  author  = {Cram{\'e}r, Harald and Wold, Herman},
  title   = {Some theorems on distribution functions},
  journal = {J. London Math. Soc.},
  volume  = {11},
  number  = {4},
  pages   = {290--294},
  year    = {1936}
}

@book {hall-heyde,
    AUTHOR = {Hall, P. and Heyde, C. C.},
     TITLE = {Martingale limit theory and its application},
    SERIES = {Probability and Mathematical Statistics},
 PUBLISHER = {Academic Press, Inc. [Harcourt Brace Jovanovich, Publishers],
              New York-London},
      YEAR = {1980},
     PAGES = {xii+308},
      ISBN = {0-12-319350-8},
   MRCLASS = {60-02 (60B12 60F05 60G42)},
  MRNUMBER = {624435},
MRREVIEWER = {David\ J.\ Aldous},
}

@article {gordin,
    AUTHOR = {Gordin, M. I.},
     TITLE = {The central limit theorem for stationary processes},
   JOURNAL = {Soviet Math. Dokl.},
    VOLUME = {10},
      YEAR = {1969},
     PAGES = {1174--1176},
      ISSN = {0002-3264},
}

@misc{bet:dra:lee1,
  author  = {Bettin, Sandro and Drappeau, Sary and Lee, Jungwon},
  title   = {Limit theorems for cuspidal orbits on {Fuchsian} groups},
  note = {arXiv:2610.41973},
  year    = {2026}
}

@misc{bet:dra:lee2,
  author  = {Bettin, Sandro and Drappeau, Sary and Lee, Jungwon},
  title   = {Central values of additive twists of automorphic {$L$}-series},
  note = {arXiv:2610.42008},
  year    = {2026}
}

@article {sinai:ulc,
    AUTHOR = {Sinai, Yakov G. and Ulcigrai, Corinna},
     TITLE = {Renewal-type limit theorem for the {G}auss map and continued
              fractions},
   JOURNAL = {Ergodic Theory Dynam. Systems},
  FJOURNAL = {Ergodic Theory and Dynamical Systems},
    VOLUME = {28},
      YEAR = {2008},
    NUMBER = {2},
     PAGES = {643--655},
      ISSN = {0143-3857,1469-4417},
   MRCLASS = {37A45 (11A55 60F99)},
  MRNUMBER = {2408397},
MRREVIEWER = {Anne\ Broise-Alamichel},
       DOI = {10.1017/S0143385707000466},
       URL = {https://doi.org/10.1017/S0143385707000466},
}

@article {zwe,
    AUTHOR = {Zweim\"uller, Roland},
     TITLE = {Mixing limit theorems for ergodic transformations},
   JOURNAL = {J. Theoret. Probab.},
  FJOURNAL = {Journal of Theoretical Probability},
    VOLUME = {20},
      YEAR = {2007},
    NUMBER = {4},
     PAGES = {1059--1071},
      ISSN = {0894-9840,1572-9230},
   MRCLASS = {60F17 (28D05 37A40 60F05 60G55)},
  MRNUMBER = {2359068},
MRREVIEWER = {Jean-Ren\'e\ Chazottes},
       DOI = {10.1007/s10959-007-0085-y},
       URL = {https://doi.org/10.1007/s10959-007-0085-y},
}

@article {pascadi,
    AUTHOR = {Pascadi, Alexandru},
     TITLE = {Non-{A}belian {A}mplification and {B}ilinear {F}orms with
              {K}loosterman {S}ums},
   JOURNAL = {Geom. Funct. Anal.},
  FJOURNAL = {Geometric and Functional Analysis},
    VOLUME = {36},
      YEAR = {2026},
    NUMBER = {4},
     PAGES = {1174--1243},
      ISSN = {1016-443X,1420-8970},
   MRCLASS = {11L07 (11F11 11F30 11L05 11M06 11T23 20C15)},
  MRNUMBER = {5118872},
       DOI = {10.1007/s00039-026-00746-0},
       URL = {https://doi.org/10.1007/s00039-026-00746-0},
}

@article {maz:rub2,
    AUTHOR = {Mazur, Barry and Rubin, Karl},
     TITLE = {Arithmetic conjectures suggested by the statistical behavior
              of modular symbols},
   JOURNAL = {Exp. Math.},
  FJOURNAL = {Experimental Mathematics},
    VOLUME = {32},
      YEAR = {2023},
    NUMBER = {4},
     PAGES = {657--672},
      ISSN = {1058-6458,1944-950X},
   MRCLASS = {11G05 (11F67 11G40 14G05)},
  MRNUMBER = {4669286},
MRREVIEWER = {Matteo\ Longo},
       DOI = {10.1080/10586458.2021.1982424},
       URL = {https://doi.org/10.1080/10586458.2021.1982424},
}

@article {maz:rub,
    AUTHOR = {Mazur, Barry and Rubin, Karl},
     TITLE = {Diophantine stability},
      NOTE = {With an appendix by Michael Larsen},
   JOURNAL = {Amer. J. Math.},
  FJOURNAL = {American Journal of Mathematics},
    VOLUME = {140},
      YEAR = {2018},
    NUMBER = {3},
     PAGES = {571--616},
      ISSN = {0002-9327,1080-6377},
   MRCLASS = {14G05 (11G05 14H25 14K05)},
  MRNUMBER = {3805014},
MRREVIEWER = {Daniel\ Loughran},
       DOI = {10.1353/ajm.2018.0014},
       URL = {https://doi.org/10.1353/ajm.2018.0014},
}

@article {demers:etal,
    AUTHOR = {Demers, Mark and Melbourne, Ian and Nicol, Matthew},
     TITLE = {Martingale approximations and anisotropic {B}anach spaces with
              an application to the time-one map of a {L}orentz gas},
   JOURNAL = {Nonlinearity},
  FJOURNAL = {Nonlinearity},
    VOLUME = {33},
      YEAR = {2020},
    NUMBER = {8},
     PAGES = {4095--4113},
      ISSN = {0951-7715,1361-6544},
   MRCLASS = {37A50 (37D25 60F17 60G42)},
  MRNUMBER = {4169659},
MRREVIEWER = {Francesco\ Fidaleo},
       DOI = {10.1088/1361-6544/ab7d22},
       URL = {https://doi.org/10.1088/1361-6544/ab7d22},
}

@article {blomer:etal,
    AUTHOR = {Blomer, Valentin and Fouvry, \'Etienne and Kowalski, Emmanuel
              and Michel, Philippe and Mili\'cevi\'c, Djordje and Sawin,
              Will},
     TITLE = {The second moment theory of families of {$L$}-functions---the
              case of twisted {H}ecke {$L$}-functions},
   JOURNAL = {Mem. Amer. Math. Soc.},
  FJOURNAL = {Memoirs of the American Mathematical Society},
    VOLUME = {282},
      YEAR = {2023},
    NUMBER = {1394},
     PAGES = {v+148},
      ISSN = {0065-9266,1947-6221},
      ISBN = {978-1-4704-5678-8; 978-1-4704-7350-1},
   MRCLASS = {11Fxx (11-02 11Lxx 11M06 11T23)},
  MRNUMBER = {4539366},
MRREVIEWER = {Jack\ Buttcane},
       DOI = {10.1090/memo/1394},
       URL = {https://doi.org/10.1090/memo/1394},
}

@article {lee:sun,
    AUTHOR = {Lee, Jungwon and Sun, Hae-Sang},
     TITLE = {Dynamics of continued fractions and distribution of modular
              symbols},
   JOURNAL = {J. Eur. Math. Soc. (JEMS)},
  FJOURNAL = {Journal of the European Mathematical Society (JEMS)},
    VOLUME = {27},
      YEAR = {2025},
    NUMBER = {9},
     PAGES = {3527--3582},
      ISSN = {1435-9855,1435-9863},
   MRCLASS = {11F67 (11K50 37C30)},
  MRNUMBER = {4939521},
MRREVIEWER = {Dominic\ A.\ Lanphier},
       DOI = {10.4171/jems/1665},
       URL = {https://doi.org/10.4171/jems/1665},
}

@article {bet:dra,
    AUTHOR = {Bettin, Sandro and Drappeau, Sary},
     TITLE = {Limit laws for rational continued fractions and value
              distribution of quantum modular forms},
   JOURNAL = {Proc. Lond. Math. Soc. (3)},
  FJOURNAL = {Proceedings of the London Mathematical Society. Third Series},
    VOLUME = {125},
      YEAR = {2022},
    NUMBER = {6},
     PAGES = {1377--1425},
      ISSN = {0024-6115},
   MRCLASS = {11K50 (11F03 11F67 37A50 37C30 60F05)},
  MRNUMBER = {4524220},
}

@article {pet:ris,
    AUTHOR = {Petridis, Yiannis N. and Risager, Morten S.},
     TITLE = {Arithmetic statistics of modular symbols},
   JOURNAL = {Invent. Math.},
  FJOURNAL = {Inventiones Mathematicae},
    VOLUME = {212},
      YEAR = {2018},
    NUMBER = {3},
     PAGES = {997--1053},
      ISSN = {0020-9910,1432-1297},
   MRCLASS = {11F67 (11E45 11M36)},
  MRNUMBER = {3802302},
MRREVIEWER = {Kimball\ L.\ Martin},
       DOI = {10.1007/s00222-017-0784-7},
       URL = {https://doi.org/10.1007/s00222-017-0784-7},
}

@article {bal:val,
    AUTHOR = {Baladi, Viviane and Vall\'{e}e, Brigitte},
     TITLE = {Euclidean algorithms are {G}aussian},
   JOURNAL = {J. Number Theory},
  FJOURNAL = {Journal of Number Theory},
    VOLUME = {110},
      YEAR = {2005},
    NUMBER = {2},
     PAGES = {331--386},
      ISSN = {0022-314X},
   MRCLASS = {11Y16 (37A45 37C30 60F05 68W40)},
  MRNUMBER = {2122613},
MRREVIEWER = {Jeffrey O. Shallit},
       DOI = {10.1016/j.jnt.2004.08.008},
       URL = {https://doi.org/10.1016/j.jnt.2004.08.008},
}

@misc{zhang,
  author        = {Zhang, Xin},
  title         = {Expansion in {$\mathrm{SL}_2(\mathbb{Z}/q\mathbb{Z})$} and {Zaremba}'s conjecture},
  year          = {2026},
  eprint        = {2605.02518},
  archivePrefix = {arXiv},
  primaryClass  = {math.NT},
  note          = {arXiv:2605.02518v2},
  url           = {https://arxiv.org/abs/2605.02518v2}
}

@book{hardy:wright,
  author    = {Hardy, G. H. and Wright, E. M.},
  title     = {An Introduction to the Theory of Numbers},
  edition   = {fourth},
  publisher = {Clarendon Press},
  address   = {Oxford},
  year      = {1960}
}

@book{stein:shakarchi,
  author    = {Stein, Elias M. and Shakarchi, Rami},
  title     = {Fourier Analysis: An Introduction},
  series    = {Princeton Lectures in Analysis},
  volume    = {1},
  publisher = {Princeton University Press},
  address   = {Princeton, NJ},
  year      = {2003},
}

@article{dav:sha,
  author  = {David, Ofir and Shapira, Uri},
  title   = {Equidistribution of divergent orbits and continued fraction expansion of rationals},
  journal = {J. Lond. Math. Soc. (2)},
  volume  = {98},
  number  = {1},
  pages   = {149--176},
  year    = {2018},
  doi     = {10.1112/jlms.12128},
}

@article{dav:kim:mor:sha,
  author  = {David, Ofir and Kim, Taehyeong and Mor, Ron and Shapira, Uri},
  title   = {On the rate of convergence of continued fraction statistics of random rationals},
  journal = {Selecta Math. (N.S.)},
  volume  = {31},
  number  = {2},
  pages   = {Paper No. 33},
  year    = {2025},
  doi     = {10.1007/s00029-025-01026-9},
}

\end{document}